\documentclass[11pt,reqno]{amsart}

\usepackage{amsmath, amsthm, amssymb}
\usepackage{amsfonts}
\usepackage{mathtools}

\usepackage[ansinew]{inputenc}
\usepackage[dvips]{epsfig}
\usepackage{graphicx}
\usepackage[english]{babel}
\usepackage{enumitem}

\usepackage{stackengine}
\stackMath

\usepackage{aliascnt}

\theoremstyle{plain}
\newtheorem{theorem}{Theorem}[section]

\newaliascnt{lemma}{theorem}
\newtheorem{lemma}[lemma]{Lemma}
\aliascntresetthe{lemma}

\newaliascnt{proposition}{theorem}
\newtheorem{proposition}[proposition]{Proposition}
\aliascntresetthe{proposition}

\newaliascnt{corollary}{theorem}

\aliascntresetthe{corollary}

\theoremstyle{definition}
\newaliascnt{definition}{theorem}
\newtheorem{definition}[definition]{Definition}
\aliascntresetthe{definition}

\newaliascnt{remark}{theorem}
\newtheorem{remark}[remark]{Remark}
\aliascntresetthe{remark}

\newaliascnt{example}{theorem}
\newtheorem{example}[example]{Example}
\aliascntresetthe{example}

\theoremstyle{definition}
\newtheorem*{remark*}{Remark}
\newtheorem*{assumption*}{Assumption}

\numberwithin{equation}{section}

\usepackage[backgroundcolor=white, bordercolor=blue,
linecolor=blue]{todonotes}

\usepackage{hyperref}
\usepackage{cleveref}

\usepackage{dsfont}
\usepackage{bbm}

\newcommand{\R}{\mathbb{R}}

\newcommand{\Z}{\mathbb{Z}}

\newcommand{\eps}{\epsilon}

\newcommand{\bbR}{\mathbb{R}}

\DeclareMathOperator{\dist}{dist}

\DeclareMathOperator{\supp}{supp}

\DeclareMathOperator*{\osc}{osc}

\renewcommand{\d}{\textnormal{\,d}}

\newcommand{\average}{{\mathchoice {\kern1ex\vcenter{\hrule height.4pt
width 6pt depth0pt} \kern-9.7pt} {\kern1ex\vcenter{\hrule
height.4pt width 4.3pt depth0pt} \kern-7pt} {} {} }}
\newcommand{\dashint}{\average\int}

\begin{document}
\allowdisplaybreaks
\title[Quantitative homogenization]{Quantitative nonlocal homogenization without correctors}

\author{Kyeongbae Kim}
\address{Institute for Applied Mathematics, University of Bonn, Endenicher Allee 60, 53115, Bonn, Germany}
\email{kkim@uni-bonn.de}
\urladdr{https://sites.google.com/view/kyeongbaekim/}

\author{Simon Nowak}
\address{Fakult\"at f\"ur Mathematik, Universit\"at Bielefeld, Postfach 100131, D-33501 Bielefeld, Germany}
\email{simon.nowak@uni-bielefeld.de}
\urladdr{https://sites.google.com/view/simonnowak/}

\author{Marvin Weidner}
\address{Institute for Applied Mathematics, University of Bonn, Endenicher Allee 60, 53115, Bonn, Germany}
\email{mweidner@uni-bonn.de}
\urladdr{https://sites.google.com/view/marvinweidner/}



\allowdisplaybreaks

\begin{abstract}
We develop a new, intrinsically nonlocal approach to quantitative periodic homogenization of integro-differential equations which does not involve any correctors. We establish sharp $L^2$ convergence rates for both Dirichlet and Neumann problems in bounded Lipschitz domains with merely measurable
coefficients. Moreover, we construct examples showing that these rates are optimal.
\end{abstract}

\maketitle

\section{Introduction}
The goal of this paper is to establish sharp $L^2$ convergence rates in the periodic homogenization of nonlocal Dirichlet and Neumann problems. To this end, we develop a new approach which is intrinsically nonlocal and does not involve any correctors. 

Given $s\in(0,1)$ and $\eps\in(0,1]$, we consider nonlocal operators of order $2s$ given by
\begin{align}
\label{eq:operator-intro}
    L_\eps u(x):=\mathrm{p.v.}\int_{\bbR^n}
    \frac{u(x)-u(y)}{|x-y|^{n+2s}}
    K\left(\frac{x}{\eps},\frac{y}{\eps}\right)\,dy,
\end{align}
where $K: \mathbb R^n\times\mathbb R^n\to\mathbb R$ is symmetric, uniformly elliptic and periodic in both variables, i.e.,
\begin{align}
\label{eq:kernel-intro}
    \Lambda^{-1}\leq K(x,y)=K(y,x)\leq\Lambda,
    \qquad K(x+k,y+\ell)=K(x,y)
\end{align}
for some $\Lambda\geq1$ and all $k,\ell\in\mathbb Z^n$.

A particular feature of operators of the form \eqref{eq:operator-intro}, already observed in \cite{KPZ19} in the context of qualitative homogenization, is that the corresponding homogenized operator is simply a constant multiple of the fractional Laplacian, namely
\begin{align}
\label{eq:hom-operator-intro}
    \overline L u(x):=\mathrm{p.v.}\int_{\bbR^n}
    \frac{u(x)-u(y)}{|x-y|^{n+2s}}\overline K\,dy,
    \qquad
    \overline K:=\int_{\mathbb T^n}\int_{\mathbb T^n}K(x,y)\,dx\,dy.
\end{align}
Thus, in stark contrast to the local case, the homogenized coefficient is given by the average of $K$ and does not involve any correctors.
Interestingly, despite the particularly simple form of the homogenized operator \eqref{eq:hom-operator-intro}, correctors play a central role in previous works on quantitative
homogenization of nonlocal equations \cite{LD21,CCKW24,PSSZ26,CCKW26,KNW26}.

It is therefore natural to ask the following question:

\begin{center}
    \emph{Can we establish sharp homogenization rates without introducing any correctors?}
\end{center}

We answer this question in the affirmative. The main contribution of this paper is to develop a general approach to quantitative homogenization of nonlocal equations. The key idea is to derive sharp homogenization rates by comparing $L_\eps$ and $\overline L$ \emph{directly at the level of their bilinear forms}. More precisely, we show that for any $\alpha,\beta\in[s,\min\{2s,1\}]$, we have
\begin{align}
\label{eq:bf-est-intro}
    \big|\langle L_\eps u,v\rangle
    -\langle\overline L u,v\rangle\big|
    \leq c\eps^{(\alpha-s)+(\beta-s)}
    \|u\|_{H^\alpha(\bbR^n)}
    \|v\|_{H^\beta(\bbR^n)}
\end{align}
(see \autoref{thm.bilinear}). By means of an Aubin--Nitsche duality argument, estimates of the form \eqref{eq:bf-est-intro} allow us to establish sharp $L^2$ convergence rates.

A crucial feature of \eqref{eq:bf-est-intro} in this regard is that we already obtain a quantitative convergence rate if only one of the two functions $u,v$ has additional regularity beyond the energy
space $H^s(\bbR^n)$. Thus, it suffices to combine the energy estimate for $u_\eps$ with Sobolev regularity estimates for solutions to the homogenized equation. In particular, no large-scale regularity estimates for solutions to equations with oscillating coefficients are needed, in stark contrast to \cite{KNW26}. 

We emphasize that the validity of \eqref{eq:bf-est-intro} is a genuinely nonlocal phenomenon and refer to Section~\ref{sec:strategy} for a more detailed discussion of the ideas underlying our approach and a comparison to the local case.

The fact that our approach deals with the oscillations of the coefficients directly at the level of the bilinear forms makes it particularly flexible. We thus expect it to be applicable to a wide variety of nonlocal problems. In the present paper, we establish sharp convergence rates for both Dirichlet and Neumann problems in Lipschitz domains.

\subsection{Dirichlet problem}

As a first application of our approach, we substantially strengthen the previous results on quantitative homogenization of nonlocal
Dirichlet problems \cite{CCKW24,KNW26}. In fact, exploiting global
Sobolev regularity estimates for the  homogenized equation in Lipschitz domains (see \autoref{lem.diff}), we establish sharp convergence rates for merely measurable coefficients and under considerably weaker assumptions on the data.

Our first main result reads as follows.

\begin{theorem}\label{thm:Dirichlet}
   Let $\Omega \subset \R^n$ be a bounded Lipschitz domain. Let $s\in(0,1)$ and $t \in [0,\min\{s,1-s\}]$. Let $u_\eps$ and $\overline{u}$ be weak solutions to 
    \begin{equation*}
\left\{\begin{aligned}
L_\eps u_\eps&=f&&\quad\text{in }\Omega,\\
u_\eps&=g&&\quad\text{in }\bbR^n\setminus\Omega,
\end{aligned}\right.
\qquad
\left\{\begin{aligned}
\overline L\overline u&=f&&\quad\text{in }\Omega,\\
\overline u&=g&&\quad\text{in }\bbR^n\setminus\Omega,
\end{aligned}\right.
\end{equation*}
where $f\in H^{-s+t}(\Omega)$ and $g\in H^{s+t}(\bbR^n)$. Then we have the following:
\begin{align}
\label{eq:rates-Dirichlet}
\|u_\varepsilon-\bar u\|_{L^2(\Omega)} \leq C\big(\|f\|_{H^{-s+t}(\Omega)}
+\|g\|_{H^{s+t}(\mathbb R^n)}\big)
\begin{cases}
\varepsilon^{s+t},&s<\frac12,\\
\varepsilon^{1/2+t}(1+|\ln\varepsilon|)^{\theta(t)},&s=\frac12,\\
\varepsilon^{1-s+t},&s>\frac12
\end{cases}
\end{align}
for some constant $c=c(n,s,t,\Lambda,\Omega)$ and where $\theta(t) = 1$ for $t \in [0,\frac12)$ and $\theta(\frac12) = 2$.
\end{theorem}

Let us emphasize that both endpoints $t=0$ and $t = \min\{s,1-s\}$ are included in \autoref{thm:Dirichlet}. These cases are of particular interest, as they illustrate how little regularity of $f,g$ is needed to obtain quantitative convergence rates and how much regularity suffices to obtain the fastest possible rates.

\begin{itemize}
    \item The case $t=0$ is particularly striking, since already the natural assumptions for the well-posedness of the nonlocal Dirichlet problem in the energy space $H^s(\bbR^n)$
    \begin{align*}
            f\in H^{-s}(\Omega)     \qquad\text{and}\qquad g\in H^s(\bbR^n)
    \end{align*} 
    suffice to obtain a quantitative convergence rate. This is in stark contrast to the local case, where convergence in $L^2(\Omega)$ need not be uniform with respect to $f \in H^{-1}(\Omega)$, even if $g \equiv 0$.
\smallskip
    \item  At $t=\min\{s,1-s\}$, we obtain convergence rates with the best possible powers of $\eps$, as we show in Section~\ref{sec:sharpness}. Remarkably, to achieve this we merely need $f \in L^2(\Omega)$ for $s \le \frac12$, and for $s > \frac12$ we may even allow for distributional source terms. More precisely, we have
    $$
    \begin{array}{c@{\qquad}c@{\qquad}c@{\qquad}c}
        & f & g & \text{rate} \\[4pt]
        \hline
        \rule{0pt}{15pt}
        s<\frac12 & L^2(\Omega) & H^{2s}(\bbR^n)
        & \eps^{2s} \\[6pt]
        s=\frac12 & L^2(\Omega) & H^1(\bbR^n)
        & \eps(1+|\ln\eps|)^2 \\[6pt]
        s>\frac12 & H^{1-2s}(\Omega) & H^1(\bbR^n)
        & \eps^{2-2s}
    \end{array}
    $$

    \item For $s\neq\frac12$, the intermediate rates in \eqref{eq:rates-Dirichlet}  corresponding to $0<t<\min\{s,1-s\}$ follow by interpolation. Interestingly, for $s=\frac12$, we obtain a smaller logarithmic correction than would follow from this argument.
\end{itemize}

\begin{remark}
    In case $s=t=\frac12$, the logarithmic correction in \eqref{eq:rates-Dirichlet} can be improved if a little more regularity of the data is assumed. More precisely, we prove that if $f\in H^\gamma(\Omega)$ and 
$g\in H^{1+\gamma}(\bbR^n)$ for some $\gamma>0$, then
\begin{equation}\label{eq:critical}
\|u_\eps-\overline u\|_{L^2(\Omega)}
\leq c\eps(1+|\ln\eps|)^{3/2}
\big(\|f\|_{H^\gamma(\Omega)}
+\|g\|_{H^{1+\gamma}(\bbR^n)}\big),
\end{equation}
where $c=c(n,\Lambda,\gamma,\Omega)$. In particular, we recover the convergence rate obtained in \cite[Theorem~1.1]{KNW26} under much weaker assumptions on $f,g$.
\end{remark}

\begin{remark}
\label{remark:HsVs}
      Interestingly, to obtain quantitative homogenization rates, some regularity of the exterior data $g$, such as the assumption $g\in H^{s+t}(\R^n)$, is needed even far away from $\partial\Omega$. In fact, while qualitative homogenization holds for any fixed  $g\in \mathcal H^s(\Omega)$ (see Section \ref{sec:prelim} for the definition), the convergence can be arbitrarily slow, even if $f\equiv0$ and $g\in \mathcal H^r(\Omega)$ for every $r\in(0,1)$. The reason is that these spaces do not control oscillations of the exterior data away from the boundary, which may interact with the oscillations of the coefficients. We refer to  Section \ref{sec:sharpness} for a counterexample.
\end{remark}

\begin{remark}
    In \autoref{cor:whole-space}, we also establish quantitative
    homogenization estimates for the resolvent problem in the whole
    space. More precisely, for $t\in[0,\min\{s,1-s\}]$ and
    $f\in H^{-s+t}(\bbR^n)$, we obtain $L^2$ convergence
    rates of order $\eps^{\min\{s,1-s\}+t}$. This extends the result of \cite[Theorem~5.1]{PSSZ24} to distributional source terms and removes the logarithmic correction in  case $s=\frac12$.
\end{remark}

Another contribution of this paper is to establish the optimality of the convergence rates in \autoref{thm:Dirichlet}. In Section~\ref{sec:sharpness}, we construct examples showing that the rates are sharp for the entire range of $s$ and $t$, including the logarithmic corrections in case $s=\frac12$. 
Moreover, we show that the exponent $\frac32$ in
\eqref{eq:critical} is optimal even for smooth data.

In addition, we establish sharp convergence rates in the energy space $H^s(\bbR^n)$ (see \autoref{thm.conv.opt}).

Let us finally compare our results with  \cite{KNW26}, where we improved upon the earlier results of \cite{CCKW24}. In
\cite[Theorem~1.1]{KNW26}, we obtained the  rates from \autoref{thm:Dirichlet} corresponding to $t=\min\{s,1-s\}$ for $s\neq\frac12$ and \eqref{eq:critical} for $s=\frac12$, assuming that $\partial \Omega \in C^{1,\alpha}$, $K$ is H\"older continuous,
$f\in C^{1,\alpha}(\overline\Omega)$ and
$g\in W^{1,\infty}(\bbR^n)$.
Here we recover these rates in bounded Lipschitz domains with merely measurable coefficients and under substantially weaker regularity assumptions on the data.

\subsection{Neumann problem}

To illustrate the scope of our approach, we now turn to the nonlocal Neumann problem, for which we obtain, to the best of our knowledge, the first quantitative periodic homogenization results.

We consider the Neumann operator associated with $L_\eps$ given by
\begin{align}
\label{eq:Neumann-operator-intro}
    N_\eps u(y):=\int_\Omega
    \frac{u(y)-u(x)}{|x-y|^{n+2s}}
    K\left(\frac{x}{\eps},\frac{y}{\eps}\right)\,dx,
    \qquad y\in\bbR^n\setminus\overline\Omega
\end{align}
and denote by $\overline N$ the corresponding Neumann operator associated with $\overline L$ (see \cite{DGLZ12,DROV17}).

Establishing an analog of the bilinear form estimates \eqref{eq:bf-est-intro} for the Neumann problem is considerably more involved.  Indeed, recall that the associated bilinear form is given by
\begin{align}
\label{eq:bf-neumann-intro}
    a_{\eps,N}(u,v):=\frac12
    \iint_{\bbR^{2n}\setminus(\Omega^c\times\Omega^c)}
    \frac{(u(x)-u(y))(v(x)-v(y))}{|x-y|^{n+2s}}
    K\left(\frac{x}{\eps},\frac{y}{\eps}\right)\,dx\,dy.
\end{align}
The restriction of the domain of integration in
\eqref{eq:bf-neumann-intro} requires a separate treatment of
the periodicity cells intersecting its boundary. An additional
difficulty arises from the fact that the oscillating coefficient
also enters the Neumann condition itself.

Nevertheless, we obtain a bilinear form estimate with the same powers of $\eps$ as in \eqref{eq:bf-est-intro} (see \autoref{thm.bilinear.neu}). The same duality argument as in the Dirichlet case then yields our second main result.

\begin{theorem}\label{thm:Neumann}
    Let $\Omega \subset \R^n$ be a bounded Lipschitz domain. Let $s\in(0,1)$ and $t\in[0,\min\{s,1-s\}]$.
    Let $u_\eps$ and $\overline{u}$ be weak solutions to
    \begin{equation*}
    \left\{\begin{aligned}
    L_\eps u_\eps&=f&&\quad\text{in }\Omega,\\
    N_\eps u_\eps&=0&&\quad\text{in }\bbR^n\setminus\Omega,
    \end{aligned}\right.
    \qquad
    \left\{\begin{aligned}
    \overline L\overline u&=f&&\quad\text{in }\Omega,\\
    \overline N\overline u&=0&&\quad\text{in }\bbR^n\setminus\Omega,
    \end{aligned}\right.
    \end{equation*}
    where $\int_\Omega u_\eps\,dx=\int_\Omega\overline u\,dx=0$
    and $f\in \mathcal H^{-s+t}(\Omega) := (H^{s-t}(\Omega))'$ with $\langle f,1\rangle=0$.
    Then we have
    \[
    \|u_\eps-\overline u\|_{L^2(\Omega)}
    \leq c\|f\|_{\mathcal H^{-s+t}(\Omega)}
    \begin{cases}
    \eps^{s+t},&s<\frac12,\\
    \eps^{1/2+t},&s=\frac12,\\
    \eps^{1-s+t},&s>\frac12
    \end{cases}
    \]
    for some constant $c=c(n,s,\Lambda,t,\Omega)$.
\end{theorem}

Note that for $s\neq\frac12$, the convergence rates in \autoref{thm:Neumann} coincide with those in \autoref{thm:Dirichlet} for the entire range of $t$.

A striking difference arises, however, in case $s=\frac12$. For the Neumann problem we obtain
\begin{align*}
    \|u_\eps-\overline u\|_{L^2(\Omega)}
    \leq c\eps\|f\|_{L^2(\Omega)}
\end{align*}
already for $f\in L^2(\Omega)$. Recall that in the Dirichlet case the logarithmic correction in  \eqref{eq:critical} is optimal even for smooth data.
This discrepancy is a consequence of the global Sobolev regularity of solutions to the homogenized Neumann problem, which is better than the one of the Dirichlet problem.
Indeed, for $s=\frac12$, we establish the global estimate
\begin{align*}
    \|\overline u\|_{H^1(\Omega)}
    \leq c\|f\|_{L^2(\Omega)}
\end{align*}
in Lipschitz domains. For the Dirichlet problem, such an estimate fails even in the unit ball with $f\equiv 1$ and $g\equiv 0$ (see \cite[(1.3)--(1.4)]{BN23}).

More generally, in \autoref{lem.diff.neu} we establish global Sobolev regularity estimates for the Neumann problem for the fractional Laplacian for all $s\in(0,1)$, which we believe is of independent interest. We refer to \cite{DRVW26} for an optimal boundary regularity result in H\"older spaces in $C^{1,1}$ domains (see also \cite{AFNRO23}).

Moreover, in Section~\ref{sec:sharpness} we construct examples showing that the convergence rates in \autoref{thm:Neumann} for $t=\min\{s,1-s\}$ are optimal for every $s\in(0,1)$, even for smooth coefficients and if $\Omega=B_1$.

\subsection{Strategy of the proof}
\label{sec:strategy}

In this section, we explain the main ideas underlying our
approach and contrast them with those used in quantitative homogenization for local operators.

\medskip
\subsubsection{Comparison with the local case}

To better understand the role of nonlocality in our approach,
it is instructive to compare \eqref{eq:bf-est-intro} with its
local counterpart. Note that also for second-order elliptic operators
\begin{align*}
        L_{A,\eps}=-\mathrm{div}(A(x/\eps)\nabla\cdot),
    \qquad
    L_{\overline A}=-\mathrm{div}(\overline A\nabla\cdot),
    \qquad
    \overline A:=\int_{\mathbb T^n}A(x)\,dx,
\end{align*}
where $A$ is bounded, uniformly elliptic and periodic, one can quantify the error made when replacing the oscillating coefficients by their averages in the associated bilinear form. Indeed, since $A-\overline A$ is periodic and has zero mean, we may write
$$
    A_{ij}(x/\eps)-\overline A_{ij}
    =\eps\partial_k\big(F_{kij}(x/\eps)\big)
$$
for suitable bounded periodic functions $F_{kij}$. Thus, integration by parts yields
\begin{align*}
    \langle L_{A,\eps}u,v\rangle
    -\langle L_{\overline A}u,v\rangle
    &=\int_{\bbR^n}\big(A(x/\eps)-\overline A\big)
    \nabla u\cdot\nabla v\,dx\\
    &=-\eps\int_{\bbR^n}F_{kij}(x/\eps)
    \big(\partial_{kj}u\,\partial_i v
    +\partial_j u\,\partial_{ki}v\big)\,dx,
\end{align*}
and consequently
\begin{align}
\label{eq:bf-local}
    \big|\langle L_{A,\eps}u,v\rangle
    -\langle L_{\overline A}u,v\rangle\big|
    \leq c\eps\|u\|_{H^2(\bbR^n)}\|v\|_{H^2(\bbR^n)}.
\end{align}

However, there are two fundamental differences between
\eqref{eq:bf-local} and \eqref{eq:bf-est-intro}.
\begin{itemize}
    \item The operator $L_{\overline A}$ is in general not the
    homogenized operator. Indeed, for $n=1$ the homogenized
    coefficient is given by the harmonic mean of $A$
    (see \cite[Theorem~5.5]{CD99}).

    \item In contrast to \eqref{eq:bf-est-intro}, additional regularity beyond $H^1$
    is required for \emph{both} $u$ and $v$ to obtain a uniform
    quantitative estimate of the form \eqref{eq:bf-local}. More precisely, by interpolation, \eqref{eq:bf-local} yields
    \begin{align*}
        \big|\langle (L_{A,\eps}-L_{\overline A})u,v\rangle\big|
        \lesssim\eps^{\min\{\alpha-1,\beta-1\}}
        \|u\|_{H^\alpha(\bbR^n)}
        \|v\|_{H^\beta(\bbR^n)}
    \end{align*}
    for any $\alpha,\beta\in[1,2]$. The exponent $\min\{\alpha-1,\beta-1\}$ is optimal in general.\footnote{
    For $n=1$, take $v_\eps(x)=\eps^\beta F(x/\eps)u'(x)$, where $F$ is periodic and satisfies $F'=A-\overline A$. Then $(v_\eps)_\eps$ is bounded in $H^\beta(\bbR)$, while by periodicity $\eps^{1-\beta}\langle(L_{A,\eps}-L_{\overline A})u,v_\eps\rangle \to\|A-\overline A\|_{L^2(\mathbb T)}^2
    \|u'\|_{L^2(\bbR)}^2$.}
\end{itemize}

Both of these issues can be overcome by introducing correctors.
Indeed, one has
\begin{align*}
    \big|\big\langle
L_{A,\varepsilon}\big(u+\varepsilon\chi(\cdot/\varepsilon)
\cdot\nabla S_\varepsilon u\big)
-L_{A_{\mathrm{hom}}}u,v
\big\rangle\big|
\lesssim\varepsilon^t
\|u\|_{H^{1+t}(\mathbb R^n)}
\|v\|_{H^1(\mathbb R^n)} \qquad \forall t \in [0,1],
\end{align*}
where $A_{\mathrm{hom}}$, $\chi$ and $S_\eps$ denote the
homogenized matrix, the periodic correctors and a standard
mollification operator at scale $\eps$, respectively.

The situation is entirely different in the nonlocal case.
Here the homogenized coefficient $\overline K$ is simply the
average of $K$, and we obtain an analogous estimate
\emph{without introducing any correctors}. Indeed, taking $\alpha=s+t$ and $\beta=s$
in \eqref{eq:bf-est-intro}, we obtain
\begin{align}
\label{eq:bf-one-sided}
    \big|\langle (L_\eps-\overline L)u,v\rangle\big|
    \lesssim \eps^t
    \|u\|_{H^{s+t}(\bbR^n)}\|v\|_{H^s(\bbR^n)} \qquad \forall t\in[0,\min\{s,1-s\}].
\end{align}

\subsubsection{From the bilinear form estimate to homogenization
rates}

Let us now illustrate how \eqref{eq:bf-est-intro} leads to sharp
homogenization rates for the Dirichlet problem when $g\equiv 0$. Testing the difference of the two equations for $u_\eps$ and $\overline u$ with $u_\eps-\overline u$, we obtain by ellipticity and
\eqref{eq:bf-one-sided}
\begin{align*}
    \|u_\eps-\overline u\|_{H^s(\bbR^n)}^2
    \lesssim \langle(\overline L-L_\eps)\overline u,
    u_\eps-\overline u\rangle \lesssim \eps^t\|\overline u\|_{H^{s+t}(\bbR^n)}
    \|u_\eps-\overline u\|_{H^s(\bbR^n)}.
\end{align*}

To gain a further factor of $\eps^\sigma$, we employ an
Aubin--Nitsche duality argument, where we let $v$ solve
$\overline Lv=u_\eps-\overline u$ in $\Omega$ with zero exterior
data. Writing $u_\eps=\overline u+(u_\eps-\overline u)$, we now apply the general bilinear form estimate \eqref{eq:bf-est-intro} to obtain
\begin{align*}
    \|u_\eps-\overline u\|_{L^2(\Omega)}^2
    =\langle(\overline L-L_\eps)v,u_\eps\rangle\lesssim \eps^\sigma\|v\|_{H^{s+\sigma}(\bbR^n)}
    \big(\eps^t\|\overline u\|_{H^{s+t}(\bbR^n)}
    +\|u_\eps-\overline u\|_{H^s(\bbR^n)}\big).
\end{align*}

This reduces the proof of a convergence rate of order
$\eps^{t+\sigma}$ to establishing global Sobolev regularity
estimates of the following form:
\begin{align}
\label{eq:sobolev-strategy}
    \|\overline u\|_{H^{s+t}(\bbR^n)}
    \lesssim\|f\|_{H^{-s+t}(\Omega)},
    \qquad
    \|v\|_{H^{s+\sigma}(\bbR^n)}\lesssim\|u_\varepsilon-\bar u\|_{H^{-s+\sigma}(\Omega)}
    \lesssim\|u_\eps-\overline u\|_{L^2(\Omega)}.
\end{align}
For $s\neq\frac12$, these estimates hold for any $t$ as in
\autoref{thm:Dirichlet} and $\sigma=\min\{s,1-s\}$ (see \autoref{lem.diff}).

Let us highlight three features of the above argument.
\begin{itemize}
    \item Both regularity estimates in \eqref{eq:sobolev-strategy}
    concern solutions to the homogenized equation. In particular,
    no large-scale regularity estimates for $u_\eps$ are needed.

    \item The gain of $\eps^\sigma$ from the duality argument
    persists even for $t=0$. This explains why we obtain
    quantitative convergence rates already for $f\in H^{-s}(\Omega)$. A crucial difference to the local case is that \eqref{eq:bf-one-sided} allows us to exploit the regularity of $v$ without introducing any correctors.

    \item An important feature of our approach is that it directly applies to Lipschitz domains. Indeed, to obtain the best possible powers of $\eps$ in \eqref{eq:rates-Dirichlet}, we require at most $H^{s+\sigma}$ regularity of solutions to the homogenized equation. Since $s+\sigma = \min\{1,2s\}$ lies strictly below the borderline exponent\footnote{Recall that global $H^{s+1/2}$ regularity fails in general even for smooth domains and smooth data.} $s+\frac12$  whenever $s\neq\frac12$, this regularity is already available in Lipschitz domains \cite{BLN24}. The fact that we reach this threshold precisely when $s =\frac12$ gives rise to the logarithmic correction in \eqref{eq:rates-Dirichlet}. Moreover, the absence of correctors allows us to dispense with boundary layer estimates.
\end{itemize}

\subsubsection{Proof of the bilinear form estimate}

Let us now explain how to prove \eqref{eq:bf-est-intro}. Recall that 
\begin{align*}
    \langle(L_\eps-\overline L)u,v\rangle
    =\frac12\iint_{\bbR^{2n}}
    \frac{(u(x)-u(y))(v(x)-v(y))}{|x-y|^{n+2s}}
    \left(K\left(\frac{x}{\eps},\frac{y}{\eps}\right)
    -\overline K\right)\,dx\,dy.
\end{align*}
The first important observation is that the contribution from
$|x-y|\lesssim\eps$ can be estimated directly by the right-hand side of \eqref{eq:bf-est-intro} using merely the Sobolev regularity of $u$ and $v$.

It remains to estimate the nonsingular part of the bilinear form, which is well defined even on $L^2(\bbR^n)$ and is particularly well suited for periodic averaging. Indeed, for $|x-y|\gg\eps$,
the weight $|x-y|^{-n-2s}$ varies little over each pair of cells, while the average of $K(x/\eps,y/\eps)-\overline K$ vanishes over each such pair. The idea is thus
to replace $u$ and $v$ by their respective cell averages.
More precisely, we introduce
\begin{align*}
    P_\eps u:=\sum_{p\in\eps\mathbb Z^n}
    u_p\chi_{\eps\mathbb T^n(p)},
    \qquad
    u_p:=\dashint_{\eps\mathbb T^n(p)}u(x)\,dx, \qquad \text{where} \qquad \eps\mathbb T^n(p):=p+\left(-\frac{\eps}2,\frac{\eps}2\right]^n.
\end{align*}
To control the error arising from this approximation, we combine Poincar\'e inequalities on each cell with an $L^2$ estimate for the
nonsingular part of $L_\eps$ (see \autoref{lem.trunc}).

In this way, upon replacing $u$ and $v$ by $P_\eps u$ and $P_\eps v$,
respectively, we essentially reduce the problem to estimating
the discrete bilinear form
\begin{align*}
    \sum_{\substack{q\in\eps\mathbb Z^n\\|q|\gg\eps}}
    \sum_{p\in\eps\mathbb Z^n}
    (u_p-u_{p-q})(v_p-v_{p-q})c_{p,q},
\end{align*}

where, setting $J(z):=|z|^{-n-2s}$, we have
\begin{align*}
    c_{p,q} =\frac12\int_{\eps\mathbb T^n}
    \int_{\eps\mathbb T^n}
    \big(K(x/\eps,y/\eps)-\overline K\big)
    J(q+x-y)\,dy\,dx.
\end{align*}

The crucial observation is that by the definition of
$\overline K$ and the symmetry of $K$, we have
\begin{align*}
    \int_{\eps\mathbb T^n}\int_{\eps\mathbb T^n}
    \big(K(x/\eps,y/\eps)-\overline K\big)
    \big(J(q)+\nabla J(q)\cdot(x-y)\big)\,dy\,dx=0,
\end{align*}
Thus, by Taylor's theorem, we gain an additional factor
of $(\eps/|q|)^2$, i.e.,
\begin{align*}
    |c_{p,q}|\lesssim\eps^{2n+2}|q|^{-n-2s-2}.
\end{align*}
This additional decay in $|q|$ allows us to exploit the Sobolev regularity of $u$ and $v$ to estimate the discrete bilinear form, yielding the desired estimate \eqref{eq:bf-est-intro}.

We refer to Section \ref{sec:Dirichlet-form} for the full proof of \eqref{eq:bf-est-intro}. The corresponding estimate for the Neumann problem (see Section \ref{sec:Neumann-form}) is considerably more involved, since additional difficulties arise from the cells intersecting $\partial \Omega$.

\subsection{Discussion of the literature}

The homogenization of nonlocal equations has received considerable attention in recent years.
For operators of the form \eqref{eq:operator-intro}, Kassmann, Piatnitski and Zhizhina \cite{KPZ19} established qualitative homogenization of the resolvent problem on the whole space for $f\in L^2(\bbR^n)$, without deriving an explicit rate of convergence.
See also \cite{JHMZ26} for more general kernels, \cite{CCKW21} for operators with random coefficients and \cite{CCKW25} for random conductance models on $\mathbb Z^n$.
For the homogeneous Dirichlet problem in bounded Lipschitz domains, the results of Bellido and Evgrafov \cite{BE21} imply convergence in $L^2(\Omega)$ for each fixed $f\in H^{-s}(\Omega)$. In this respect, \autoref{thm:Dirichlet} provides a quantitative counterpart to their result. More recently, Braides, Mannella and Schiavoni Piazza \cite{BMS26} studied the interplay between periodic homogenization and the nonlocal-to-local limit $s\to1$ for fractional energies.

Quantitative $L^2$ convergence results on the whole space were established by Piatnitski, Sloushch, Suslina and Zhizhina \cite{PSSZ24} using spectral methods for the resolvent problem with merely measurable coefficients.
For $s\neq\frac12$ and $f\in L^2(\Omega)$, we recover these rates in bounded Lipschitz domains for both the Dirichlet and Neumann problems, without any additional regularity assumption on $K$.
In the borderline case $s=\frac12$, our approach removes the logarithmic loss in \cite{PSSZ24} already on the whole space (see \autoref{cor:whole-space}).
The resulting rate $\eps$ also holds for the Neumann problem by \autoref{thm:Neumann}, whereas for the Dirichlet problem a logarithmic loss is unavoidable even for smooth data.
For higher-order approximations on the whole space involving correctors, see \cite{PSSZ26,CCKW26}.

In bounded $C^{1,1}$ domains, Chen, Chen, Kumagai and Wang \cite{CCKW24} established $L^1$ convergence rates for the homogeneous Dirichlet problem with $C^2$ coefficients and sufficiently regular right-hand sides.
For the same data, \autoref{thm:Dirichlet} doubles the exponent of $\eps$ and controls the error in the stronger $L^2(\Omega)$ norm.
In bounded Lipschitz domains, the $L^2$ estimates in \cite{CCKW24} yield the same powers of $\eps$ as ours under the assumption that $\overline u\in C^2_c(\Omega)$.
This assumption rules out the natural boundary behavior of $\overline u$, which typically vanishes like the $s$-th power of the distance to the boundary.
In \cite{KNW26} we removed this restriction and allowed for nonzero exterior data, assuming that $\Omega$ is a bounded $C^{1,\alpha}$ domain and that $K$ is H\"older continuous under simultaneous translations of its two arguments.
Here we recover these rates under significantly weaker assumptions on $\Omega$, $K$ and the data, as discussed before.

Let us finally compare our results with those for local second-order elliptic equations in divergence form.
There is an extensive literature on quantitative stochastic homogenization for such equations, see for instance~\cite{AKM17,GO17,AKM19,GNO21}.
We focus here on the periodic setting, which is treated in detail in the monograph of Shen \cite{Shen18}.

In bounded $C^{1,1}$ domains, Griso \cite{Gri06} and Suslina \cite{Sus13D,Sus13N} established the optimal $L^2$ convergence rate of order $\eps$ for $f\in L^2(\Omega)$ and homogeneous Dirichlet or Neumann data.
In bounded Lipschitz domains, Kenig, Lin and Shen \cite{KLS12} and Xu \cite{Xu16} obtained the same rate up to logarithmic corrections,  allowing also for nonzero boundary data.
 It is worth pointing out that the treatment of
Lipschitz domains in \cite{KLS12,Xu16} is highly nontrivial
and requires a delicate analysis of the solution behavior
at the boundary. In contrast, in our proof of \autoref{thm:Dirichlet}, the Lipschitz regularity of $\partial\Omega$ enters only through the global Sobolev regularity estimates for the homogenized equation.

Another striking difference between local and nonlocal
homogenization concerns the regularity of the source term. Again for local second-order elliptic operators, Birman and Suslina \cite{BS04} obtained convergence rates on the whole space even for right-hand sides $f\in H^{-r}(\bbR^n)$ with $0<r<1$.
An analogous interpolation argument based on the $L^2$ estimate in \cite{Sus13D} yields the corresponding convergence rates for the homogeneous Dirichlet problem in bounded $C^{1,1}$ domains.
The restriction $r<1$ is essential even for homogeneous Dirichlet data.
Indeed, by duality, uniform convergence in $L^2(\Omega)$ for right-hand sides bounded in $H^{-1}(\Omega)$ would imply strong convergence of the gradients in $L^2(\Omega)$ for every fixed $f\in L^2(\Omega)$.
Such strong convergence fails in general even in one dimension, see for instance~\cite[Remark~8.4]{CD99}.
This highlights a genuinely nonlocal feature of \autoref{thm:Dirichlet} and \autoref{thm:Neumann}.
For both problems we obtain an explicit $L^2$ convergence rate that depends on $f$ only through its $H^{-s}(\Omega)$ norm.
Thus, the regularity of $f$ needed for well-posedness already suffices for quantitative homogenization.

\subsection{Outline}
In Section \ref{sec:prelim}, we introduce our notation and the weak formulations of the Dirichlet and Neumann problems.
In Section \ref{sec:regularity}, we establish the global Sobolev regularity estimates
for solutions to the homogenized equations.
Section \ref{sec.Dir} is devoted to the proof of the bilinear form estimate \eqref{eq:bf-est-intro} and the proof of \autoref{thm:Dirichlet}.
In Section \ref{sec:Neumann}, we extend our approach to the Neumann problem and prove \autoref{thm:Neumann}.
Finally, in Section \ref{sec:sharpness}, we construct examples demonstrating the sharpness of our convergence rates.

\subsection{Acknowledgments}
Kyeongbae Kim and Marvin Weidner were supported by the Deutsche Forschungsgemeinschaft (DFG,
German Research Foundation) under Germany's Excellence Strategy - EXC-2047/1 - 390685813 and through the CRC 1720 ``Analysis of criticality: from complex phenomena to models and estimates'', 539309657.
Simon Nowak was supported by the Deutsche
Forschungsgemeinschaft (DFG, German Research Foundation) - SFB 1283/2 2021 - 317210226.

\subsection{AI statement}
The main ideas of this paper emerged from discussions with
ChatGPT~6.2. We subsequently worked through the arguments,
refined them and streamlined the proofs. The exposition of
the proofs and the interpretation of the results are entirely our own.

\section{Preliminaries}
\label{sec:prelim}
Throughout the paper,  $c\geq1$ denotes a universal constant. In addition, if the constant $c$ depends on $n,s,\Lambda$, we write $c=c(n,s,\Lambda)$.

For a bounded domain $\Omega$ and $r>0$, we define a set $B_r(\Omega)$ by
\begin{equation*}
    B_r(\Omega)\coloneqq \{x\,:\, \mathrm{dist}(x,\Omega)< r\}. 
\end{equation*}
In addition, we write $d_\Omega(x)\coloneqq \mathrm{dist}(x,\partial\Omega)$ for a bounded domain $\Omega$.

For a Banach space $X$ with dual space $X'$, we denote by $\langle f,g\rangle_{X,X'}$ or simply by $\langle f,g\rangle$ the dual pairing between $f\in X$ and $g\in X'$. For the nonlocal operator $L_\eps$, by a slight abuse of notation, we write for $u,v\in H^s(\bbR^n)$,
\begin{align*}
    \langle L_\eps u,v\rangle=\frac12\int_{\bbR^{2n}}\frac{(u(x)-u(y))(v(x)-v(y))}{|x-y|^{n+2s}}K\left(\frac{x}\eps,\frac{y}\eps\right)\,dx\,dy.
\end{align*}

We introduce the notions of the weak solutions and the corresponding notation for the Dirichlet and Neumann problems in the following two subsections.

\subsection{Dirichlet problem}

We introduce some relevant notation that will be needed to prove our main result for the Dirichlet problem.

\begin{itemize}
\item Let $\mathbb{T}^n\coloneqq (-\frac12,\frac12]^n$ and $a\mathbb{T}^n(p)\coloneqq p+(-\frac{a}2,\frac{a}2]^n$ for $a>0$ and $p\in\bbR^n$.
    \item For a given coefficient $K$, we write
    \begin{align*}
        \overline{K}(x)\coloneqq \int_{\mathbb{T}^n}K(x,x-z)\,dz,\quad \overline{K}&\coloneqq \int_{\mathbb{T}^n}\overline{K}(x)\,dx.
    \end{align*}
    \item Given a kernel $K=K(x,y)$, we define the nonlocal operator $L_{K,\eps}$ and its homogenized operator $\overline{L}$ by
    \begin{align*}
    L_{K,\eps} u(x)&\coloneqq\int_{\bbR^n}\frac{u(x)-u(x-z)}{|z|^{n+2s}}K\left(\frac{x}\eps,\frac{x-z}\eps\right)\,dz,\quad \overline{L} u(x)\coloneqq \int_{\bbR^n}\frac{u(x)-u(x-z)}{|z|^{n+2s}}\overline{K}\,dz.
\end{align*}
In addition, we write $L_K\coloneqq L_{K,1}$.
\end{itemize}
Now we are ready to state a precise notion of the weak solution to the Dirichlet problem.
\begin{definition}
    Let $g\in H^s(\bbR^n)$ and $f\in H^{-s}(\Omega)$. We say that $u\in H^s(\bbR^n)$ is a weak solution to
     \begin{equation}\label{sec2:Dir.eq}
\left\{
\begin{alignedat}{3}
L_Ku&=f&&\qquad \mbox{in  $\Omega$}, \\
u&=g&&\qquad  \mbox{in $\bbR^n\setminus \Omega$},
\end{alignedat} \right.
\end{equation}
if for any $v\in H^s(\bbR^n)$ with $v=0$ in $\bbR^n\setminus \Omega$,
\begin{align*}
    \frac12\iint_{\bbR^{2n}}\frac{(u(x)-u(y))(v(x)-v(y))}{|x-y|^{n+2s}}K(x,y)\,dx\,dy=\langle f,v\rangle.
\end{align*}
\end{definition}
Note that there is a unique weak solution $u$ to \eqref{sec2:Dir.eq} via the standard variational method. 

\subsection{Neumann problem}

We introduce some relevant notation that will be needed to prove our main result for the Neumann problem.
\begin{itemize}
\item For a bounded domain $\Omega$, we write 
\begin{align*}
    \mathcal{C}\Omega\coloneqq \bbR^{2n}\setminus ((\bbR^n\setminus\Omega)\times(\bbR^n\setminus\Omega)).
\end{align*}
    \item Given $u : \R^n \to \R$, we write for $y\in \bbR^n\setminus{\Omega}$,
\begin{align*}
    N_{K,\eps} u(y)\coloneqq \int_{\Omega}\frac{(u(y)-u(x))}{|x-y|^{n+2s}}K\left(\frac{x}{\eps},\frac{y}{\eps}\right)\,dx,\quad \overline{N}_{\overline{K}}u(y)\coloneqq \int_{\Omega}\frac{(u(y)-u(x))}{|x-y|^{n+2s}}\overline{K}\,dx.
\end{align*}
These are the nonlocal Neumann operators associated to $K(\cdot/\eps,\cdot/\eps),\overline K$. In addition, we set $N_K\equiv N_{K,1}$.
\item Given $u: {\Omega}\to \bbR$, we define the extension operators $E_\eps,E$ such that $N_\eps \circ E_\eps u = \overline N \circ E u = 0$ by
\begin{equation}\label{defn.extension}
\begin{aligned}
    &E_{\eps}u(y)\coloneqq \int_{\Omega}\frac{u(x)}{|x-y|^{n+2s}}K\left(\frac{x}{\eps},\frac{y}{\eps}\right)\,dx\left(\int_\Omega\frac{K\left(\frac{x}{\eps},\frac{y}{\eps}\right)\,dx}{|x-y|^{n+2s}}\right)^{-1},\\
    & {E}u(y)\coloneqq \int_{\Omega}\frac{u(x)}{|x-y|^{n+2s}}\,dx\left(\int_\Omega\frac{\,dx}{|x-y|^{n+2s}}\right)^{-1}.
\end{aligned}
\end{equation}
Moreover, for $x\in {\Omega}$, we set $E_\eps u(x)=Eu(x)=u(x)$.
\item We define the fractional Sobolev space ${\mathcal{H}}^s(\Omega)$ by 
\begin{align*}
    {\mathcal{H}}^s(\Omega)\coloneqq \left\{u:\bbR^n\to\bbR\,:\, [u]_{{\mathcal{H}}^s(\Omega)}+\|u\|_{L^2(\Omega)}<\infty,\right\},
\end{align*}
where $[u]_{{\mathcal{H}}^s(\Omega)}\coloneqq \iint_{\mathcal{C}\Omega}\frac{|u(x)-u(y)|^2}{|x-y|^{n+2s}}\,dx\,dy$. In the literature, this space is also often denoted as $V^s(\Omega | \R^n)$ (see \cite{FKV15}).  In addition, we write ${\mathcal{H}}^0(\Omega)={L}^2(\Omega)$.
\item Next, we define the following dual space ${\mathcal{H}}^{-s}(\Omega)\coloneqq (H^s(\Omega))'$.
\end{itemize}
We now state a precise definition of the weak solution to the Neumann problem.

\begin{definition}
  Let $f\in {\mathcal H}^{-s}(\Omega)$ with $\langle f,1\rangle=0$. We say that $u \in \mathcal H^s(\Omega)$ is a weak solution to 
    \begin{equation}\label{defn.neu}
\left\{
\begin{alignedat}{3}
L_Ku&=f&&\qquad \mbox{in  $\Omega$}, \\
N_Ku&=0&&\qquad  \mbox{in $\bbR^n\setminus \Omega$},
\end{alignedat} \right.
\end{equation}
if for any $v\in \mathcal{H}^s(\Omega)$,
\begin{align*}
    \frac12\iint_{\mathcal{C}\Omega}\frac{(u(x)-u(y))(v(x)-v(y))}{|x-y|^{n+2s}} K(x,y) \,dx\,dy=\langle f,v\rangle .
\end{align*}

\end{definition}
Here, we slightly abuse notation and write $\langle f,v\rangle := \langle f,v|_\Omega\rangle$.
Note that by the standard variational method, there is a unique weak solution $u\in \mathcal{H}^s(\Omega)$ with $\int_\Omega u=0$ to \eqref{defn.neu}.

\section{Global Sobolev regularity}
\label{sec:regularity}

In this section, we provide global higher differentiability results of the fractional Laplace equation with Dirichlet and with Neumann boundary conditions. We crucially rely on these results to establish optimal convergence rates. While the corresponding results for the Dirichlet problem follow immediately from \cite{BN23,BLN24} by interpolation, we establish them from scratch for the nonlocal Neumann problem.

\subsection{Dirichlet problem}

First, we give the regularity result for the Dirichlet problem of the fractional Laplace equation.
\begin{lemma}\label{lem.diff}
    Let $\Omega$ be a Lipschitz domain and let $u$ be a weak solution to 
     \begin{equation*}
\left\{
\begin{alignedat}{3}
(-\Delta)^su&=f&&\qquad \mbox{in  $\Omega$}, \\
u&=g&&\qquad  \mbox{in $\bbR^n\setminus \Omega$},
\end{alignedat} \right.
\end{equation*}
where $f\in L^2(\Omega)$ and $g\in H^{1,\alpha}(\bbR^n)$ for some $\alpha>0$. Then we have the following:
\begin{itemize}
    \item Let $s\neq\frac12$. We have 
    \begin{align*}
        \|u\|_{H^{\min\{2s,1\}}(\bbR^n)}\leq c(\|f\|_{H^{\min\{1-2s,0\}}(\Omega)}+\|g\|_{H^{\min\{2s,1\}}(\bbR^n)}),
    \end{align*}
    where $c=c(n,s,\Omega)$ and we write $H^0(\Omega)=L^2(\Omega)$.
    \item Let $s=\frac12$. For any $\delta\in(0,1)$, we have
    \begin{align*}
        \|u\|_{H^{1-\delta}(\bbR^n)}\leq c\delta^{-1}(\|f\|_{L^2(\Omega)}+\|g\|_{H^{1}(\bbR^n)}),
    \end{align*}
    where the constant $c=c(n,\Omega)$. Moreover, if $f\in H^\alpha(\bbR^n)$, then we have 
    \begin{align*}
        \|u\|_{H^{1-\delta}(\bbR^n)}\leq c\delta^{-\frac12}(\|f\|_{H^\alpha(\Omega)}+\|g\|_{H^{1,\alpha}(\bbR^n)}),
    \end{align*}
    where the constant $c=c(n,s,\alpha,\Omega)$.
\end{itemize}
\end{lemma}
\begin{proof}
    The proof is based on interpolation arguments together with the regularity results from \cite{BN23} and \cite{BLN24}. 

    First, by \cite[Theorem 3.1]{BLN24} and \cite[Theorem 1.10]{BN23}, we have for any weak solution $v$ to $\overline{L}v=f$ in $\Omega$ with $v=0$ in $\Omega^c$, 
    \begin{equation}\label{diff:interpol1}
    \begin{aligned}
        &\|v\|_{B^{s+\frac12}_{2,\infty}(\bbR^n)}\leq c\|f\|_{B^{-s+\frac12}_{2,1}(\Omega)},\\
        &\|v\|_{B^{1-\delta}_{2,\infty}(\bbR^n)}\leq c\delta^{-\frac12}\|f\|_{L^2(\Omega)}\quad\text{if }s=\frac12
    \end{aligned}
    \end{equation}
    for some constant $c=c(n,s,\Omega,\Lambda)$, where $\delta\in(0,1)$ and the definition of the Besov space $B^{\sigma}_{p,q}$ is given in \cite{BLN24}.  Moreover, by the standard energy estimate, we have 
    \begin{align}\label{diff:interpol2}
        \|v\|_{B^{s}_{2,2}(\bbR^n)}\leq c\|f\|_{B^{-s}_{2,2}(\bbR^n)}.
    \end{align}
    Thus, using the interpolation between the first inequality in \eqref{diff:interpol1} and \eqref{diff:interpol2}, we have 
    \begin{align}\label{diff:ineq1}
        \|v\|_{H^{\min\{2s,1\}}(\bbR^n)}=\|v\|_{B^{\min\{2s,1\}}_{2,2}(\bbR^n)}\leq c\|f\|_{B^{-2s+\min\{2s,1\}}_{2,2}(\Omega)}.
    \end{align}
    Now, the first claim follows from a combination of \eqref{diff:ineq1}, $\|f\|_{B^{-2s+\min\{2s,1\}}_{2,2}(\Omega)}\leq c\|f\|_{H^{\min\{1-2s,0\}}(\Omega)}$, and the fact that
    \begin{equation*}
       \|(-\Delta)^{s}g\|_{B^{-2s+\min\{2s,1\}}_{2,2}(\Omega)}\leq  c(n,s)\|g\|_{H^{\min\{2s,1\}}(\bbR^n)}.
    \end{equation*}
    For the second claim, we observe from \cite{BN23} that for any $v=0$ in $\Omega^c$ and $\delta\in(0,1)$,
    \begin{equation}\label{lem.diff:ineq2}
        \|v\|_{H^{1-\delta}(\bbR^n)}\leq c\delta^{-\frac12}\|v\|_{B^{1}_{2,\infty}(\bbR^n)}\quad\text{and}\quad \|v\|_{H^{1-\delta}(\bbR^n)}\leq c\delta^{-\frac12}\|v\|_{B^{1-\frac\delta2}_{2,\infty}(\bbR^n)}.
    \end{equation}
    where $c=c(n)$. Moreover, we have 
    \begin{equation}\label{lem.diff:ineq3}
    \begin{aligned}
       &\|(-\Delta)^{1/2}g\|_{L^2(\Omega)}\leq  c(n)\|g\|_{H^{1}(\bbR^n)}\\
       &\|(-\Delta)^{1/2}g\|_{B^{0}_{2,1}(\Omega)}\leq c(n,\alpha)\|(-\Delta)^{1/2}g\|_{B^{\alpha}_{2,2}(\Omega)}\leq  c(n,\alpha)\|g\|_{H^{1+\alpha}(\bbR^n)}.
    \end{aligned}
    \end{equation} Thus, using \eqref{lem.diff:ineq2}, \eqref{lem.diff:ineq3} and \eqref{diff:interpol1}, we prove the second and third claims. This completes the proof.
\end{proof}

\subsection{Neumann problem}

Next, we prove an analog of \autoref{lem.diff} for the Neumann problem.
\begin{lemma}\label{lem.diff.neu}
    Let $\Omega$ be a Lipschitz domain and let $u$ be the weak solution to 
     \begin{equation}\label{lem.diff.neu:eq}
\left\{
\begin{alignedat}{3}
(-\Delta)^su&=f&&\qquad \mbox{in  $\Omega$}, \\
Nu&=0&&\qquad  \mbox{in $\bbR^n\setminus \Omega$},\\
\int_{\Omega}u\,dx&=0&&,
\end{alignedat} \right.
\end{equation}
where $f\in \mathcal{H}^{\min\{1-2s,0\}}(\Omega)$ with $\langle f,1\rangle=0$ and $Nu(y)\coloneqq \int_{\Omega}\frac{u(y)-u(x)}{|x-y|^{n+2s}}\,dx$. Then we have 
    \begin{align*}
        \|u\|_{H^{\min\{2s,1\}}(\Omega)}\leq c\|f\|_{\mathcal{H}^{\min\{1-2s,0\}}(\Omega)},
    \end{align*}
    where $c=c(n,s,\Omega)$.
\end{lemma}
In contrast to \autoref{lem.diff}, we obtain $H^1(\Omega)$ regularity when $s=\frac12$. This explains why we have no logarithmic loss in the convergence rate for the Neumann problem compared to the one for the Dirichlet problem in that case (see \eqref{thm.conv.opt.main2} and \eqref{thm.neumann:mainL2}).

When $s\neq\frac12$, the proof is based on a different quotient and a variational argument as in \cite{Sav98,BLN24}.
When $s=\frac12$, the same method only yields $H^{\alpha}$ regularity for any $\alpha\in(0,1)$. Hence, we use a different argument in this case. The main idea is to show that the localized function $u\phi$, where $\phi\in C_c^\infty(B_2(\Omega))$ with $\phi\equiv1$ in $B_1(\Omega)$, solves the equation in the whole space with error terms and to prove that those error terms have finite $L^2$ norms by employing the Neumann boundary condition.


\begin{proof}
We use two different arguments depending on the range of $s\in(0,1)$ that $s\neq\frac12$ and $s=\frac12$.
\begin{itemize}[leftmargin=*]
    \item Let $s\neq\frac12$. Let  $\mathcal{O}_\rho(x)$ be the admissible inward vectors defined by
    \begin{align}\label{lem.neu.diff:defn.inwad}
        \mathcal{O}_\rho(x)\coloneqq \{h\in \bbR^n\,:\,|h|\leq \rho,\, (B_{2\rho}(x)\cap \Omega)+th\subset \Omega,\text{ for any }t\in [0,1]\}
    \end{align}
    for $\rho>0$ and $x\in\bbR^n$. As the domain $\Omega$ is Lipschitz, there exist $\rho=\rho(n,\Omega)\in (0,1]$, $\theta=\theta(n,\Omega)\in(0,\pi]$ and a map $\mathbf{n}:\overline{\Omega}\to S^{n-1}$ such that for any $x\in\overline{\Omega}$, there is a cone
    \begin{align*}
        C_\rho(\mathbf{n}(x),\theta)=\{h\in \bbR^n\,:\, |h|<\rho,\, h\cdot \mathbf{n}(x)\geq |h|\cos\theta\}\subset \mathcal{O}_\rho(x).
    \end{align*}
    Now, for any $x_0\in \Omega$, we define a translation operator $T_{h,x_0}$ by
    \begin{align*}
        T_{h,x_0}u(x)\coloneqq u(x+h\varphi_{x_0}(x)),
    \end{align*}
    where $\varphi_{x_0}\in C_c^\infty(B_{2\rho}(x_0))$ with $\varphi_{x_0}\equiv1$ in $B_\rho(x_0)$. Moreover, for 
    \begin{equation}\label{lem.diff.neu:defn.shx0}
    S_{h,x_0}\coloneqq I+h\varphi_{x_0}
    \end{equation} with $h\in O_\rho(x_0)$ and $|h|\leq \frac{\rho}{M}$ for some large constant $M=M(n,\Omega)\geq2$, we have
    \begin{align}\label{lem.diff.neu:localiz}
       S_{h,x_0}(\Omega)\subset \Omega, \quad |I-\nabla S_{h,x_0}^{-1} |\leq c|h|,\quad ||\det(\nabla S_{h,x_0}^{-1})|-1|\leq c|h|,\quad\frac1c\leq \frac{|x-y|}{|S_{h,x_0}(x)-S_{h,x_0}(y)|}\leq c
    \end{align}for some constant $c=c(n,\Omega)$. 
    Then we are going to prove that for any $x_0\in\Omega$ and $h\in \mathcal{O}_{\frac\rho M}(x_0)$,
    \begin{align}\label{lem.diff.neu:main.sneq12}
        \|u-T_{h,x_0}u\|^2_{H^s(\Omega)}\leq c(|h|\|u\|^2_{{H}^s(\Omega)}+|\langle u-T_hu,f\rangle|)
    \end{align}
for some constant $c=c(n,s,\Omega)$. To this end, first we recall the extension operator $E$ given by \eqref{defn.extension} and the fact that $Eu(y)=u(y)$, as $u$ is the solution to \eqref{lem.diff.neu:eq}. Now using \eqref{lem.neumann.ext:ineq0} with $K(x/\eps,y/\eps)$ replaced by $1$ and the fact that $S_{h,x_0}(\Omega)\subset \Omega$ for $h\in \mathcal{O}_{\frac{\rho}M}(x_0)$, we have
\begin{align*}
    (E(T_{h,x_0}u),E(T_{h,x_0}u))_N\leq (T_{h,x_0} (Eu),T_{h,x_0}(Eu))_N,
\end{align*}
where $(u,u)_N\coloneqq \iint_{\mathcal{C}\Omega}\frac{|u(x)-u(y)|^{2}}{|x-y|^{n+2s}}\,dx\,dy$.
Using it and the change of variables together with \eqref{lem.diff.neu:localiz}, we deduce
\begin{align}\label{lem.diff.neu:diff.change}
    (E(T_hu),E(T_hu))_N\leq (1+c|h|)(Eu,Eu)_N
\end{align}
for some constant $c=c(n,s,\Omega)$, where we write $T_h\equiv T_{h,x_0}$. 
Thus, using this, the equation and the first  claim in \autoref{lem.neumann.ext}, we have for any $h\in \mathcal{O}_{\frac{\rho}{M}}(x_0)$,
\begin{align*}
    [T_hu-u]^2_{H^s(\Omega)}&\leq (E(T_hu-u),E(T_hu-u))_N\\
    &=(E(T_hu),E(T_hu))_N-(Eu,Eu)_N-2(E(T_hu-u),Eu)_N\\
    &\leq c(|h|\|u\|^2_{H^s(\Omega)}+|\langle T_hu-u,f\rangle|).
\end{align*}
In addition, we have
\begin{align*}
    \|T_hu-u\|^2_{L^2(\Omega)}&=\|T_hu-u-(T_hu-u)_{\Omega}\|^2_{L^2(\Omega)}+c|(T_hu)_{\Omega}|^2\\
    &\leq c[T_hu-u]^2_{H^s(\Omega)}+\left|\frac{c}{|\Omega|}\int_{S_{h,x_0}(\Omega)}u(y) |\det (\nabla S_{h,x_0})|^{-1}\right|^2\\
    &\leq c([T_hu-u]^2_{H^s(\Omega)}+|h|\|u\|^2_{L^2(\Omega)}),
\end{align*}
where we have used $\int_\Omega u=0$, \eqref{lem.diff.neu:localiz}, H\"older's inequality and $\frac{|S_{h,x_0}(\Omega)\setminus \Omega|+|\Omega\setminus S_{h,x_0}(\Omega) |}{|\Omega|}\leq c|h|$. Thus, combining the above two inequalities yields \eqref{lem.diff.neu:main.sneq12}. By following the same argument as in the proof of \cite[Thoerme 3.4]{BLN24} together with \eqref{lem.diff.neu:main.sneq12} and \cite[Proposition 3.1]{BLN24} to handle the last term given in the right-hand side of \eqref{lem.diff.neu:main.sneq12}, we derive for $f\in B^{-s+\frac12}_{2,1}(\Omega)$ with $\langle f,1\rangle=0$,
\begin{equation*}
    \begin{aligned}
        \|u\|_{B^{s+\frac12}_{2,\infty}(\Omega)}\leq c\|f\|_{B^{-s+\frac12}_{2,1}(\Omega)}.
    \end{aligned}
    \end{equation*}
Moreover, by the standard energy estimate, if $f\in \mathcal{H}^{-s}(\Omega)$ with $\langle f,1\rangle=0$, then
\begin{align*}
    \|u\|_{H^s(\Omega)}\leq c\|f\|_{\mathcal{H}^{-s}(\Omega)}.
\end{align*}
Now using the interpolation as in the proof of \autoref{lem.diff}, we get the desired estimate. 
    \item Let $s=\frac12$. Fix a small constant $\eps>0$ and a cutoff function $\phi\in C_c^\infty(B_2(\Omega))$ with $\phi\equiv1 $ in $B_1(\Omega)$. As $u$ solves \eqref{lem.diff.neu:eq}, we may assume $u(y)=Eu(y)$.  Moreover, by \autoref{lem.neumann.ext}, we have $\phi u\in H^1(\bbR^n)$ when $u\in H^1(\Omega)$. Now, we assume that the solution $u$ is continuous up to the boundary and $u\in H^1(\Omega)$. Later we will remove such assumptions by approximation.

    First, we are going to find a equation solved by the localized function $v\coloneqq u\phi$. Using the fact that $Eu=u$, we observe that $v\coloneqq u\phi$ is a solution to 
    \begin{align*}
        (-\Delta)^{\frac12}v=g\quad\text{in }\bbR^n,
    \end{align*}
    where 
    \begin{align*}
        g(x)\coloneqq\begin{cases}
            \phi (-\Delta)^{\frac12}u+u(-\Delta)^{\frac12}\phi+\int_{\bbR^n}\frac{(u(x)-u(y))(\phi(x)-\phi(y))}{|x-y|^{n+1}}\,dy&\quad\text{in }\Omega,\\
            u(x)(\phi(x)-1)\int_{\Omega}\frac{\,dy}{|x-y|^{n+1}}-\int_{\bbR^n\setminus \Omega}\frac{v(x)-v(y)}{|x-y|^{n+1}}\,dy&\quad\text{in }\bbR^n\setminus \Omega.
        \end{cases}
    \end{align*}
    Thus, if we prove for any $\eps\in(0,1)$,
    \begin{align}\label{lem.diff.neu:s=1/2.main}
        \|g\|_{L^2(\bbR^n)}\leq c\eps\|u\|_{H^1(\Omega)}+c_\eps \|f\|_{L^2(\Omega)},
    \end{align}
    then by the standard regularity theory of the fractional Laplace equation, we have 
    \begin{align*}
        \|v\|_{H^1(\bbR^n)}\leq c\|g\|_{L^2(\bbR^n)}\leq c\eps\|u\|_{H^1(\Omega)}+c_\eps \|f\|_{L^2(\Omega)},
    \end{align*}
    where $c=c(n,\Omega)$ and $c_\eps=c_\eps(n,\Omega,\eps)$.
    In addition, by taking $\eps$ sufficiently small and using the definition of $v$, we have 
    \begin{align}\label{lem.diff.neu:almost}
        \|u\|_{H^1(\Omega)}\leq c\|f\|_{L^2(\Omega)}.
    \end{align}
    Therefore, it suffices to show \eqref{lem.diff.neu:s=1/2.main}. 

\noindent
\textbf{Estimate of $\|g\|_{L^2(\Omega)}$.} First, by \autoref{lem.neumann.ext} together with the fact that $Eu=u$ and the standard energy estimate, we have
    \begin{align*}
        \|u\|_{H^{\frac12}(B_2(\Omega))}\leq c\|u\|_{H^{\frac12}(\Omega)}\leq c\|f\|_{L^2(\Omega)}. 
    \end{align*} Moreover for $x\in \bbR^n\setminus \Omega$ and $\alpha>0$, we have
\begin{align}\label{lem.diff.neu:s=1/2.dist}
  \frac{1}{ c(n,\alpha,\Omega)}\frac1{d_\Omega(x)^{\alpha}(1+d_\Omega(x))^n}\leq  \int_{\Omega}\frac{\,dy}{|x-y|^{n+\alpha}}\leq \frac{c(n,\alpha,\Omega)}{d_\Omega(x)^{\alpha}(1+d_\Omega(x))^n},
\end{align}
which implies 
\begin{equation}\label{lem.diff.neu:s=1/2.ineq1}
    \sup_{y\in \bbR^n\setminus B_1(\Omega)}|u(y)|\leq c\|u\|_{L^2(\Omega)}.
\end{equation}
    Now using the $H^{\frac12}$ estimate of $u$, \eqref{lem.diff.neu:s=1/2.ineq1} and the fact that $\phi \in C_c^\infty(B_2(\Omega))$, we derive
    \begin{align*}
        \|g\|_{L^2(\Omega)}\leq c(\|f\|_{L^2(\Omega)}\|\phi\|_{L^2(\Omega)}+\|u\|_{L^2(\Omega)}\|\phi\|_{C^2(\Omega)}+\|u\|_{H^{\frac12}(B_2(\Omega))}\|\phi\|_{H^{\frac12}(B_2(\Omega))})\leq c\|f\|_{L^2(\Omega)},
    \end{align*}
    where $c=c(n,\Omega)$.

\noindent
\textbf{Estimate of $\|g\|_{L^2(\bbR^n\setminus\Omega)}$.} 
By $\phi\equiv 1$ in $B_1(\Omega)$ and \eqref{lem.diff.neu:s=1/2.ineq1}, we get 
\begin{align}\label{lem.diff.neu:est.gout}
    \left\|u(x)(\phi(x)-1)\int_\Omega\frac{\,dy}{|x-y|^{n+1}}\right\|_{L^2(\bbR^n\setminus \Omega)}\leq c\|u\|_{L^2(\Omega)}\left\|\int_\Omega\frac{\,dy}{|x-y|^{n+1}}\right\|_{L^2(\bbR^n\setminus B_1(\Omega))}\leq c\|u\|_{L^2(\Omega)}
\end{align}
    for some constant $c=c(n,\Omega)$. It remains to estimate the term $G(x)\coloneqq \int_{\bbR^n\setminus \Omega}\frac{v(x)-v(y)}{|x-y|^{n+1}}\,dy$. Since $\Omega$ is Lipschitz, there is the extension $w$ of $v$ such that $w=v$ in $\bbR^n\setminus \Omega$ and $\|w\|_{H^1(\bbR^n)}\leq c\|v\|_{H^1(\bbR^n\setminus \Omega)}$, where $c=c(n,\Omega)$. Then by the Fourier transform and \autoref{lem.diff.neu.aux}, we have 
    \begin{equation}\label{lem.diff.neu:est.G}
    \begin{aligned}
        \|G\|_{L^2(\bbR^n\setminus \Omega)}\leq \left\|\int_{\bbR^n}\frac{w(x)-w(y)}{|x-y|^{n+1}}\,dy\right\|_{L^2(\bbR^n)}+\left\|\int_{\Omega}\frac{w(x)-w(y)}{|x-y|^{n+1}}\,dy\right\|_{L^2(\bbR^n\setminus \Omega)}&\leq \|\nabla w\|_{L^2(\bbR^n)}\\
        &\leq c\|v\|_{H^1(\bbR^n\setminus \Omega)}.
    \end{aligned}
    \end{equation}
    Note from \autoref{lem.neumann.ext} and the construction of $\phi$ that 
    \begin{align}\label{lem.diff.neu:s=1/2.main00}
        \|v\|_{L^2(\bbR^n\setminus \Omega)}\leq c\|u\|_{L^2(B_2(\Omega))}\leq c\|u\|_{H^{\frac12}(\Omega)}\leq c\|f\|_{L^2(\Omega)}.
    \end{align}
    We are now going to prove for any $\eps\in(0,1)$,
    \begin{align}\label{lem.diff.neu:s=1/2.main0}
        \|\nabla v\|_{L^2(\bbR^n\setminus \Omega)}\leq c\eps\|\nabla u\|_{L^2(\Omega)}+c_\eps\|f\|_{L^2(\Omega)},
    \end{align}
    where $c=c(n,\Omega)$ and $c_\eps=c_\eps(n,\Omega,\eps)$. Let $\{Q_j\}_j$ be a collection of disjoint dyadic cubes such that for any $i$,
    \begin{align}\label{lem.diff.neu:s=1/2.cube}
      \bigcup_{j}Q_j=(\overline{\Omega})^c ,\quad \sqrt{n}\textit{l}(Q_j)\leq  \mathrm{dist}(Q_j,\partial\Omega)\leq 4\sqrt{n}\textit{l}(Q_j),\quad \sum_{j}\mbox{\Large$\chi$}_{Q_i}(y)\leq c(n),
    \end{align}
where $\textit{l}(Q_j)$ denotes the side length of the cube $Q_j$. Such a collection is obtained by the Whitney covering lemma. On this cube, by interpolation, we have
\begin{align*}
    \|\nabla v\|^2_{L^2(Q_j)}\leq c(\eps \textit{l}(Q_j))^{-2}\int_{Q_j}|v-(v)_{\Gamma_j}|^2\,dx+c(\eps \textit{l}(Q_j))^2\left\|\nabla^2 v\right\|^2_{L^2(Q_j)}\eqqcolon F_1(x)+F_2(x)
\end{align*}
for some constant $c=c(n)$, where $\Gamma_j\coloneqq 12\sqrt{n}Q_j\cap \partial\Omega$. As $u$ is continuous up to the boundary and $u$ is smooth away from the boundary by the definition of $Eu=u$, the function $F_1(x)$ and $F_2(x)$ are well defined.

To estimate $F_1(x)$, by the fact that $\Omega$ is Lipschitz together with \eqref{lem.diff.neu:s=1/2.cube}, we observe $|\Gamma_j|\geq \frac1c (\textit{l}(Q_j))^{n-1}\geq \frac{|x-y|^{n-1}}c$ for $x\in Q_j$ and $y\in \Gamma_j$. Thus, we have
\begin{align}\label{lem.diff.neu:s=1/2.F_1}
    F_1(x)\leq c(\eps \textit{l}(Q_j))^{-2}\int_{Q_j}\int_{\Gamma_j}\frac{|v(x)-v(y)|^2}{|x-y|^{n-1}}\,dy\,dx\leq c\eps^{-2}\int_{Q_j}\int_{\Gamma_j}\frac{|v(x)-v(y)|^2}{|x-y|^{n+1}}\,dy\,dx.
\end{align}
For $F_2(x)$, by \eqref{lem.diff.neu:s=1/2.cube}, we have 
\begin{align}\label{lem.diff.neu:s=1/2.F_2}
    F_2(x)\leq c\eps^{2}\int_{Q_j}|d_\Omega(x)\nabla^2v(x)|^2\,dx.
\end{align}
On the other hand, from the representation of $v$ by
\begin{align*}
    v(x)=\phi(x) \int_{\Omega}u(y) k(x,y)\,dy \quad\text{for }x\in\bbR^n\setminus \Omega,
\end{align*}
   where $k(x,y)\coloneqq \frac{1}{|x-y|^{n+1}}\left(\int_{\Omega}\frac{\,dz}{|x-z|^{n+1}}\right)^{-1}$, we have 
   \begin{align*}
       \nabla_x^2v(x)=\nabla_x^2\phi(x) \int_{\Omega}u(y) k(x,y)\,dy + 2\nabla_x \phi(x)\cdot \int_{\Omega}u(y)\nabla  k(x,y)\,dy+\phi(x)\int_{\Omega}u(y) \nabla_x ^2k(x,y)\,dy.
   \end{align*}
   Moreover, using the fact that $\int_\Omega k(x,y)\,dy=1$, we observe
   \begin{align*}
       \int_{\Omega}u(x)\nabla_xk(x,y)\,dy=u(x)\nabla_x\int_{\Omega}k(x,y)\,dy=0.
   \end{align*}
   Similarly, we observe $\int_{\Omega}u(x)\nabla^2_xk(x,y)\,dy=0$. Using these observations together with 
   \begin{align*}
       |\nabla _xk(x,y)|\leq c|x-y|^{-n-1}\quad\text{and}\quad
       |\nabla^2 _xk(x,y)|\leq cd_\Omega(x)^{-1}|x-y|^{-n-1}
   \end{align*}
   for $x\in B_2(\Omega)\setminus \Omega$ and $y\in\Omega$, we further estimate
   \begin{align*}
       |\nabla_x^2v(x)|\leq c\nabla^2\phi(x)\|u\|_{L^2(\Omega)}+2|\nabla_x \phi(x)| \int_{\Omega}\frac{|u(y)-u(x)|}{|x-y|^{n+1}}\,dy+2|\phi(x)| \int_{\Omega}d_\Omega(x)^{-1}\frac{|u(y)-u(x)|}{|x-y|^{n+1}}\,dy.
   \end{align*}
   Thus, plugging it into \eqref{lem.diff.neu:s=1/2.F_2} together with the fact that $\phi\equiv 0$ in $\bbR^n\setminus B_2(\Omega)$ yields
   \begin{align*}
       F_2(x)\leq c\eps^2\left(\|u\|^2_{L^2(\Omega)}\int_{Q_j}|\nabla^2\phi(x)|\,dx+\int_{Q_j}(|\nabla\phi(x)|+|\phi(x)|)\left(\int_{\Omega}\frac{|u(x)-u(y)|}{|x-y|^{n+1}}\right)^2\right).
   \end{align*}
   Thus using it, \eqref{lem.diff.neu:s=1/2.F_1} and \eqref{lem.diff.neu:s=1/2.cube}, we have 
   \begin{align*}
       \int_{\bbR^n\setminus \Omega}|\nabla v|^2\,dx&\leq c\eps^2\left(\|u\|^2_{L^2(\Omega)}+\int_{B_2(\Omega)\setminus \Omega}\left(\int_{\Omega}\frac{|u(x)-u(y)|}{|x-y|^{n+1}}\,dy\right)^2\,dx\right)\\
       &\quad+c\eps^{-2}\int_{\bbR^n\setminus \Omega}\int_{\partial\Omega}\frac{|v(x)-v(y)|^2}{|x-y|^{n+1}}\,dx\,dy.
   \end{align*}
   By considering the Sobolev extension $U$ of $u$ such that $u=U$ in $B_2(\Omega)$ and $\|U\|_{H^1(\bbR^n)}\leq c\|u\|_{H^1(B_2(\Omega))}$ and applying \autoref{lem.diff.neu.aux}, we have 
   \begin{align}\label{lem.diff.neu:est.g2}
        \int_{\bbR^n\setminus \Omega}|\nabla v|^2\,dx\leq c\eps^2\|\nabla u\|^2_{L^2(B_2(\Omega))}+c\|f\|^2_{L^2(\Omega)}+c\eps^{-2}\underbrace{\int_{\bbR^n\setminus \Omega}\int_{\partial\Omega}\frac{|v(x)-v(y)|^2}{|x-y|^{n+1}}\,dx\,dy}_{\eqqcolon J}.
   \end{align}
   For the estimate of $J$, we get 
\begin{equation}\label{lem.diff.neu:est.J}
\begin{aligned}
    J&\leq 2\int_{\bbR^n\setminus \Omega}\int_{\partial\Omega}\frac{|u(x)-u(y)|^2}{|x-y|^{n+1}}\,dx\,dy+2\int_{ \bbR^n\setminus B_1(\Omega)}\int_{\partial\Omega}\frac{|u(y)|^2|\phi(y)-1|^2}{|x-y|^{n+1}}\,dx\,dy\\
    &\leq 2\underbrace{\int_{ \bbR^n\setminus \Omega}\int_{\partial\Omega}\frac{|u(x)-u(y)|^2}{|x-y|^{n+1}}\,dx\,dy}_{\eqqcolon J_1}+c\|u\|^2_{L^2(\Omega)},
\end{aligned}
\end{equation}
where we have used the definition of $v=u\phi$ and \eqref{lem.diff.neu:s=1/2.ineq1}. For the term $J_1$, first we observe for each $x_0\in \partial\Omega$, we fix an admissible inner vector $n_{x_0}$ such that $ mn_{x_0}\in \mathcal{O}_\rho(x_0)$ for $m\in(0,\rho]$, the constant $\rho=\rho(n,\Omega)$ and the set $\mathcal{O}_\rho(x_0)$ are determined in at the beginning of the proof. Recall the diffeomorphism $S_{mn_{x_0},x_0}$ determined in \eqref{lem.diff.neu:defn.shx0} and assume that $m$ is sufficiently small. Then, as in \eqref{lem.diff.neu:diff.change}, 
we have for $x\in\partial\Omega$,
\begin{align*}
   & \left|\iint_{\mathcal{C}\Omega}\frac{|u(x)-u(y)|^2}{|x-y|^{n+1}}-\iint_{\mathcal{C}S_{mn_x,x}(\Omega)}\frac{|u(x)-u(y)|^2}{|x-y|^{n+1}}\right|\\
   &\leq \iint_{\mathcal{C}\Omega}\frac{|u(x)-u(y)|^2}{|x-y|^{n+1}}-\frac{1}{1+cm}\iint_{\mathcal{C}(\Omega)}\frac{|(u\circ S_{mn_x,x})(x)-(u\circ S_{mn_x,x})(y)|^2}{|x-y|^{n+1}}\\
   &\leq cm\iint_{\mathcal{C}\Omega}\frac{|u(x)-u(y)|^2}{|x-y|^{n+1}}+4\left|\int_{\Omega}(u(x)-(u\circ S_{mn_x,x})(x)+c_m)f(x)\,dx\right|
\end{align*}
for some constant $c=c(n,\Omega)$,
where $c_m=(u)_\Omega-(u\circ S_{mn_x,x})_{\Omega}$ and we have also used the fact that $\mathcal{C}S_{mn_x,x}(\Omega)\subset \mathcal{C}\Omega$. In addition, we have used the fact that the solution $u$ follows from the minimizer of the functional, which implies
\begin{align*}
    &\frac14\iint_{\mathcal{C}\Omega}\frac{|u(x)-u(y)|^2}{|x-y|^{n+2s}}-\int_\Omega fu\\
    &=\frac14\iint_{\mathcal{C}\Omega}\frac{|u(x)-u(y)|^2}{|x-y|^{n+2s}}-\int_\Omega f(u-(u)_{\Omega})\\
    &\leq \frac14\iint_{\mathcal{C}\Omega}\frac{|(u\circ S_{mn_x,x})(x)-(u\circ S_{mn_x,x})(y)|^2}{|x-y|^{n+2s}}-\int_\Omega f(u\circ S_{mn_x,x}-(u\circ S_{mn_x,x})_{\Omega}),
\end{align*}
where we have considered the mean zero function.
Thus, using the energy estimate, the fact that $u\in H^1(\Omega)$ and Young's inequality, we have for any $\delta>0$,
\begin{align*}
     \left|\iint_{\mathcal{C}\Omega}\frac{|u(x)-u(y)|^2}{|x-y|^{n+2s}}-\iint_{\mathcal{C}S_{mn_x,x}(\Omega)}\frac{|u(x)-u(y)|^2}{|x-y|^{n+2s}}\right|\leq cm(\delta \|\nabla u\|^2_{L^2(\Omega)}+c_\delta\|f\|^2_{L^2(\Omega)}).
\end{align*}
By dividing both sides by $m$ and taking $m\to0$ together with Fatou's lemma and the fact that $u$ is continuous up to the boundary, we deduce 
\begin{align*}
    \int_{\bbR^n \setminus \Omega}\int_{B_\rho(x)\cap\partial \Omega}\frac{|u(x)-u(y)|^2}{|x-y|^{n+2s}}\leq c(\delta \|\nabla u\|^2_{L^2(\Omega)}+c_\delta\|f\|^2_{L^2(\Omega)})
\end{align*}
 for some constant $c=c(n,\Omega)\geq1$
where we have also used the fact that $\{x+tn_x\,:\, x\in B_{\frac\rho2}(x),\, 0<t<m\}\subset \Omega\setminus  S_{mn_x,x}(\Omega)$ and $\{x+tn_x\,:\, x\in B_{\frac\rho2}(x),\, 0<t<m\}\times \Omega^c\subset \mathcal{C}\Omega\setminus \mathcal{C} S_{mn_x,x}(\Omega)$. Thus, by the covering argument, we have 
\begin{align*}
    J_1\leq c(\delta \|\nabla u\|^2_{L^2(\Omega)}+c_\delta\|f\|^2_{L^2(\Omega)}),
\end{align*}
where $c=c(n,\Omega)$ and $c_\delta(n,\Omega,\delta)$. Combining it, \eqref{lem.diff.neu:est.J} and \eqref{lem.diff.neu:est.g2} together with \autoref{lem.neumann.ext} and the fact that $Eu=u$ and taking $\delta=\eps^4$, we deduce \eqref{lem.diff.neu:s=1/2.main0}. Therefore, plugging \eqref{lem.diff.neu:s=1/2.main00} and \eqref{lem.diff.neu:s=1/2.main0} into \eqref{lem.diff.neu:est.G} together with \eqref{lem.diff.neu:est.gout} and the estimate of $\|g\|_{L^2(\Omega)}$ yields \eqref{lem.diff.neu:s=1/2.main}. Thus, under the assumption that $u\in C(\overline{\Omega})\cap H^1(\Omega)$, we establish \eqref{lem.diff.neu:almost}.

We now remove such an assumption by approximation. First, given a Lipschitz domain $\Omega$ and $f\in L^2(\Omega)$ with $\int_{\Omega}f=0$, there is a sequence $(\Omega_k)_k$ and 
$(f_k)_{k}$ such that $\partial\Omega_k\in C^{1,1}$, $\Omega\subset \Omega_k$, $|\Omega_k\setminus \Omega|\to 0$, $\int_{\Omega_k}f_k=0$, $f_k\in C^{1}(\Omega_k)$ and $\|f_k-f\mbox{\Large$\chi$}_{\Omega}\|_{L^2(\Omega_k)}\to0$. In addition, the domain $\Omega_k$ can be chosen so that their Lipschitz character is uniformly comparable to that of $\Omega$ (see \cite{Dok76} for more details). Let $u_k$ be the solution to \eqref{lem.diff.neu:eq} with $\Omega$ and $f$ replaced by $\Omega_k$ and $f_k$. Then by \cite{DRVW26}, we have $\nabla u_k\in L^\infty(\Omega)$ and $u_k\in C(\overline{\Omega})$. Hence applying \eqref{lem.diff.neu:almost}, we have 
\begin{align*}
    \|u_k\|_{H^1(\Omega_k)}\leq c\|f_k\|_{L^2(\Omega_k)},
\end{align*}
where $c=c(n,\Omega)$, as the constant $c$ determined in \eqref{lem.diff.neu:almost} depends  only on the dimension and the Lipschitz character of the domain $\Omega$. 

First, by the weak compactness theorem, we have, up to a subsequence, 
\begin{align*}
    u_k\to v \text{ in }L^2(\Omega)\quad\text{and}\quad  u_k\rightharpoonup v\text{ in }H^1(\Omega),
\end{align*}
which implies 
\begin{align}\label{last.s=1/2}
    \|v\|_{H^1(\Omega)}\leq c\|f\|_{L^2(\Omega)}.
\end{align}
Now we are going to prove that $v=u$ in $\Omega$. To this end, as $\int_{\Omega_k}u_k=0$ and $|\Omega_k\setminus \Omega|\to 0$, we have 
\begin{align}\label{s=1/2:mean}
    \int_\Omega v=0.
\end{align}
Next, using the equation, we observe for $\phi\in H^{\frac12}(\bbR^n)$
\begin{align*}
    \frac12\iint_{\mathcal{C}\Omega}\frac{(u_k(x)-u_k(y))(\phi(x)-\phi(y))}{|x-y|^{n+2s}}=\int_{\Omega} f_k\phi\,dx+\frac12\iint_{\mathcal{C}\Omega_k\setminus \mathcal{C}\Omega}\frac{(u_k(x)-u_k(y))(\phi(x)-\phi(y))}{|x-y|^{n+2s}}.
\end{align*}
On the other hand, by the energy estimates we have $\|u_k\|_{\mathcal{H}^s(\Omega_k)}\leq c\|f\|_{L^2(\Omega)}$, which implies $\iint_{\mathcal{C}\Omega_k}\frac{|u_k(x)-u_k(y)||\phi(x)-\phi(y)|}{|x-y|^{n+1}}\,dx\,dy\leq c$, where the constant $c$ is independent of $k$. Thus, up to a subsequence, we have $u_k\rightharpoonup v$ in $\mathcal{H}^s(\Omega)$. As $|\Omega_k\setminus \Omega|\to 0$, we have when $k\to\infty$
\begin{align}\label{lem.diff.neu:s=1/2.for}
     \frac12\iint_{\mathcal{C}\Omega}\frac{(v(x)-v(y))(\phi(x)-\phi(y))}{|x-y|^{n+2s}}=\int_{\Omega} f\phi\,dx
\end{align}
for $\phi\in H^{\frac12}(\bbR^n)$. Lastly, $u$ also satisfies \eqref{lem.diff.neu:s=1/2.for} so that we have for $\phi\in H^{\frac12}(\bbR^n)$,
\begin{align*}
    \frac12\iint_{\mathcal{C}\Omega}\frac{((u-v)(x)-(u-v)(y))(\phi(x)-\phi(y))}{|x-y|^{n+2s}}=0.
\end{align*}
Taking $\phi\in H^{\frac12}(\bbR^n)$ having the compact support in $\Omega^c$ together with the fact that $Nu(y)=0$ in $\bbR^n\setminus \Omega$, we have 
\begin{align}\label{s=1/2:neu}
    Nv(y)=N(v-u)(y)=0\quad\text{a.e., }y\in\bbR^n\setminus\Omega. 
\end{align}
By \eqref{s=1/2:mean}, \eqref{lem.diff.neu:s=1/2.for} and \eqref{s=1/2:neu} together with the uniqueness of the solution for the Neumann equation, we have $v=u$. Therefore, \eqref{last.s=1/2} implies the desired estimate when $s=\frac12$. 
\end{itemize} 
This completes the proof.
\end{proof}

We give an auxiliary lemma that was used in the proof of \autoref{lem.diff.neu}.
\begin{lemma}\label{lem.diff.neu.aux}
    Let $\Omega$ be a bounded Lipschitz domain and $w\in H^1(\bbR^n)$. Then we have 
    \begin{align}\label{lem.diff.neu.aux:main}
        \left\|\int_{\Omega}\frac{|w(x)-w(y)|}{|x-y|^{n+1}}\,dy\right\|_{L^2(\bbR^n\setminus \Omega)}\leq c\|\nabla w\|_{L^2(\bbR^n)}
    \end{align}
    for some constant $c=c(n,\Omega)$.
\end{lemma}
\begin{proof}
    First, we observe 
    \begin{align*}
        W(x)\coloneqq \int_{\Omega}\frac{|w(x)-w(y)|}{|x-y|^{n+1}}\,dy\leq\int_{0}^1\int_{\Omega}\frac{|\nabla w(tx+(1-t)y|}{|x-y|^{n}}\,dy\,dt.
    \end{align*}
    Using the change of variables and Fubini's theorem, we obtain
    \begin{align*}
        W(x)\leq \int_{0}^1\int_{tx+(1-t)\Omega}\frac{|\nabla w(y)|}{|x-y|^{n}}\,dy\,dt\leq  \int_{\bbR^n}\int_{0}^1\mbox{\Large$\chi$}_{\left\{\frac{y-tx}{1-t}\in\Omega\right\}}(y)\frac{|\nabla w(y)|}{|x-y|^{n}}\,dt\,dy.
    \end{align*}
    Note that when $x\in\bbR^n\setminus \Omega$ and $|x-y|<d_\Omega(x)$, then $\frac{y-tx}{1-t}=\frac{y-x}{1-t}+x\notin \Omega$ if $1-t>\frac{|y-x|}{d_\Omega(x)}$. Thus, we further estimate $W(x)$ as
    \begin{align*}
        W(x)\leq \int_{\bbR^n}\frac{|\nabla w(y)|}{|x-y|^{n}}\min\left\{1,\frac{|x-y|}{d_\Omega(x)}\right\}\,dy.
    \end{align*}
    Now, we are going to prove 
    \begin{align}\label{lem.diff.neu.aux:ineq0}
        \int_{\bbR^n}d_\Omega(y)^{-\frac12}\min\left\{1,\frac{|x-y|}{d_\Omega(x)}\right\}\frac{\,dy}{|x-y|^n}\leq cd_\Omega(x)^{-\frac12}
    \end{align}
    and
    \begin{align}\label{lem.diff.neu.aux:ineq1}
        \int_{\bbR^n}d_\Omega(x)^{-\frac12}\min\left\{1,\frac{|x-y|}{d_\Omega(x)}\right\}\frac{\,dx}{|x-y|^n}\leq cd_\Omega(y)^{-\frac12},
    \end{align}
    where $c=c(n,\Omega)$. If we have such estimates, then
    \begin{equation}\label{lem.diff.neu.aux:ineq11}
    \begin{aligned}
        \|W\|^2_{L^2(\bbR^n\setminus \Omega)}&\leq \int_{\bbR^n\setminus \Omega}\left(\int_{\bbR^n} \min\left\{1,\frac{|x-y|}{d_\Omega(x)}\right\} \frac{|\nabla w(y)|^2d_\Omega(y)^{\frac12}\,dy}{|x-y|^{n}}\right)\\
        &\qquad\times\left(\int_{\bbR^n}\min\left\{1,\frac{|x-y|}{d_\Omega(x)}\right\}\frac{ d_\Omega(y)^{-\frac12}\,dy}{|x-y|^{n}}\right)\,dx\\
        &\leq c\int_{\bbR^n\setminus \Omega}\int_{\bbR^n}\min\left\{1,\frac{|x-y|}{d_\Omega(x)}\right\}\frac{ d_\Omega(x)^{-\frac12}}{|x-y|^{n}}|\nabla w(y)|^2 d_\Omega(y)^{\frac12}\,dy\,dx\\
        &\leq c\int_{\bbR^n}|\nabla w|^2\,dy
    \end{aligned}
    \end{equation}
   for some constant $c=c(n,\Omega)$, where we have used H\"older's inequality, \eqref{lem.diff.neu.aux:ineq0}, Fubini's inequality and \eqref{lem.diff.neu.aux:ineq1}. This proves \eqref{lem.diff.neu.aux:main}. Therefore, it suffices to prove \eqref{lem.diff.neu.aux:ineq0} and \eqref{lem.diff.neu.aux:ineq1}.

    \noindent
    \textbf{Proof of \eqref{lem.diff.neu.aux:ineq0}. }First, we consider the case $|x-y|<d_\Omega(x)$. Then it suffices to estimate
        \begin{align*}
            \int_{|x-y|<d_\Omega(x)}d_\Omega(y)^{-\frac12}\min\left\{1,\frac{|x-y|}{d_\Omega(x)}\right\}\frac{\,dy}{|x-y|^n}&=d_\Omega(x)^{-1}\int_{\frac{d_\Omega(x)}2<|x-y|<d_\Omega(x)}\frac{d_\Omega(y)^{-\frac12}\,dy}{|x-y|^{n-1}}\\
            &\quad+d_\Omega(x)^{-1}\int_{|x-y|<\frac{d_\Omega(x)}2}\frac{d_\Omega(y)^{-\frac12}\,dy}{|x-y|^{n-1}}\eqqcolon I_1+I_2.
        \end{align*}
    For $I_1$, we have 
    \begin{align*}
        I_1\leq cd_\Omega(x)^{1-n}\int_{B_{d_\Omega(x)(x)}}d_\Omega(y)^{-\frac12}\,dy\leq cd_\Omega(x)^{-\frac12},
    \end{align*}
    where $c=c(n,\Omega)$. Next, using the fact that $d_\Omega(y)>\frac{d_\Omega(x)}{2}$ when $|x-y|<\frac{d_\Omega(x)}2$, we estimate $I_2$ as 
    \begin{align*}
        I_2\leq cd_\Omega(x)^{-\frac32}\int_{|x-y|<\frac{d_\Omega(x)}2}\frac{\,dy}{|x-y|^{n-1}}\leq cd_\Omega(x)^{-\frac12}.
    \end{align*}
    Combining $I_1$ and $I_2$ yields
    \begin{align}\label{lem.diff.neu.aux:ineq2}
        \int_{|x-y|<d_\Omega(x)}d_\Omega(y)^{-\frac12}\min\left\{1,\frac{|x-y|}{d_\Omega(x)}\right\}\frac{\,dy}{|x-y|^n}\leq cd_\Omega(x)^{-\frac12}
    \end{align}
    for some constant $c=c(n,\Omega)$. On the other hand, we get
    \begin{equation}\label{lem.diff.neu.aux:ineq22}
    \begin{aligned}
        \int_{|x-y|>d_\Omega(x)}d_\Omega(y)^{-\frac12}\min\left\{1,\frac{|x-y|}{d_\Omega(x)}\right\}\frac{\,dy}{|x-y|^n}&=\int_{|x-y|>d_\Omega(x)}\frac{d_\Omega(y)^{-\frac12}\,dy}{|x-y|^n}\\
        &=\sum_{k=0}^\infty\int_{2^kd_\Omega(x)<|x-y|\leq 2^{k+1}d_\Omega(x)}\frac{d_\Omega(y)^{-\frac12}\,dy}{|x-y|^n}\\
        &\leq c\sum_{k=0}^\infty (2^kd_\Omega(x))^{-n}\int_{B_{2^{k+1}d_\Omega(x)}(x)}d_\Omega(y)^{-\frac12}\\
        &\leq  c\sum_{k=0}^\infty (2^kd_\Omega(x))^{-\frac12}
    \end{aligned}
    \end{equation}
    for some constant $c=c(n,\Omega)$. Therefore, combining it with \eqref{lem.diff.neu.aux:ineq2} yields \eqref{lem.diff.neu.aux:ineq0}.

    \noindent
    \textbf{Proof of \eqref{lem.diff.neu.aux:ineq1}.} Note that as the integrand $d_\Omega(x)^{-\frac12}\min\left\{1,\frac{|x-y|}{d_\Omega(x)}\right\}\frac{1}{|x-y|^n}$ is not symmetric, we cannot directly deduce the desired estimate from \eqref{lem.diff.neu.aux:ineq0}. 
    
    First, we handle the case $|x-y|<d_\Omega(x)$. In this case, we observe $d_\Omega(y)\leq 2d_\Omega(x)$ so that
    \begin{equation}\label{lem.diff.neu.aux:ineq3}
    \begin{aligned}
        \int_{|x-y|<d_\Omega(x)}d_\Omega(x)^{-\frac12}\min\left\{1,\frac{|x-y|}{d_\Omega(x)}\right\}\frac{\,dx}{|x-y|^n}&=\sum_{k=0}^\infty \int_{E_k}\frac{d_\Omega(x)^{-\frac32}\,dy}{|x-y|^{n-1}}\\
        &\leq c \sum_{k=0}^\infty (2^kd_\Omega(y))^{-\frac32}  \int_{|x-y|<2^kd_\Omega(y)}\frac{\,dy}{|x-y|^{n-1}}\\
        &\leq c \sum_{k=0}^\infty (2^kd_\Omega(y))^{-\frac12}
    \end{aligned}
    \end{equation}
    where $E_k\coloneqq \{x\,:\, |x-y|<d_\Omega(x),\, 2^{k-1}d_\Omega(y)\leq d_\Omega(x)\leq 2^kd_\Omega(y)\}$. Next, we observe $|x-y|>\frac{d_\Omega(y)}2$ if $|x-y|>d_\Omega(x)$. Thus, as in \eqref{lem.diff.neu.aux:ineq22}, we have
    \begin{align*}
         \int_{|x-y|>d_\Omega(x)}d_\Omega(x)^{-\frac12}\min\left\{1,\frac{|x-y|}{d_\Omega(x)}\right\}\frac{\,dx}{|x-y|^n}&\leq \int_{|x-y|>\frac{d_\Omega(y)}2}d_\Omega(x)^{-\frac12}\frac{\,dx}{|x-y|^n}\leq cd_\Omega(y)^{-\frac12},
    \end{align*}
    where $c=c(n,\Omega)$. Now using it and \eqref{lem.diff.neu.aux:ineq3}, we obtain \eqref{lem.diff.neu.aux:ineq1}. 

    Since we have proved \eqref{lem.diff.neu.aux:ineq0} and \eqref{lem.diff.neu.aux:ineq1}, by \eqref{lem.diff.neu.aux:ineq11}, we complete the proof.
\end{proof}

\section{Quantitative homogenization of the Dirichlet problem}\label{sec.Dir}

In this section, we establish the optimal convergence rate for nonlocal homogenization problems with Dirichlet boundary conditions. We state the main result of this section, which immediately implies \autoref{thm:Dirichlet}.

\begin{theorem}\label{thm.conv.opt}
   Let $\Omega$ be a Lipschitz domain. Let $s\in(0,1)$ and let $u_\eps$ and $\overline{u}$ be weak solutions to 
    \begin{equation*}
\left\{\begin{aligned}
L_\eps u_\eps&=f&&\quad\text{in }\Omega,\\
u_\eps&=g&&\quad\text{in }\bbR^n\setminus\Omega,
\end{aligned}\right.
\qquad
\left\{\begin{aligned}
\overline L\overline u&=f&&\quad\text{in }\Omega,\\
\overline u&=g&&\quad\text{in }\bbR^n\setminus\Omega,
\end{aligned}\right.
\end{equation*}
where $f\in H^{-s}(\Omega)$ and $g\in H^{s}(\bbR^n)$. Then we have the following:
\begin{itemize}
\item If $g\in H^{\min\{2s,1\}}(\bbR^n)$, then we have 
\begin{align}\label{thm.conv.opt:main0}
    \|u_\eps-\overline{u}\|_{H^s(\bbR^n)}\leq c\left(\eps^{\min\{s,1-s\}}+\eps^{\frac12}(1+|\ln\eps|)\right)\left(\|f\|_{H^{\min\{1-2s,0\}}(\Omega)}+\|g\|_{H^{\min\{2s,1\}}(\bbR^n)}\right)
\end{align}
for some constant $c=c(n,s,\Lambda,\Omega)$, where we write $H^0(\Omega)=L^2(\Omega)$.
    \item Let $f\in H^{\alpha}(\Omega)$ and $g\in H^\beta(\bbR^n)$ for $\alpha\geq-s$ and $\beta\geq s$. Then we have
    \begin{equation}\label{thm.conv.opt:main1}
    \begin{aligned}
    \|u_\eps-\overline{u}\|_{L^2(\Omega)}\leq c\eps^{\theta-(2s-1)_+}(\|f\|_{H^{\alpha}(\Omega)}+\|g\|_{H^{\beta}(\bbR^n)})&\quad\text{if }s\neq\frac12,\\
    \|u_\eps-\overline{u}\|_{L^2(\Omega)}\leq c \eps^{\theta}(1+|\ln\eps|)^{\Theta}(\|f\|_{H^{\alpha}(\Omega)}+\|g\|_{H^{\beta}(\bbR^n)})&\quad\text{if }s=\frac12
\end{aligned}
\end{equation}
for some constant $c=c(n,s,\Lambda,\alpha,\beta,\Omega)$, where $\theta\coloneqq\min\{\alpha+2s,\beta,2s,1\}$, $\Theta=1$ if $\theta<1$ and $\Theta=2$ if $\theta=1$.
\item Let $s=\frac12$, $f\in H^\gamma(\Omega)$ and $g\in H^{1+\gamma}(\bbR^n)$ for some $\gamma>0$. Then we have
\begin{align}\label{thm.conv.opt.main2}
    \|u_\eps-\overline{u}\|_{L^2(\Omega)}\leq c\eps(1+|\ln\eps|)^{3/2}(\|f\|_{H^\gamma(\Omega)}+\|g\|_{H^{1+\gamma}(\bbR^n)})
\end{align}
for some constant $c=c(n,\Lambda,\gamma,\Omega)$.
\end{itemize}
\end{theorem}

As explained before, the core of the proof is an estimate for the bilinear form associated with the nonlocal Dirichlet problem.

We introduce the following notation:
\begin{align*}
    \langle u,v\rangle&\coloneqq \int_{\bbR^n}u(x)v(x)\,dx,\\
   a_\eps(u,v)&\coloneqq \langle L_{K,\eps}u,v\rangle,\quad \overline{a}(u,v)\coloneqq \langle \overline{L}u,v\rangle,\\
   b_\eps(u,v)&\coloneqq a_{\eps}(u,v)-\overline{a }(u,v),
\end{align*}
where we write
\begin{align*}
    \langle L_{K,\eps}u,v\rangle=\int_{\bbR^n}L_{K,\eps}u(x) v(x)\,dx=\frac12\iint_{\bbR^{2n}}\frac{(u(x)-u(x-z))(v(x)-v(x-z))}{|z|^{n+2s}}K\left(\frac{x}{\eps},\frac{x-z}{\eps}\right).
\end{align*}
Then, we observe
\begin{align*}
    b_\eps(u,v)=\frac12\int_{\bbR^n}\int_{\bbR^n}\frac{(u(x)-u(x-z))(v(x)-v(x-z))}{|z|^{n+2s}}\left(K\left(\frac{x}\eps,\frac{x-z}\eps\right)-\overline{K}\right)\,dy\,dx.
\end{align*}

This section is split into two parts. First, we prove an estimate for the blinear form. Second, we employ this estimate in a duality argument to conclude the proof of \autoref{thm.conv.opt}.

\subsection{Bilinear form estimate}
\label{sec:Dirichlet-form}

Now we present the main bilinear form estimates for \autoref{thm.conv.opt}.
\begin{proposition}\label{thm.bilinear}
    Let $u\in H^\alpha(\bbR^n)$ and $v\in H^\beta(\bbR^n)$ for $\alpha,\beta\in[s,\min\{2s,1\}]$. Then for any $\eps\in(0,1]$,
    \begin{align*}
        |b_\eps(u,v)|\leq c\eps^{\alpha+\beta-2s}\|u\|_{H^\alpha(\bbR^n)}\|v\|_{H^\beta(\bbR^n)},
    \end{align*}
    where $c=c(n,s,\Lambda,\alpha,\beta)$.
\end{proposition}
\begin{proof}
    Let $\xi\in C_c^\infty(B_{2\sqrt{n}})$ with $\xi\equiv 1$ in $B_{\sqrt{n}}$. Define truncated operators $T_{K,\eps}$ and ${T}_{\overline{K},\eps}$ by
    \begin{equation}\label{thm.bilinear:defn.T_{K,eps}}
    \begin{aligned}
        T_{K,\eps}u(x)&\coloneqq \int_{\bbR^n}\frac{u(x)-u(x-z)}{|z|^{n+2s}}K\left(\frac{x}\eps,\frac{x-z}\eps\right)\left(1-\xi\left(\frac{z}\eps\right)\right)\,dz,\\
        {T}_{\overline{K},\eps}u(x)&\coloneqq \int_{\bbR^n}\frac{u(x)-u(x-z)}{|z|^{n+2s}}\overline{K}\left(1-\xi\left(\frac{z}\eps\right)\right)\,dz
    \end{aligned}
    \end{equation}
    to see that 
    \begin{align}\label{equ0}
        b_\eps(u,v)=\langle (L_{K,\eps}-\overline{L})u,v\rangle=\langle (L_{K,\eps}-T_{K,\eps}-\overline{L}+{T}_{\overline{K},\eps})u,v\rangle+\langle (T_{K,\eps}-{T}_{\overline{K},\eps})u,v\rangle.
    \end{align}
    Then by the construction of $\xi$ and H\"older's inequality, we have
    \begin{equation}\label{thm.bilinear:ineq0}
    \begin{aligned}
        |\langle (L_{K,\eps}-T_{K,\eps}+\overline{L}-{T}_{\overline{K},\eps})u,v\rangle|&\leq c\left|\int_{\bbR^n} \int_{|z|<2\sqrt{n}\eps}\frac{|u(x)-u(x-z)||v(x)-v(x-z)|}{|z|^{n+2s}}\,dz\right|\\
        &\leq c\eps^{\alpha+\beta-2s}\|u\|_{H^\alpha(\bbR^n)}\|v\|_{H^\beta(\bbR^n)},
    \end{aligned}
    \end{equation}
    where $c=c(n,s,\Lambda,\alpha,\beta)$.
Thus, it remains to estimate the term $|\langle (T_{K,\eps}-{T}_{\overline{K},\eps})u,v\rangle|$. To this end, by introducing the function $P_\eps u$ defined by 
\begin{align}\label{thm.bilinear:defn.P_eps}
    P_\eps u\coloneqq \sum_{p\in\eps\Z^n}u_p\mbox{\large$\chi$}_{\{z\in \eps\mathbb{T}^n(p)\}}\quad\text{and}\quad u_p\coloneqq \dashint_{\eps\mathbb{T}^n(p)}u(x)\,dx,
\end{align}
we observe 
\begin{equation}\label{thm.bilinear:defn.J_i}
\begin{aligned}
     |\langle (T_{K,\eps}-{T}_{\overline{K},\eps})u,v\rangle|&\leq |\langle (T_{K,\eps}-{T}_{\overline{K},\eps})(u-P_\eps u),v-P_\eps v\rangle|+ |\langle(T_{K,\eps}-{T}_{\overline{K},\eps})u,v-P_\eps v\rangle|\\
     &\quad+|\langle u-P_\eps u,(T_{K,\eps}-{T}_{\overline{K},\eps}) v \rangle|+|\langle(T_{K,\eps}-{T}_{\overline{K},\eps})P_\eps u,P_\eps v\rangle|\eqqcolon \sum_{i=1}^4 J_i,
\end{aligned}
\end{equation}
where we used that $\langle(T_{K,\eps}-{T}_{\overline{K},\eps})(u-P_\eps u),v\rangle = \langle u-P_\eps u,(T_{K,\eps}-{T}_{\overline{K},\eps}) v \rangle$ since $T_{K,\eps}-{T}_{\overline{K},\eps}$ is symmetric in $L^2(\R^n)$.
First, as $1-\xi(z/\eps)=0$ in $|z|<\eps$, using H\"older's inequality, we have 
\begin{align*}
    |J_1|\leq c\eps^{-2s}\|u-P_\eps u\|_{L^2(\bbR^n)}\|v-P_\eps v\|_{L^2(\bbR^n)}
\end{align*}
for some constant $c=c(n,s,\Lambda)$. Next, by the following estimate
\begin{align}\label{thm.bilinear:u-P_epsu}
    \|u-P_\eps u\|_{L^2(\bbR^n)}=\left(\sum_{p\in \eps\Z^n}\int_{\eps\mathbb{T}^n(p)}|u-u_p|^2\,dx\right)^{\frac12}\leq c\eps^{\alpha}\left(\sum_{p\in \eps\Z^n}[u]^2_{H^\alpha(\eps\mathbb{T}^n(p))}\right)^{\frac12}\leq  c\eps^\alpha\|u\|_{H^\alpha(\bbR^n)},
\end{align}
we further estimate $J_1$ as 
\begin{align*}
    J_1\leq c\eps^{\alpha+\beta-2s}\|u\|_{H^\alpha(\bbR^n)}\|v\|_{H^\beta(\bbR^n)}
\end{align*}
for some constant $c=c(n,s,\Lambda,\alpha,\beta)$.

Now using \autoref{lem.trunc}, we have 
\begin{align*}
    J_2+J_3\leq c\eps^{\alpha+\beta-2s}\|u\|_{H^\alpha(\bbR^n)}\|v\|_{H^\beta(\bbR^n)},
\end{align*}
where $c=c(n,s,\Lambda,\alpha,\beta)$. For the term $J_4$, we observe
\begin{align}\label{thm.bilinear:J_4}
    J_4=\left|\sum_{q\in\eps\Z^n}\sum_{p\in\eps\Z^n}{(u_p-u_{p-q})(v_p-v_{p-q})}c_{p,q}\right|,
\end{align}

where, setting
\begin{align*}
    \mathcal K(x,y):=K\left(\frac{x}{\eps},\frac{y}{\eps}\right)
    -\overline K,
    \qquad
    J(z):=\frac{1}{|z|^{n+2s}}
    \left(1-\xi\left(\frac{z}{\eps}\right)\right),
\end{align*}
we write
\begin{align*}
    c_{p,q}
    &:=\frac12\int_{\eps\mathbb T^n(p)}
    \int_{\eps\mathbb T^n(p-q)}
    \mathcal K(x,y)J(x-y)\,dy\,dx =\frac12\int_{\eps\mathbb T^n}
    \int_{\eps\mathbb T^n}
    \mathcal K(x,y)J(q+x-y)\,dy\,dx.
\end{align*}
Here we used the periodicity of $K$. Observe that by the
definition of $\overline K$ and the symmetry of $K$,
respectively, we have
\begin{align*}
    \int_{\eps\mathbb T^n}\int_{\eps\mathbb T^n}
    \mathcal K(x,y)\,dy\,dx=0,
    \qquad
    \int_{\eps\mathbb T^n}\int_{\eps\mathbb T^n}
    \mathcal K(x,y)(x-y)\,dy\,dx=0.
\end{align*}
Consequently,
\begin{align*}
    c_{p,q}
    =\frac12\int_{\eps\mathbb T^n}\int_{\eps\mathbb T^n}
    \mathcal K(x,y)
    \big(J(q+x-y)-J(q)-(x-y)\cdot\nabla J(q)\big)
    \,dy\,dx.
\end{align*}
Since $|x-y|\leq\sqrt n\eps$ for $x,y\in\eps\mathbb T^n$,
Taylor's theorem yields
\begin{align*}
    |J(q+x-y)-J(q)-(x-y)\cdot\nabla J(q)| \leq c\eps^2\int_0^1
    |\nabla^2 J(q+t(x-y))|\,dt \leq c\eps^2(|q|+\eps)^{-(n+2s+2)}.
\end{align*}
Thus,
\begin{align*}
    |c_{p,q}|\leq c\eps^{2n+2} (|q|+\eps)^{-(n+2s+2)}.
\end{align*}

Thus, using H\"older's inequality and the fact that
\begin{align*}
    \|u(\cdot-q)-u(\cdot)\|_{L^2(\bbR^n)}\leq c|q|^{\alpha}\|u\|_{H^\alpha(\bbR^n)},
\end{align*}
we estimate $J_4$ as
\begin{align*}
    J_4&\leq \sum_{q\in \eps\Z^n}\eps^{2n+2}(|q|+\eps)^{-(n+2s+2)}\left(\sum_{p\in \eps\Z^n}|u_p-u_{p-q}|^2\right)^{\frac12}\left(\sum_{p\in \eps\Z^n}|v_p-v_{p-q}|^2\right)^{\frac12}\\
    &\leq \sum_{q\in \eps\Z^n}\eps^{n+2}(|q|+\eps)^{-(n+2s+2)}\|u(\cdot-q)-u(\cdot)\|_{L^2(\bbR^n)}\|v(\cdot-q)-v(\cdot)\|_{L^2(\bbR^n)}\\
    &\leq \sum_{Q\in \Z^n}\eps^{-2s+\alpha+\beta}(|Q|+1)^{-(n+2s+2)}Q^{\alpha+\beta}\|u\|_{H^\alpha}\|v\|_{H^\beta}\\
    &\leq c\eps^{-2s+\alpha+\beta}\|u\|_{H^\alpha}\|v\|_{H^\beta},
\end{align*}
where $c=c(n,s,\Lambda,\alpha,\beta)$.
Combining all estimates $J_i$ for each $i\in\{1,2,3,4\}$, we have $\|J\|\leq c\eps^{-2s+\alpha+\beta}\|u\|_{H^\alpha}\|v\|_{H^\beta}$. Therefore, this and \eqref{thm.bilinear:ineq0} yield the desired estimate. This completes the proof.
\end{proof}

It remains to prove the $L^2$ estimate of the operator $T_{K,\eps}$ given by \eqref{thm.bilinear:defn.T_{K,eps}}, which was used in the proof of the previous proposition. Note that $T_{K,\eps}$ is not singular, since its kernel is truncated near $|z| = 0$.

\begin{lemma}\label{lem.trunc}
    Let $\xi\in C_c^\infty(B_{2\sqrt{n}})$ with $\xi\equiv 1$ in $B_{\sqrt{n}}$. Recall the truncated operator $T_{K,\eps}$ defined by 
    \begin{align*}
        T_{K,\eps}u(x)\coloneqq \int_{\bbR^n}\frac{u(x)-u(x-z)}{|z|^{n+2s}}K\left(\frac{x}\eps,\frac{x-z}\eps\right)\left(1-\xi\left(\frac{z}\eps\right)\right)\,dz.
    \end{align*}
    Then for $u\in H^\alpha(\bbR^n)$ with $\alpha\in(0,\min\{2s,1\}]$,
    \begin{align}\label{step1}
    \|T_{K,\eps} u\|_{L^2(\bbR^n)}\leq c\eps^{\alpha-2s}\|u\|_{H^\alpha(\bbR^n)},
\end{align}
where $c=c(n,s,\Lambda,\alpha)$.
\end{lemma}

Note that the result for $\alpha < 2s$ follows immediately from Minkowski's inequality and the characterization of $H^\alpha(\R^n)$ via difference quotients:
\begin{align*}
    \|T_{K,\eps} u\|_{L^2(\bbR^n)} \lesssim \int_{|z| > c \eps} |z|^{-n-2s} \Vert u(\cdot) - u(\cdot-z) \Vert_{L^2} \d z \lesssim \Vert u \Vert_{H^\alpha(\R^n)} \Big( 1 +  \int_{1 >|z| > c \eps} |z|^{-n-2s+\alpha}  \d z \Big).
\end{align*}
In order to include the endpoint case $\alpha =2s$, which is most relevant for the application in our main result, we add and subtract the kernel $\overline K$. This results in two terms. For the first one, we can use periodicity, and for the second one, we use the characterization of $H^\alpha(\R^n)$ via Fourier transform.

\begin{proof}
To prove this, we consider a smooth function $\varphi\in C_c^\infty(B_1)$ with $\int \varphi=1$ and write $u_\eps\coloneqq u*\varphi_\eps$, where $\varphi_\eps(z)=\eps^{-n}\varphi(z/\eps)$. Next, as $(1-\xi(z/\eps))\equiv 0$ in $|z|<\sqrt{n}\eps$, we estimate
\begin{align}\label{ineq1}
    \|T_{K,\eps}(u-u_\eps)\|_{L^2(\bbR^n)}\leq c\eps^{-2s}\|u-u_\eps\|_{L^2(\bbR^n)}\leq c\eps^{\alpha-2s}\|u\|_{H^\alpha(\bbR^n)}
\end{align}
for some constant $c=c(n,s,\alpha)$. Now we estimate
\begin{align*}
    \|T_{K,\eps}u_\eps\|_{L^2(\bbR^n)}&\leq \left\|\int_{\bbR^n}\frac{u_\eps(x)-u_\eps(x-z)}{|z|^{n+2s}} \left[K\left(\frac{x}\eps,\frac{x-z}\eps\right)-\overline{K}\left(\frac{x}\eps\right)\right]\left(1-\xi\left(\frac{z}\eps\right)\right)\,dz\right\|_{L^2(\bbR^n)}\\
    &\quad+\left\|\int_{\bbR^n}\frac{u_\eps(x)-u_\eps(x-z)}{|z|^{n+2s}}\overline{K}\left(\frac{x}\eps\right)\left(1-\xi\left(\frac{z}\eps\right)\right)\,dz\right\|_{L^2(\bbR^n)}\eqqcolon I_1+I_2.
\end{align*}
Taking a solution $W_x$ to $(-\Delta_z)W_x=K\left(\frac{x}\eps,\frac{x-z}\eps\right)-\overline{K}\left(\frac{x}\eps\right)$, we have
\begin{align*}
    \|\nabla_z W_x\|_{L^{\infty}(\bbR^n)}\leq c(n,\Lambda)\eps,
\end{align*}
as $K\left(\frac{x}\eps,\frac{x-z}\eps\right)-\overline{K}\left(\frac{x}\eps\right)$ is $\eps\Z^n$-periodic and has mean zero.  Thus, using this and integration by parts, we have 
\begin{align*}
    I_1 = \left\|\int_{\bbR^n} \nabla_z W_x(z) \cdot \nabla_z\big[ H(x,z)(1-\xi(z/\eps))\big] \,dz\right\|_{L^2(\bbR^n)} \leq c\eps\left\|\int_{\bbR^n} \big| \nabla_z\big[H(x,z)(1-\xi(z/\eps))\big]\big| \,dz\right\|_{L^2(\bbR^n)},
\end{align*}
where we write $H(x,z)\coloneqq \frac{u_\eps(x)-u_\eps(x-z)}{|z|^{n+2s}}$. Moreover, we have 
\begin{align*}
   \big|\nabla_z \big[ H(x,z)(1-\xi(z/\eps))\big] \big|&\leq c\left(\frac{|\nabla u_\eps(x-z)|}{|z|^{n+2s}}\mbox{\large$\chi$}_{\{|z| > \eps\}}
   +\eps^{-1}\frac{|u_\eps(x)-u_\eps(x-z)|}{|z|^{n+2s}}\mbox{\large$\chi$}_{\{\eps<|z|<2\eps\}}\right).
\end{align*}
Therefore, using Minkowski's inequality, we have
\begin{align*}
    I_1\leq  c \eps^{1-2s} \| \nabla u_\eps \|_{L^2(\bbR^n)} \leq c \eps^{\alpha-2s}\|u\|_{H^\alpha(\bbR^n)},
\end{align*}
where $c=c(n,s,\Lambda,\alpha)$ and we have used the standard mollification estimate in the last inequality.
Next, for $I_2$,  using the fact that since $\alpha \le 2s$, we have
\begin{align*}
    \left| \int_{\R^n} \frac{1-\cos (z \cdot \eta)}{|z|^{n+2s}} \left(1-\xi\left(\frac{z}\eps\right)\right)\,dz \right| &\le \min\left\{ \int_{\R^n} \frac{1-\cos (z \cdot \eta)}{|z|^{n+2s}} \,dz ~,~ 2 \int_{|z| > \eps} \frac{1}{|z|^{n+2s}}  \,dz\right\} \\
    &\le c \min \{ |\eta|^{2s} , \eps^{-2s} \} \\
    &\le c \eps^{-2s} \min\{ 1 , (\eps|\eta|)^{2s} \} \\
    &\le c \eps^{-2s} (\eps |\eta|)^{\alpha},
\end{align*}
as well as Plancherel's theorem, and that $\xi$ is even, we obtain
\begin{align*}
    I_2&=\frac12\left\|\overline{K}\left(\frac{x}\eps\right) \left[\int_{\bbR^n}\frac{2u_\eps(x)-u_\eps(x-z)-u_\eps(x+z)}{|z|^{n+2s}}\left(1-\xi\left(\frac{z}\eps\right)\right)\,dz \right] \right\|_{L^2(\bbR^n)} \\
    &\leq c \left\Vert \mathcal{F}_x[u_\eps](\eta) \left[ \int_{\R^n} \frac{1-\cos (z \cdot \eta)}{|z|^{n+2s}} \left(1-\xi\left(\frac{z}\eps\right)\right)\,dz \right] \right\Vert_{L^2(\bbR^n)}\\
    &\le c \left\Vert \mathcal{F}_x[u_\eps](\eta) \eps^{-2s} (\eps |\eta|)^{\alpha} \right\Vert_{L^2(\bbR^n)} \\
    &\leq c\eps^{\alpha-2s}\|u\|_{H^\alpha(\bbR^n)},
\end{align*}
where $c=c(n,s,\Lambda,\alpha)$. Thus, combining $I_1$, $I_2$ and \eqref{ineq1} yields \eqref{step1}. This completes the proof.
\end{proof}

\subsection{Conclusion of the proof}

Now using \autoref{thm.bilinear} and \autoref{lem.diff}, we are ready to prove the main result in this section.

Our proof follows by an adaptation of the Aubin-Nitsche duality argument (see also \cite{KLS12}).

\begin{proof}[Proof of \autoref{thm.conv.opt}]
First, using the equation and \autoref{thm.bilinear}, we obtain for $\beta\in[s,\min\{2s,1\}]$,
\begin{align}\label{thm.conv.opt:ineq0}
    \|u_\eps-\overline{u}\|^2_{H^s(\bbR^n)}\leq c\langle {L}_\eps(u_\eps-\overline{u}),u_\eps-\overline{u}\rangle=c|\langle(L_\eps-\overline{L})\overline{u},u_\eps-\overline{u}\rangle|\leq c\eps^{\beta-s}\|\overline{u}\|_{H^\beta(\bbR^n)} \|u_\eps-\overline{u}\|_{H^s(\bbR^n)}
\end{align}
and therefore
\begin{align*}
    \|u_\eps-\overline{u}\|_{H^s(\bbR^n)}\leq c\eps^{\beta-s}\|\overline{u}\|_{H^\beta(\bbR^n)},
\end{align*}
where $c=c(n,s,\Lambda,\beta)$. Thus, by using \autoref{lem.diff}, we get for any $\delta\in(0,1)$,
\begin{align*}
    \|u_\eps-\overline{u}\|_{H^s(\bbR^n)}\leq c\left(\eps^{\min\{2s,1\}-s}\mbox{\large$\chi$}_{\{s\neq\frac12\}}+\delta^{-1}\eps^{\frac12-\delta}\right)\left(\|f\|_{H^{\min\{1-2s,0\}}(\Omega)}+\|g\|_{H^{\min\{2s,1\}}(\bbR^n)}\right),
\end{align*}
where $c=c(n,s,\Omega,\Lambda)$.
By taking $\delta=\frac{1}{1+|\ln\eps|}$, we obtain \eqref{thm.conv.opt:main0}.

Next, for the $L^2$-estimate, we consider a weak solution $v$ to 
     \begin{equation*}
\left\{
\begin{alignedat}{3}
\overline{L} v&=u_\eps-\overline{u}&&\qquad \mbox{in  $\Omega$}, \\
v&=0&&\qquad  \mbox{in $\bbR^n\setminus \Omega$}.
\end{alignedat} \right.
\end{equation*}
Then we have 
\begin{align*}
    \|u_\eps-\overline{u}\|^2_{L^2(\bbR^n)}=\langle u_\eps-\overline{u},\overline{L}v\rangle=\langle \overline{L} (u_\eps-\overline{u}),v\rangle=\langle (\overline{L}-L_\eps)({u}_\eps-\overline{u}),v\rangle+\langle (\overline{L}-L_\eps)\overline{u},v\rangle.
\end{align*}
Using \autoref{thm.bilinear} and \eqref{thm.conv.opt:ineq0}, we have for $\alpha\in[s,\min\{2s,1\}]$,
\begin{align}\label{thm.conv.opt:ineq1}
    \|u_\eps-\overline{u}\|^2_{L^2(\bbR^n)}\leq c\eps^{\alpha+\beta-2s}\|\overline{u}\|_{H^{\beta}(\bbR^n)}\|v\|_{H^\alpha(\bbR^n)},
\end{align}
where $c=c(n,s,\Lambda,\alpha,\beta)$.
On the other hand, by \autoref{lem.diff}, we have
\begin{align}\label{thm.conv.opt:ineq11}
    \|v\|_{H^{\min\{2s,1\}}(\bbR^n)}\leq c\|u_\eps-\overline{u}\|_{L^2(\bbR^n)}
\end{align}
if $s\neq\frac12$, and for any $\delta\in(0,1)$
\begin{align}\label{thm.conv.opt:ineq111}
    \|v\|_{H^{1-\delta}(\bbR^n)}\leq c\delta^{-1}\|u_\eps-\overline{u}\|_{L^2(\bbR^n)},
\end{align}
if $s=\frac12$. Combining \eqref{thm.conv.opt:ineq1}-\eqref{thm.conv.opt:ineq111} and taking $\beta=s$, we get
\begin{align}\label{thm.conv.opt:ineq3}
    \|u_\eps-\overline{u}\|_{L^2(\bbR^n)}\leq c\left(\eps^{\min\{2s,1\}-s}\mbox{\large$\chi$}_{\{s\neq\frac12\}}+\delta^{-1}\eps^{\frac12-\delta}\right)\|\overline{u}\|_{H^s(\bbR^n)}.
\end{align}
Thus, applying the standard energy estimate
\begin{align*}
    \|\overline u\|_{H^s(\Omega)} \le C \big(\| f \|_{H^{-s}(\Omega)}  + \| g \|_{H^{s}(\R^n)} \big)
\end{align*}
to \eqref{thm.conv.opt:ineq3} and choosing $\delta=\frac{1}{1+|\ln\eps|}$, we deduce 
\begin{align}\label{thm.conv.opt:ineq4}
    \|u_\eps-\overline{u}\|_{L^2(\Omega)}\leq c\left(\eps^{\min\{s,1-s\}}+\eps^{\frac12}(1+|\ln\eps|)\right)(\|f\|_{H^{-s}(\Omega)}+\|g\|_{H^{s}(\bbR^n)}).
\end{align}
On the other hand, by assuming $f\in H^{\min\{2s-1,0\}}(\Omega)$ and $g\in H^{\min\{2s,1\}}(\bbR^n)$ and applying \autoref{lem.diff}, we deduce 
\begin{align}\label{thm.conv.opt:ineq5}
    \|u_\eps-\overline{u}\|_{L^2(\Omega)}\leq c\left(\eps^{\min\{2s,2-2s\}}+\eps(1+|\ln\eps|)^2\right)(\|f\|_{H^{\min\{1-2s,0\}}(\Omega)}+\|g\|_{H^{\min\{2s,1\}}(\bbR^n)}).
\end{align}
Similarly, when $s=\frac12$ and $f\in H^{\alpha}$ and $g\in H^{\min\{2s,1\}}(\bbR^n)$ with $\alpha<0$, then we have for $\theta=\alpha+1<1$,
\begin{align*}
     \|u_\eps-\overline{u}\|_{L^2(\Omega)}&\leq c\eps^{\theta-\delta}\delta^{-1}|\alpha|^{-1}(\|f\|_{H^{\alpha}(\Omega)}+\|g\|_{H^{\min\{2s,1\}}(\bbR^n)})\\
     &\leq c\eps^{\theta}(1+|\ln\eps| )(\|f\|_{H^{\alpha}(\Omega)}+\|g\|_{H^{\min\{2s,1\}}(\bbR^n)}),
\end{align*}
by choosing $\delta=\frac{1}{1+|\ln\eps|}$. Similarly, when $\alpha=0$, we obtain
\begin{align*}
    \|u_\eps-\overline{u}\|_{L^2(\Omega)}\leq c\eps(1+|\ln\eps|)^2(\|f\|_{L^{2}(\Omega)}+\|g\|_{H^{\min\{2s,1\}}.(\bbR^n)})
\end{align*}
Similarly, we can prove the result by taking $g\in H^{\beta}(\bbR^n)$ for $\beta\in[\frac12,1]$ to deduce \eqref{thm.conv.opt:main1} when $s=\frac12$.
 In addition, interpolating \eqref{thm.conv.opt:ineq4} and \eqref{thm.conv.opt:ineq5}, we deduce \eqref{thm.conv.opt:main1} when $s\neq\frac12$.

For the last claim, we use \autoref{lem.diff} to see that for $\gamma>0$,
\begin{align*}
   \|\overline{u}\|_{H^{1-\delta}(\bbR^n)}\leq c\delta^{-\frac12}(\|f\|_{H^\alpha(\Omega)}+\|g\|_{H^{1,\alpha}(\bbR^n)}),
\end{align*}
where $c=c(n,\Omega,\Lambda,\gamma)$.
Thus, using this and \eqref{thm.conv.opt:ineq1}--\eqref{thm.conv.opt:ineq111}, we have
\begin{align}\label{conv.opt:ineq1}
     \|u_\eps-\overline{u}\|_{L^2(\bbR^n)}\leq c\delta^{-\frac32}\eps^{1-2\delta}(\|f\|_{H^\alpha(\Omega)}+\|g\|_{H^{1,\alpha}(\bbR^n)}),
\end{align}
where $c=c(n,\Omega,\Lambda,\gamma)$.
Taking $\delta=\frac{1}{1+|\ln\eps|}$, we have the desired estimate \eqref{thm.conv.opt.main2}, which completes the proof.

\end{proof}

\subsection{The resolvent problem on the whole space}

As a further consequence of \autoref{thm.bilinear}, we obtain the following convergence rates for the resolvent problem on the whole space.

\begin{theorem}\label{cor:whole-space}
    Let $s\in(0,1)$  and $t\in[0,\min\{s,1-s\}]$.
    Given $f\in H^{-s+t}(\bbR^n)$, let $u_\eps,\overline u\in H^s(\bbR^n)$ be the weak solutions to
    \[
        L_\eps u_\eps+u_\eps=f,\qquad
        \overline L\overline u+\overline u=f
        \qquad\text{in }\bbR^n.
    \]
    Then for any $\eps\in(0,1]$ we have
    \[
        \|u_\eps-\overline u\|_{L^2(\bbR^n)}
        \leq c\eps^{\min\{s,1-s\}+t}\|f\|_{H^{-s+t}(\bbR^n)},
    \]
    where $c=c(n,s,\Lambda,t)$.
\end{theorem}

\begin{proof}
First, taking the Fourier transform of the equation for
$\overline u$ and recalling that $\overline L$ is a constant
multiple of $(-\Delta)^s$, we obtain
\begin{align*}
    \mathcal{F}_x[\overline u](\xi)
    =\frac{\mathcal{F}_x[f](\xi)}
    {1+c_{n,s}\overline K|\xi|^{2s}}.
\end{align*}
Thus, by Plancherel's theorem and the fact that
$\overline K\geq\Lambda^{-1}$, we have
\begin{align*}
    \|\overline u\|_{H^{s+t}(\bbR^n)}^2
    &\leq c\int_{\bbR^n}
    \frac{(1+|\xi|^2)^{s+t}}{(1+|\xi|^{2s})^2}
    |\mathcal{F}_x[f](\xi)|^2\,d\xi\\
    &\leq c\|f\|_{H^{-s+t}(\bbR^n)}^2.
\end{align*}
Set $w=u_\eps-\overline u$. Subtracting the weak formulations
for $u_\eps$ and $\overline u$, we obtain for any
$\varphi\in H^s(\bbR^n)$
\begin{align}\label{eq:whole-space-difference}
    a_\eps(w,\varphi)+\int_{\bbR^n}w\varphi\,dx
    =-b_\eps(\overline u,\varphi).
\end{align}
Set $m=\min\{s,1-s\}$. Since $s+t\leq s+m=\min\{2s,1\}$, we may apply
\autoref{thm.bilinear} with $\alpha=s+t$ and $\beta=s$.
Thus, taking $\varphi=w$ in \eqref{eq:whole-space-difference}
and using the ellipticity of $K$, we get
\begin{align*}
    \|w\|_{H^s(\bbR^n)}^2
    &\leq c\left(a_\eps(w,w)+\|w\|_{L^2(\bbR^n)}^2\right)
    =c|b_\eps(\overline u,w)|\\
    &\leq c\eps^t\|\overline u\|_{H^{s+t}(\bbR^n)}
    \|w\|_{H^s(\bbR^n)}.
\end{align*}
Consequently,
\begin{align}\label{eq:whole-space-energy}
    \|w\|_{H^s(\bbR^n)}
    \leq c\eps^t\|\overline u\|_{H^{s+t}(\bbR^n)}
    \leq c\eps^t\|f\|_{H^{-s+t}(\bbR^n)}.
\end{align}

Next, for the $L^2$-estimate, let $v\in H^s(\bbR^n)$
be the weak solution to
\begin{align*}
    \overline L v+v=w\qquad\text{in }\bbR^n.
\end{align*}
Arguing as above and using that $s+m\leq 2s$, we obtain
\begin{align*}
    \|v\|_{H^{s+m}(\bbR^n)}
    \leq c\|v\|_{H^{2s}(\bbR^n)}
    \leq c\|w\|_{L^2(\bbR^n)}.
\end{align*}
Taking $w$ as a test function in the equation for $v$
and $v$ in \eqref{eq:whole-space-difference},
we obtain by symmetry
\begin{align*}
    \|w\|_{L^2(\bbR^n)}^2
    &=\overline a(w,v)+\int_{\bbR^n}wv\,dx\\
    &=a_\eps(w,v)+\int_{\bbR^n}wv\,dx-b_\eps(w,v)\\
    &=-b_\eps(\overline u,v)-b_\eps(w,v).
\end{align*}
Thus, applying \autoref{thm.bilinear} to both terms
and using \eqref{eq:whole-space-energy}, we arrive at
\begin{align*}
    \|w\|_{L^2(\bbR^n)}^2
    &\leq c\left(\eps^{m+t}\|\overline u\|_{H^{s+t}(\bbR^n)}
    +\eps^m\|w\|_{H^s(\bbR^n)}\right)
    \|v\|_{H^{s+m}(\bbR^n)}\\
    &\leq c\eps^{m+t}\|f\|_{H^{-s+t}(\bbR^n)}
    \|w\|_{L^2(\bbR^n)},
\end{align*}
which yields the desired estimate.
\end{proof}

\section{Quantitative homogenization of the Neumann problem}
\label{sec:Neumann}
In this section, we establish optimal convergence rates for nonlocal homogenization problems with Neumann boundary conditions.

First, we present the main result of this section, which immediately implies \autoref{thm:Neumann}.

\begin{theorem}\label{thm.neumann}
   Let $\Omega$ be a Lipschitz domain. Let $s\in (0,1)$ and let $u_\eps$ and $\overline{u}$ be weak solutions to
    \begin{equation}\label{thm.neumann:eq}
\left\{\begin{aligned}
L_\eps u_\eps&=f&&\quad\text{in }\Omega,\\
N_\eps u_\eps&=0&&\quad\text{in }\bbR^n\setminus\Omega,
\end{aligned}\right.
\qquad
\left\{\begin{aligned}
\overline L\overline u&=f&&\quad\text{in }\Omega,\\
\overline{N}\overline u&=0&&\quad\text{in }\bbR^n\setminus\Omega,
\end{aligned}\right.
\end{equation}
where $
\int_{\Omega}u_\eps=\int_{\Omega}\overline{u}=0,$ and $f\in \mathcal{H}^{-s}(\Omega)$ with $\langle f,1\rangle=0$. Then for $\alpha\geq-s$, we have 
\begin{align}\label{thm.neumann:mainL2}
    \|u_\eps-\overline{u}\|_{L^2(\Omega)}\leq c\eps^{\theta-(2s-1)_+}\|f\|_{\mathcal{H}^{\alpha}(\Omega)}
\end{align}
for some constant $c=c(n,s,\alpha,\Omega)$, where $\theta\coloneqq \min\{\alpha+2s,1,2s\}$ and we write $\mathcal{H}^0(\Omega)=L^2(\Omega)$. In addition, we get \begin{align}\label{thm.neumann:mainHs}
     \|u_\eps-\overline{u}\|_{H^s(\Omega)}\leq c\eps^{\min\{2s,1\}-s}\|f\|_{\mathcal{H}^{\min\{1-2s,0\}}(\Omega)}
\end{align}
for some constant $c=c(n,s,\Omega)$.
\end{theorem}

To prove it, we again use a duality argument and estimate the associated bilinear form. 



We now define the associated bilinear forms
\begin{equation}\label{defn.bilinear.neu}
\begin{aligned}
    &a_{\eps,N}(u,v)\coloneqq\frac12\iint_{\mathcal{C}\Omega}\frac{(u(x)-u(y))( v(x)-v(y))}{|x-y|^{n+2s}}K\left(\frac{x}\eps,\frac{y}{\eps}\right)\,dx\,dy,\\
    &\overline{a}_{N}(u,v)\coloneqq\frac12\iint_{\mathcal{C}\Omega}\frac{(u(x)-u(y))(v(x)- v(y))}{|x-y|^{n+2s}}\overline{K}\,dx\,dy,\\
    & b_{\eps,N}(u,v)=a_{\eps,N}( E_\eps u, E_\eps v)-\overline{a}_N(Eu,Ev).
\end{aligned}
\end{equation}
We will see that $b_{\eps,N}$ naturally appears in the duality argument used to prove \autoref{thm.neumann}. 

This section is split into three parts. First, we give the proof of the bilinear form estimate. Second, we establish several auxiliary estimates on the extension operators $E_\eps $ and $E$ determined in \eqref{defn.extension} that are needed in the proof of the bilinear form estimate. Finally, we show \autoref{thm.neumann} by using a duality argument.

\subsection{Bilinear form estimates}
\label{sec:Neumann-form}

First we prove bilinear estimates corresponding to the Neumann boundary condition, which is the main ingredient to prove \autoref{thm.neumann}.
\begin{proposition}\label{thm.bilinear.neu}
    Let $\Omega$ be a Lipschitz domain and $\alpha,\beta\in[s,\min\{2s,1\}]$. For $u\in H^\alpha(\Omega)$ and $v\in H^\beta(\Omega)$, we have
    \begin{align*}
    |b_{\eps,N}(u,v)|\leq c\eps^{\alpha+\beta-2s}\|u\|_{H^\alpha(\Omega)}\|v\|_{H^\beta(\Omega)},
\end{align*}
where $c=c(n,s,\Lambda,\alpha,\beta,\Omega)$.
\end{proposition}
There are mainly three differences between the bilinear form $b_\eps(\cdot,\cdot)$ given in  \autoref{thm.bilinear} and its Neumann counterpart $b_{\eps,N}(\cdot,\cdot)$. 
\begin{itemize}
    \item The bilinear form $b_\eps$ is defined for functions $u\in H^\alpha(\bbR^n)$ and $v\in H^\beta(\bbR^n)$, whereas for the form $b_{\eps,N}$ associated with the Neumann problem, we consider functions $u\in H^\alpha(\Omega)$ and $v\in H^\beta(\Omega)$. Due to the Neumann condition, their values in $\Omega^c$ are determined through the extension operators $E_\eps$ and $E$. However, $Eu$ does in general not belong to $H^\alpha(\bbR^n)$, since it may not be square integrable at infinity. We therefore introduce a cutoff function $\phi$ having compact support and satisfying $\phi\equiv1 $ in $\Omega$ so that $\phi Eu\in H^\alpha(\bbR^n)$
and similarly for $Ev$. This allows us to apply several estimates used in \autoref{thm.bilinear}.
    \item Note that $b_{\eps,N}(u,v)=a_{\eps,N}(E_\eps u,E_\eps v)-\overline{a}_N(Eu,Ev)$ involves two different extension operators. Thus, when we replace the pair $(E_\eps u,E_\eps v)$ by $(Eu,Ev)$, two correction terms arise. One of them can be treated in a similar way as in \autoref{thm.bilinear} and is estimated in \autoref{lem.Eu}.
    \item The other term takes into account the interactions across $\partial \Omega$ and is treated in the main body of the proof of \autoref{thm.bilinear.neu}. The proof involves additional correction terms near the boundary, for instance, from periodic cells intersecting $\partial\Omega$. To control these terms, we establish suitable boundary-layer estimates for the energy (see \autoref{lem.bdry.layer}).
\end{itemize}

\begin{proof}[Proof of \autoref{thm.bilinear.neu}]
     Using \eqref{neu:ext1} below, we obtain
     \begin{align*}
         b_{\eps,N}(u,v)
         &=\left[a_{\eps,N}({E}u,{E}v)-\overline{a}_N({E}u,{E}v)\right]\\
         &\quad-\int_{\bbR^n\setminus\Omega}\left(Eu(y)-E_\eps u(y)\right)\left(Ev(y)-E_\eps v(y)\right)\left(\int_\Omega\frac{K\left(\frac{x}{\eps},\frac{y}{\eps}\right)\,dx}{|x-y|^{n+2s}}\right)\,dy\eqqcolon I_1+I_2.
     \end{align*}
    By \autoref{lem.Eu} below, we get
\begin{align}\label{thm.bilinear.neu:est.I_1}
         I_1\leq c\eps^{\alpha+\beta-2s}\|u\|_{H^\alpha(\Omega)}\|v\|_{H^\beta(\Omega)},
     \end{align}
     where $c=c(n,s,\Lambda,\alpha,\beta,\Omega)$.
     To estimate $I_2$, we want to show
     \begin{align}\label{thm.bilinear.neu:est.J}
         J\coloneqq\int_{\bbR^n\setminus\Omega}(Eu(y)-E_\eps u(y))^2\left(\int_\Omega\frac{K\left(\frac{x}{\eps},\frac{y}{\eps}\right)\,dx}{|x-y|^{n+2s}}\right)\,dy\leq c\eps^{2\alpha-2s}\|u\|^2_{H^\alpha(\Omega)}
     \end{align}
     for some constant $c=c(n,s,\Lambda,\alpha,\Omega)$.
    By the definition of $E_\eps u(y)$ and $E u(y)$ together with the fact that $Eu(x)=u(x)$ in $\Omega$, we have 
    \begin{equation}\label{thm.bilinear.neu:defn.J}
    \begin{aligned}
        J&=\int_{\bbR^n\setminus\Omega}\left(\int_{\Omega}\frac{(Eu(y)-Eu(x))\left(K\left(\frac{x}{\eps},\frac{y}{\eps}\right)-K\left(\frac{y}{\eps}\right)\right)}{|x-y|^{n+2s}}\,dx\right)^2\left(\int_\Omega\frac{K\left(\frac{x}{\eps},\frac{y}{\eps}\right)\,dx}{|x-y|^{n+2s}}\right)^{-1}\,dy\\
        &=\int_{(\bbR^n\setminus\Omega)\cap \{d_\Omega(y)\leq 2\sqrt{n}\eps\}}(\cdot)+\int_{(\bbR^n\setminus\Omega)\cap \{d_\Omega(y)> 2\sqrt{n}\eps\}}(\cdot)\eqqcolon J_1+J_2.
    \end{aligned}
    \end{equation}
    For $J_1$, we use H\"older's inequality and the fact that $\Lambda^{-1}\leq K\leq \Lambda$ to see that
    \begin{align*}
        J_1\leq c\int_{(\bbR^n\setminus\Omega)\cap \{d_\Omega(y)\leq 2\sqrt{n}\eps\}}\int_\Omega \frac{|\phi Eu(y)-\phi Eu(x)|^2}{|x-y|^{n+2s}}\,dx\,dy\leq c\eps^{2\alpha-2s}\|\phi Eu\|^2_{H^\alpha(\bbR^n)} \leq c\eps^{2\alpha-2s}\|u\|^2_{H^\alpha(\Omega)}
    \end{align*}
    for some constant $c=c(n,s,\Lambda,\alpha,\Omega)$, 
    where $\phi\in C_c^\infty(B_{4\sqrt{n}}(\Omega))$ with $\phi\equiv 1$ in $B_{2\sqrt{n}}(\Omega)$ and we have used \autoref{lem.bdry.layer} and \eqref{Eu:main1}.  Next, to estimate $J_2$, we observe for $\eps\mathbb{T}^n(p)\subset \Omega$ with $p\in \eps\Z^n$,
    \begin{align*}
        &\int_{\eps\mathbb{T}^n(p)}\frac{(Eu(y)-Eu(x))\left[K\left(\frac{x}{\eps},\frac{y}{\eps}\right)-K\left(\frac{y}{\eps}\right)\right]}{|x-y|^{n+2s}}\,dx\\
        &=\int_{\eps\mathbb{T}^n(p)}(\mathcal{H}(x,y)-\widetilde{\mathcal{H}}(p,y))K\left(\frac{x}{\eps},\frac{y}{\eps}\right)\,dx-\int_{\eps\mathbb{T}^n(p)}(\mathcal{H}(x,y)-\widetilde{\mathcal{H}}(p,y))K\left(\frac{y}{\eps}\right)\,dx\eqqcolon \widetilde{J}_{2}
    \end{align*}
    where
    \begin{align*}
        \mathcal{H}(x,y)\coloneqq \frac{Eu(y)-Eu(x)}{|x-y|^{n+2s}}\quad\text{and}\quad  \widetilde{\mathcal{H}}(p,y)\coloneqq \frac{Eu(y)-(Eu)_{\eps\mathbb{T}^n(p)}}{|p-y|^{n+2s}}.
    \end{align*}
    First, we observe for $t\in[0,1]$, $d_\Omega(y)\geq2\sqrt{n}\eps$ and $x\in \eps\mathbb{T}^n(p)\subset \Omega$,
    \begin{align*}
         |x-y|/c\leq |tx+(1-t)p-y|\leq c |x-y|.
    \end{align*}
    Using this, we estimate $\widetilde{J}_{2}$ as follows
     \begin{align*}
         \widetilde{J}_{2}&\leq c\left(\int_{\eps\mathbb{T}^n(p)}\frac{|Eu(x)-(Eu)_{\eps\mathbb{T}^n(p)|}}{|x-y|^{n+2s}}\,dx+\eps\int_{\eps\mathbb{T}^n(p)}\frac{|Eu(y)-Eu(x)|}{|x-y|^{n+2s+1}}\,dx\right).
     \end{align*}
     Together with H\"older's inequality, this implies
     \begin{align*}
        J_2&\leq c\int_{(\bbR^n\setminus \Omega)\cap \{d_\Omega(y)\geq 2\sqrt{n}\eps\}}\left[\int_{\Omega_1} \frac{|Eu(x)-Pu(x)|^2}{|x-y|^{n+2s}}\,dx+\int_{\Omega\cap \{d_\Omega(x)\leq 2\sqrt{n}\eps\}}\frac{|Eu(x)-Eu(y)|^2}{|x-y|^{n+2s}}\,dx\right]\,dy\\
        &\quad+ c\eps^{2}\int_{(\bbR^n\setminus \Omega)\cap \{d_\Omega(y)\geq 2\sqrt{n}\eps\}}\int_{\Omega\cap \{d_\Omega(x)\geq 2\sqrt{n}\eps\}}\frac{|Eu(x)-Eu(y)|^2}{|x-y|^{n+2s+2}}\,dx\,dy\eqqcolon \sum_{i=1}^3J_{2,i},
     \end{align*}
     where we write $\Omega_1=\bigcup\limits_{p\in \eps\Z^n,\,\eps\mathbb{T}^n(p)\subset \Omega}\eps\mathbb{T}^n(p)$ and
     \begin{align*}
         u_p\coloneqq \dashint_{\eps\mathbb{T}^n(p)}u(x)\,dx\quad\text{and}\quad P u(x)\coloneqq \sum_{p\in\eps\Z^n,\, \eps\mathbb{T}^n(p)\subset\Omega}u_p\mbox{\large$\chi$}_{\{x\in \eps\mathbb{T}^n(p)\}}.
     \end{align*}
     First, we have 
     \begin{align*}
         J_{2,1}\leq c\eps^{-2s}\sum_{p\in\eps\Z^n,\, \eps\mathbb{T}^n(p)\subset\Omega}\int_{\eps\mathbb{T}^n(p)}|u(x)-(u)_{\eps\mathbb{T}^n(p)}|^2\,dx\leq c\eps^{2\alpha-2s}\|u\|^2_{H^\alpha(\Omega)},
     \end{align*}
     where $c=c(n,s,\alpha)$.
     Recall the cutoff function $\phi\in C_c^\infty(B_{4\sqrt{n}}(\Omega))$ with $\phi\equiv 1$ in $B_{2\sqrt{n}}(\Omega)$. Then,
     \begin{align*}
         J_{2,2}&\leq c\iint_{\{d_\Omega(x)\leq 2\sqrt{n}\eps\}}\frac{|\phi Eu(x)-\phi Eu(y)|^2}{|x-y|^{n+2s}}\,dx\,dy\\
         &\quad+c\int_{(\bbR^n\setminus \Omega)\cap \{d_\Omega(y)\geq 2\sqrt{n}\}}\int_{\Omega\cap \{d_\Omega(x)\leq 2\sqrt{n}\eps\}}\frac{| Eu(y)|^2}{|x-y|^{n+2s}}\,dx\,dy\\
         &\leq c\eps^{2\alpha-2s}\|\phi Eu\|^2_{H^\alpha(\bbR^n)}+c\eps\|u\|^2_{L^2(\Omega)},
     \end{align*}
     where we have used \autoref{lem.bdry.layer} and the fact that $\sup_{y\notin B_2(\Omega)}|Eu(y)|\leq \|u\|_{L^2(\Omega)}$ by \eqref{lem.diff.neu:s=1/2.dist} and the fact that $|x-y|\geq \frac{(|y|+1)}c$ for any $y\in (\bbR^n\setminus \Omega)\cap \{d_\Omega(y)\geq 2\sqrt{n}\}$. Similarly, we derive
     \begin{align*}
         J_{2,3}&\leq c\eps^{2}\|\phi Eu\|^2_{H^\alpha(\bbR^n)}\int^\infty_{2\sqrt{n}\eps}r^{2\alpha-2s-3}\,dr+c\eps^2\int_{(\bbR^n\setminus \Omega)\cap \{d_\Omega(y)\geq 2\sqrt{n}\}}\int_{\Omega}\frac{| Eu(y)|^2}{|x-y|^{n+2s}}\,dx\,dy\\
         &\leq c\eps^{2\alpha-2s}\|\phi Eu\|^2_{H^\alpha(\bbR^n)}+c\eps^2\|u\|^2_{L^2(\Omega)},
     \end{align*}where we have used the estimate that $\|f(\cdot+h)-f\|_{L^2(\bbR^n)}\leq c|h|^\alpha\|f\|_{H^\alpha(\bbR^n)}$.
     Thus, combining the estimates for $J_{2,1}, J_{2,2},J_{2,3}$ together with \eqref{Eu:main1}, we have 
     \begin{align*}
         J_2\leq c\eps^{2\alpha-2s}\|u\|^2_{H^\alpha(\Omega)},
     \end{align*}
     where $c=c(n,s,\Lambda,\alpha,\Omega)$.
     Using this and the estimate of $J_1$, we obtain \eqref{thm.bilinear.neu:est.J}. Now using \eqref{thm.bilinear.neu:est.J} and H\"older's inequality, we have $I_2\leq c\eps^{\alpha+\beta-2s}\|u\|_{H^\alpha(\Omega)}\|v\|_{H^\beta(\Omega)}$. By this and \eqref{thm.bilinear.neu:est.I_1}, we get the desired estimate.
\end{proof}

Next, we provide the proof of the following auxiliary bilinear form estimate that was used in the proof of \autoref{thm.bilinear.neu}. 
\begin{lemma}\label{lem.Eu}
   Let $\Omega$ be a Lipschitz domain and let $s\in(0,1)$, $\alpha,\beta\in[s,\min\{2s,1\}]$. For $u\in H^\alpha(\Omega)$ and $v\in H^\beta(\Omega)$, we have
    \begin{align}\label{Eu:main3}
    \left|a_{\eps,N}({E}u,{E}v)-\overline{a}_N({E}u,{E}v)\right|\leq c(n,s,\alpha,\beta)\eps^{\alpha+\beta-2s}\|u\|_{H^\alpha(\Omega)}\|v\|_{H^\beta(\Omega)},
    \end{align}
    where $c=c(n,s,\Lambda,\alpha,\beta,\Omega)$.
\end{lemma}

The proof of this result is similar to that of \autoref{thm.bilinear}. However, in this case, the functions $Eu$ and $Ev$ do not belong to $H^\alpha(\bbR^n)$ and $H^\beta(\bbR^n)$, respectively. Thus, we introduce a cutoff function $\phi\in C_c^\infty(B_{4\sqrt{n}}(\Omega))$ with $\phi\equiv 1$ in $B_{2\sqrt{n}}(\Omega)$ to ensure that $\phi Eu\in H^\alpha(\bbR^n)$ and $\phi Ev\in H^\beta(\bbR^n)$.

\begin{proof}
First, we fix a cutoff function $\phi\in C_c^\infty(B_{4\sqrt{n}}(\Omega))$ with $\phi\equiv 1$ in $B_{2\sqrt{n}}(\Omega)$ to see that for $\alpha\in[s,\min\{2s,1\}]$,
\begin{align}\label{lem.Eu:main1}
    \|\phi Eu\|_{H^\alpha(\bbR^n)}\leq c\|u\|_{H^\alpha(\Omega)}\quad\text{and}\quad   \|\phi Ev\|_{H^\alpha(\bbR^n)}\leq c\|v\|_{H^\alpha(\Omega)}
\end{align}
for some constant $c=c(n,s,\Lambda,\alpha,\Omega)$,
by \eqref{Eu:main1}. Next, we observe 
    \begin{align*}
        J&\coloneqq \left|a_{\eps,N}({E}u,{E}v)-\overline{a}_N({E}u,{E}v)\right|\\
        &\leq \left|\iint_{\mathcal{C}\Omega}\frac{(Eu(x)-Eu(y))(Ev(x)-Ev(y))}{|x-y|^{n+2s}}\left[K\left(\frac{x}{\eps},\frac{y}{\eps}\right)-\overline{K}\right]\left(1-\xi\left(\frac{x-y}{\eps}\right)\right)\,dx\,dy\right|\\
        &\quad+\left|\iint_{\mathcal{C}\Omega}\frac{(Eu(x)-Eu(y))(Ev(x)-Ev(y))}{|x-y|^{n+2s}}\left[K\left(\frac{x}{\eps},\frac{y}{\eps}\right)-\overline{K}\right]\xi\left(\frac{x-y}{\eps}\right)\,dx\,dy\right|\eqqcolon J_1+J_2,
    \end{align*}
    where the cut off function $\xi$ is determined at the beginning of the proof of \autoref{thm.bilinear}. As in \eqref{thm.bilinear:ineq0} together with \eqref{lem.Eu:main1}, we have 
    \begin{align*}
        J_2\leq c\eps^{\alpha+\beta-2s}\|\phi Eu\|_{H^\alpha(\bbR^n)}\|\phi Ev\|_{H^\beta(\bbR^n)}\leq c\eps^{\alpha+\beta-2s}\|u\|_{H^\alpha(\Omega)}\|v\|_{H^\beta(\Omega)}.
    \end{align*}
    For $J_1$, we will follow the same argument as in the proof of \autoref{thm.bilinear}. To this end, we observe 
    \begin{align*}
        J_1&\leq J_{0,1}+\left|\underbrace{\iint_{\mathcal{C}\Omega}\frac{(U(x)-U(y))(V(x)-V(y))}{|x-y|^{n+2s}}\left[K\left(\frac{x}{\eps},\frac{y}{\eps}\right)-\overline{K}\right]\left(1-\xi\left(\frac{x-y}{\eps}\right)\right)\,dx\,dy}_{\eqqcolon J_{1,1}}\right|,
    \end{align*}
    where we write $U=\phi Eu$, $V=\phi Ev$ and 
    \begin{align*}
        J_{0,1}&=2\left|\int_{\bbR^n\setminus B_{2\sqrt{n}}(\Omega)}\int_\Omega\frac{Eu(x)(1-\phi(y))Ev(y)}{|x-y|^{n+2s}}\left[K\left(\frac{x}\eps,\frac{y}\eps\right)-\overline{K}\right]\,dx\,dy\right|\\
        &\quad+2\left|\int_{\bbR^n\setminus B_{2\sqrt{n}}(\Omega)}\int_\Omega\frac{Ev(x)(1-\phi(y))Eu(y)}{|x-y|^{n+2s}}\left[K\left(\frac{x}\eps,\frac{y}\eps\right)-\overline{K}\right]\,dx\,dy\right|\\
        &\quad+2\left|\int_{\bbR^n\setminus B_{2\sqrt{n}}(\Omega)}\int_\Omega\frac{(1-\phi(y)^2)Eu(y)Ev(y)}{|x-y|^{n+2s}}\left[K\left(\frac{x}\eps,\frac{y}\eps\right)-\overline{K}\right]\,dx\,dy\right|\eqqcolon \sum_{i=1}^3J_{0,1,i}.
    \end{align*}
    For $J_{0,1,1}$, we have
    \begin{align*}
        |J_{0,1,1}|&\leq 2\left|\int_{\bbR^n\setminus B_{2\sqrt{n}}(\Omega)}\int_\Omega\frac{Eu(x)(1-\phi(y))Ev(y)}{|x-y|^{n+2s}}\left[K\left(\frac{x}\eps,\frac{y}\eps\right)-\overline{K}\left(\frac{x}{\eps}\right)\right]\,dx\,dy\right|\\
        &\quad +2\left|\int_{\bbR^n\setminus B_{2\sqrt{n}}(\Omega)}\int_\Omega\frac{Eu(x)(1-\phi(y))Ev(y)}{|x-y|^{n+2s}}\left[\overline{K}\left(\frac{x}{\eps}\right)-\overline{K}\right]\,dx\,dy\right|,
    \end{align*}
    where $\overline{K}(x/\eps)\coloneqq\dashint_{\eps\mathbb{T}^n}K(x/\eps,y/\eps)\,dy$.
    Note that for $y\in \bbR^n\setminus B_{2\sqrt{n}}(\Omega)$, 
    \begin{align*}
        |Ev(y)|+|\nabla Ev(y)|\leq c\|v\|_{L^2(\Omega)}.
    \end{align*}
    Thus, using this and the cell decomposition as in the estimate of $\widetilde{J}_2$ given in the proof of \autoref{thm.bilinear.neu}, we derive
    \begin{align*}
        |J_{0,1,1}|\leq c\eps^{\alpha}\|\phi Eu\|_{H^\alpha(\Omega)}\|v\|_{L^2(\Omega)}\leq c\eps^{\alpha+\beta-2s}\|u\|_{H^\alpha(\Omega)}\|v\|_{H^\beta(\Omega)},
    \end{align*}
    where $c=c(n,s,\Lambda,\alpha,\beta,\Omega)$.
    Similarly, we have the same bounds for $J_{0,1,2}$ and $J_{0,1,3}$. Thus, we get
    \begin{align*}
        J_{0,1}\leq c\eps^{\alpha+\beta-2s}\|u\|_{H^\alpha(\Omega)}\|v\|_{H^\beta(\Omega)},
    \end{align*}
    where $c=c(n,s,\Lambda,\alpha,\beta,\Omega)$.
    Next, for $J_{1,1}$, we observe
    \begin{align*}
        J_{1,1}= -L(U-P_\eps U,V-P_\eps V)+L(U-P_\eps U,V)+L(U, V-P_\eps V)+L(P_\eps U,P_\eps V)\eqqcolon \sum_{i=1}^4J_{1,1,i},
    \end{align*}
    where $P_\eps U(x)$ is defined as in \eqref{thm.bilinear:defn.P_eps} with $u$ replaced by $U$ and 
    \begin{align*}
        L(u,v)\coloneqq\iint_{\mathcal{C}\Omega}\frac{(u(x)-u(y))(v(x)-v(y))}{|x-y|^{n+2s}}\left[K\left(\frac{x}{\eps},\frac{y}{\eps}\right)-\overline{K}\right]\left(1-\xi\left(\frac{x-y}{\eps}\right)\right)\,dx\,dy.
    \end{align*}
    As in the estimate of $J_1$ given in \eqref{thm.bilinear:defn.J_i} together with \eqref{lem.Eu:main1}, we have
    \begin{align*}
        |J_{1,1,1}|\leq c\eps^{-2s}\|U-P_\eps U\|_{L^2(\bbR^n)}\|V-P_\eps V\|_{L^2(\bbR^n)}&\leq c\eps^{\alpha+\beta-2s}\|U\|_{H^\alpha(\bbR^n)}\|V\|_{H^\beta(\bbR^n)}\\
        &\leq c\eps^{\alpha+\beta-2s}\|u\|_{H^\alpha(\Omega)}\|v\|_{H^\beta(\Omega)}.
    \end{align*}
    Similarly, since every cube intersection $\partial\Omega$ likes in a $\eps$-neighborhood of $\partial\Omega$, as in the estimate $J_4$ given in \eqref{thm.bilinear:defn.J_i} together with \autoref{lem.bdry.layer} and \eqref{lem.Eu:main1}, we deduce
    \begin{align*}
        |J_{1,1,4}|\leq c\eps^{\alpha+\beta-2s}\|U\|_{H^\alpha(\bbR^n)}\|V\|_{H^\beta(\bbR^n)}\leq c\eps^{\alpha+\beta-2s}\|u\|_{H^\alpha(\Omega)}\|v\|_{H^\beta(\Omega)}.
    \end{align*}
    For $J_{1,1,2}$, we have 
    \begin{align*}
        J_{1,1,2}&=2\int_{\Omega}\int_{\bbR^n}\frac{V(x)-V(y)}{|x-y|^{n+2s}} \left[K\left(\frac{x}{\eps},\frac{y}{\eps}\right)-\overline{K}\right]\left(1-\xi\left(\frac{x-y}{\eps}\right)\right)\,dy (U-P_\eps U)(x)\,dx\\
        &\quad+ 2\int_{\bbR^n\setminus \Omega}\int_{\Omega}\frac{V(x)-V(y)}{|x-y|^{n+2s}} \left[K\left(\frac{x}{\eps},\frac{y}{\eps}\right)-\overline{K}\right]\left(1-\xi\left(\frac{x-y}{\eps}\right)\right)\,dy (U-P_\eps U)(x)\,dx\eqqcolon L_1+L_2.
    \end{align*}
For $L_1$, we use H\"older's inequality and \eqref{step1} to see that
\begin{align*}
    |L_1|\leq c\eps^{\beta-2s}\|V\|_{H^\beta(\bbR^n)}\|U-P_\eps U\|_{L^2(\bbR^n)}\leq c\eps^{\alpha+\beta-2s}\|u\|_{H^\alpha(\Omega)}\|v\|_{H^\alpha(\Omega)}.
\end{align*}
Next, for $L_2$, we observe 
\begin{align*}
    L_2=\int_{\bbR^n\setminus B_{2\sqrt{n}}(\Omega)}\int_{\Omega}(\cdot)+\int_{B_{2\sqrt{n}}(\Omega)\setminus B_{2\eps\sqrt{n}}(\Omega)}\int_{\Omega}(\cdot)+\int_{B_{2\eps\sqrt{n}}(\Omega)\setminus \Omega}\int_{\Omega}(\cdot)\eqqcolon L_{2,1}+L_{2,2}+L_{2,3}.
\end{align*}
For $L_{2,1}$, we have 
\begin{align*}
    |L_{2,1}|\leq c\|V\|_{L^2(\bbR^n)}\|U-P_\eps U\|_{L^2(\bbR^n)}\leq c\eps^{\alpha+\beta-2s}\|V\|_{H^\beta(\bbR^n)}\|U\|_{H^\alpha(\bbR^n)}\leq c\eps^{\alpha+\beta-2s}\|u\|_{H^\alpha(\Omega)}\|v\|_{H^\alpha(\Omega)}.
\end{align*}
Next, for $L_{2,2}$, we use the fact that  $V(x)=Ev(x)$ and $V(y)=Ev(y)$ in $x,y\in B_{\sqrt{n}}(\Omega)$, and $\xi\in C_c^\infty(B_{2\sqrt{n}})$ with $\xi\equiv1$ in $B_{\sqrt{n}}$ to see that
\begin{align*}
    L_{2,2}&=\int_{B_{2\sqrt{n}}(\Omega)\setminus B_{2\eps\sqrt{n}}(\Omega)}\int_{\Omega}\frac{Ev(x)-Ev(y)}{|x-y|^{n+2s}} \left[K\left(\frac{x}{\eps},\frac{y}{\eps}\right)-\overline{K}\right]\,dy (U-P_\eps U)(x)\,dx\\
    &=\int_{B_{2\sqrt{n}}(\Omega)\setminus B_{2\eps\sqrt{n}}(\Omega)}\int_{\Omega}\frac{Ev(x)-Ev(y)}{|x-y|^{n+2s}} \left[K\left(\frac{x}{\eps},\frac{y}{\eps}\right)-\overline{K}\left(\frac{x}{\eps}\right)\right]\,dy (U-P_\eps U)(x)\,dx,
\end{align*}
where we have also used the definition of $Ev$ for the last line.

Thus, by H\"older's inequality, we estimate $L_{2,2}$ as
\begin{align*}
    |L_{2,2}|
    &\leq c\left(\int_{B_{2\sqrt n}(\Omega)
    \setminus B_{2\eps\sqrt n}(\Omega)}
    \left(\int_\Omega
    \frac{Ev(x)-Ev(y)}{|x-y|^{n+2s}}
    \left[K\left(\frac{x}{\eps},\frac{y}{\eps}\right)
    -\overline K\left(\frac{x}{\eps}\right)\right]
    \,dy\right)^2dx\right)^{\frac12}
    \|U-P_\eps U\|_{L^2(\bbR^n)}.
\end{align*}
Since for $x\in\bbR^n\setminus B_{2\eps\sqrt n}(\Omega)$,
we have
\begin{align*}
    \int_\Omega
    \frac{K(x/\eps,y/\eps)}{|x-y|^{n+2s}}\,dy
    \leq c\eps^{-2s},
\end{align*}
we deduce from     \eqref{thm.bilinear.neu:est.J}, \eqref{thm.bilinear.neu:defn.J}, applied with $v$ in place of $u$ and $\beta$ in place of $\alpha$, together with \eqref{thm.bilinear:u-P_epsu} and \eqref{lem.Eu:main1}, that
\begin{align*}
    |L_{2,2}| \leq c\eps^{-s}\eps^{\beta-s}
    \|v\|_{H^\beta(\Omega)}
    \|U-P_\eps U\|_{L^2(\bbR^n)} \leq c\eps^{\alpha+\beta-2s}
    \|u\|_{H^\alpha(\Omega)}
    \|v\|_{H^\beta(\Omega)}.
\end{align*}
where $c=c(n,s,\Lambda,\alpha,\beta,\Omega)$.
Lastly, using H\"older's inequality, the fact that $\xi\equiv 1$ in $B_{\sqrt{n}}$ and \autoref{lem.bdry.layer}, we have
\begin{align*}
    L_{2,3}&\leq c\left(\int_{B_{2\eps \sqrt{n}}(\Omega)\setminus \Omega}\int_{\Omega\cap\{|x-y|>2\eps\sqrt{n}\} }\frac{|\phi Ev(x)-\phi Ev(y)|^2}{|x-y|^{n+2s}}\,dx\,dy\right)^{\frac12}\\
    &\quad\times\left(\int_{B_{2\eps \sqrt{n}}(\Omega)\setminus \Omega}\int_{\Omega\cap\{|x-y|>2\eps\sqrt{n}\} }\frac{1}{|x-y|^{n+2s}}\,dy |(U-P_{\eps}U)(x)|^2\,dx\right)^{\frac12}\\
    &\leq c\eps^{\beta-s}\|\phi Ev\|_{H^\beta(\bbR^n)}\eps^{\alpha-s}\|U\|_{H^\alpha(\bbR^n)}\\
    &\leq c\eps^{\alpha+\beta-2s}\|u\|_{H^\alpha(\Omega)}\|v\|_{H^\beta(\Omega)},
\end{align*}
where $c=c(n,s,\Lambda,\alpha,\beta,\Omega)$.
   Combining all estimates $L_1$, $L_{2,1}$, $L_{2,2}$, $L_{2,3}$ yields 
   \begin{equation*}
       |J_{1,1,2}|\leq c\eps^{\alpha+\beta-2s}\|u\|_{H^\alpha(\Omega)}\|v\|_{H^\beta(\Omega)}.
   \end{equation*} Similarly, we get the same bound for $|J_{1,1,3}|$. Therefore, we have $|J_{1,1}|\leq c\eps^{\alpha+\beta-2s}\|u\|_{H^\alpha(\Omega)}\|v\|_{H^\alpha(\Omega)}$. Together with the estimates of $J_2$ and $J_{0,1}$, this implies 
   \begin{align*}
       J\leq c\eps^{\alpha+\beta-2s}\|u\|_{H^\alpha(\Omega)}\|v\|_{H^\beta(\Omega)},
   \end{align*}
   which proves \eqref{Eu:main3}. This completes the proof.
\end{proof}

\subsection{Auxiliary estimates}

We end this section with two auxiliary lemmas that provide a few basic properties of the extension operators and boundary layer type estimates for nonlocal energy integrals. 
\begin{lemma}\label{lem.neumann.ext}
For the extension operators $E_\eps$ and $E$ given in \eqref{defn.extension}, we have the following:
\begin{itemize}
    \item Let $\Omega$ be a Lipschitz and $u\in H^s(\Omega)$. Then there is a constant $c=c(n,s,\Lambda,\Omega)$ such that
\begin{align*}
    a_{\eps,N}(E_\eps u,E_\eps u)\leq c\|u\|_{H^s(\Omega)}.
\end{align*}
\item  For any extension $U\in\mathcal H^s(\Omega)$ of $u$ in the sense that $U(x)=u(x)$ in $\Omega$, we get
     \begin{align}\label{neu:ext1}
         a_{\eps,N}(U,V)&= a_{\eps,N}(E_\eps u,E_\eps v)+\int_{\Omega^c}\left(U(y)-E_\eps u(y)\right)\left(V(y)-E_\eps v(y)\right)\left(\int_\Omega\frac{K\left(\frac{x}{\eps},\frac{y}{\eps}\right)\,dx}{|x-y|^{n+2s}}\right)\,dy.
     \end{align} 
     \item Let $\alpha\in[s,\min\{2s,1\}]$ and let $u\in H^\alpha(\Omega)$. Let $\Omega$ be a bounded Lipschitz domain and let $\phi\in C_c^\infty(B_{4\sqrt{n}}(\Omega))$ with $\phi\equiv 1$ in $B_{2\sqrt{n}}(\Omega)$. Then we have 
     \begin{align}\label{Eu:main1}
        \|\phi \overline{E}u\|_{H^\alpha(\bbR^n)}\leq c(n,s,\alpha,\Omega)\|u\|_{H^\alpha(\Omega)}.
    \end{align}
\end{itemize}
\end{lemma}
\begin{proof}
Note that for any $a\in \bbR$ and $y\in \bbR^n\setminus \Omega$, we have
     \begin{align*}
    \int_{\Omega}\frac{|E_\eps u(y)-E_\eps u(x)|^2}{|x-y|^{n+2s}}K\left(\frac{x}{\eps},\frac{y}{\eps}\right)\,dx\leq \int_{\Omega}\frac{|a-E_\eps u(x)|^2}{|x-y|^{n+2s}}K\left(\frac{x}{\eps},\frac{y}{\eps}\right)\,dx,
\end{align*}
since $E_\eps u(y)$ is the weighted average of $u$ over $\Omega$ with respect to the measure
$|x-y|^{-n-2s}K(x/\eps,y/\eps)\,dx$.
Thus, for any extension $U$ of $u$ such that $U(x)=u(x)$ in $\Omega$, we have 
\begin{align}\label{lem.neumann.ext:ineq0}
    a_{\eps,N}(E_\eps u,E_\eps u)\leq a_{\eps,N}(U,U).
\end{align}
In particular, taking the fractional Sobolev extension $w$ of $u$ in such a way that $w=u$ in $\Omega$ and $\|w\|_{H^s(\bbR^n)}\leq c(n,s,\Omega)\|u\|_{H^s(\Omega)}$, we get 
\begin{align*}
    a_{\eps,N}(E_\eps u,E_\eps u)\leq a_{\eps,N}(w,w)\leq c\|w\|^2_{H^{s}(\bbR^n)}\leq c\|u\|^2_{H^s(\Omega)}
\end{align*}
for some constant $c=c(n,s,\Omega)$. This proves the first claim.

The second claim follows by using the definition of $E_\eps$ and the bilinear form $a_{\eps,N}$.

To prove the second claim, observe that for any
$W\in\mathcal H^s(\Omega)$ with $W=0$ in $\Omega$, we have
\begin{align*}
    a_{\eps,N}(E_\eps u,W)
    =\int_{\Omega^c}N_\eps(E_\eps u)(y)W(y)\,dy=0.
\end{align*}
Thus, by bilinearity and symmetry,
\begin{align*}
    a_{\eps,N}(U,V)
    =a_{\eps,N}(E_\eps u,E_\eps v)
    +a_{\eps,N}(U-E_\eps u,V-E_\eps v),
\end{align*}
which immediately yields \eqref{neu:ext1}.

    Now we are going to prove the last claim \eqref{Eu:main1}. To this end, for each $y\in \bbR^n\setminus \overline{\Omega}$, define sets $U_j(y)\coloneqq \{x\in\Omega\,:\,2^{j-2}d_\Omega(y)<|x-y|<2^{j}d_\Omega(y)\}$ and $U_0(y)=B_{d_\Omega(y)}(y)$ to see that $\mathcal{U}\coloneqq \{U_{j}(y)\}_{j\geq0}$ is the open cover of $\bbR^n$. Then, there is a partition of unity $\{\rho_{j,y}\}_j$ subordinate to $\mathcal{U}$ such that 
    \begin{align*}
        |\nabla_x\rho_{j,y}|\leq c(2^{j}d_\Omega(y))^{-1}\quad\text{and}\quad |\nabla_y\rho_{j,y}|\leq \frac{c}{d_\Omega(y)}.
    \end{align*}
    Then we observe for any $y\in \bbR^n\setminus \overline{\Omega}$,
    \begin{align*}
        \phi Eu(y)=\phi(y)\int_{\Omega}\sum_j\rho_{j,y}(x) \frac{u(x)}{|x-y|^{n+2s}}\frac{\,dx}{k(y)}.
    \end{align*}
    where we write $k(y)\coloneqq \int_{\Omega}\frac{\,dz}{|z-y|^{n+2s}}$. Define for $u\in L^2(\bbR^n)$ and $y\in \bbR^n\setminus \Omega$, 
    \begin{align*}
        T_j u(y)\coloneqq 
            \phi(y)\int_{\Omega}\rho_{j,y}(x) \frac{u(x)-u(y)}{|x-y|^{n+2s}}\frac{\,dx}{k(y)}.
    \end{align*}
   We are going to prove that for $q>1$ and $p\in(1,2]$,
   \begin{align}\label{Eu:ineq1}
       \|T_ju\|_{L^q(\bbR^n\setminus \Omega)}\leq c2^{-2sj}\|u\|_{L^q(\bbR^n)}\quad\text{and}\quad  \|\nabla (T_ju)\|_{L^p(\bbR^n\setminus \Omega)}\leq c2^{-(2s-1)j-\frac{j}p}\|u\|_{W^{1,p}(\bbR^n)}
   \end{align}
   First, we observe 
    \begin{align*}
        |T_ju(y)|&\leq c2^{-2sj}\phi(y)(2^{j}d_\Omega(y))^{-n}\int_{\{|x-y|<2^{j}d_\Omega(y)\}\cap \Omega}|u(x)-u(y)|\,dx\leq c2^{-2sj}(\mathcal{M}(|u|)(y)+|u(y)|),
    \end{align*}
    where $\mathcal{M}$ is the standard maximal operator. Thus, using the $L^q-L^q$ estimate of the maximal function, we get the first inequality in \eqref{Eu:ineq1}. Next, we observe
    \begin{equation}\label{Eu:ineq2}
    \begin{aligned}
        |\nabla T_ju(y)|&\leq c2^{-2sj}d_\Omega(y)^{-1}(2^{j}d_\Omega(y))^{-n}\int_{\{|x-y|<2^{j}d_\Omega(y)\}\cap \Omega}|u(x)-u(y)|\,dx+c2^{-2sj}|\nabla u(y)|\\
        &\leq c2^{-(2s-1)j}\int_{0}^{1}(t2^{j}d_\Omega(y))^{-n}\int_{\{|x-y|<t2^{j}d_\Omega(y)\}}|\nabla u(x)|\,dx\,dt+c2^{-2sj}|\nabla u(y)|.
    \end{aligned}
    \end{equation}
    Here, if we naively use the maximal function, then we get the upper bound $c2^{-(2s-1)j}\|u\|_{H^1(\bbR^n)}$ not $c2^{-(2s-1)j-\frac{j}p}\|u\|_{H^1(\bbR^n)}$. To overcome this, we apply a weighted H\"older inequality to use the geometry of the set ${|\{|x-y|<2^{j}d_\Omega(y)\}\cap \Omega|}$ to obtain some additional decay $2^{-\frac{j}p}$. Thus, from \eqref{Eu:ineq2}, Minkowski's inequality and a weighted H\"older inequality, we have 
    \begin{equation}\label{Eu:ineq3}
    \begin{aligned}
        \|\nabla T_ju\|_{L^p(\bbR^n\setminus \Omega)}&\leq c2^{-(2s-1)j}\int_{0}^1\Bigg(\int_{\bbR^n\setminus\Omega}\frac{1}{(t2^jd_\Omega(y))^{pn}}\left(\int_{\{|x-y|<t2^{j}d_\Omega(y)\}}|\nabla u(x)|^pd_\Omega(x)^{\frac{p-1}2}\,dx\right)\\
        &\quad\quad\quad\times\left(\int_{\{|x-y|<t2^{j}d_\Omega(y)\}}d_\Omega(x)^{-\frac{1}{2}}\,dx\right)^{p-1}\,dy\Bigg)^{\frac1p}\,dt+c2^{-2sj}\|u\|_{W^{1,p}(\bbR^n)}\\
        &\leq c2^{-(2s-1)j}\int_{0}^1\left(\int_{\bbR^n}\int_{\bbR^n\setminus\Omega}\frac{\mbox{\Large$\chi$}_{|x-y|<t2^jd_\Omega(y)}(y)}{(t2^jd_\Omega(y))^{n+\frac{p-1}{2}}}|\nabla u(x)|^pd_\Omega(x)^{\frac{p-1}2}\,dy\,dx\right)^{\frac1p}\,dt\\
        &\quad+c2^{-2sj}\|u\|_{W^{1,p}(\bbR^n)},
    \end{aligned}
    \end{equation}
    where $c=c(n,\Omega)$. To further estimate it,
    we observe that for any $x\in \bbR^n\setminus \partial\Omega$, $y\in \bbR^n\setminus\Omega$ and $a>0$, $d_\Omega(x)\leq d_\Omega(y)+|x-y|<(a+1)d_\Omega(y)$ if $|x-y|<ad_\Omega(y)$. Using this, we have
    \begin{align*}
        I\coloneqq\int_{\bbR^n\setminus\Omega}\frac{\mbox{\Large$\chi$}_{|x-y|<ad_\Omega(y)}(y)}{(ad_\Omega(y))^{n+\frac{p-1}2}}\,dy\leq \sum_{i}\int_{E_i}\frac{\mbox{\Large$\chi$}_{|x-y|<ad_\Omega(y)}(y)}{(ad_\Omega(y))^{n+\frac{p-1}2}},
    \end{align*}
where $E_i\coloneqq \left\{y\in \bbR^n\setminus \Omega\,:\, \frac{2^id_\Omega(x)}{a+1}\leq d_\Omega(y)<\frac{2^{i+1}d_\Omega(x)}{a+1}\right\}$. Thus, we get
\begin{align*}
    I\leq c\sum_i \int_{E_i} \frac{\mbox{\Large$\chi$}_{|x-y|<\frac{a}{a+1}2^{i+1}d_\Omega(x)}(y)}{(\frac{a}{a+1}2^{i}d_\Omega(x))^{n+\frac{p-1}2}}\,dy\leq c\sum_{i}a^{-1}2^{-\frac{i(p-1)}2}d_\Omega(x)^{-\frac{p-1}2}\leq c(p)a^{-1}d_\Omega(x)^{-\frac{p-1}{2}}.
\end{align*}
Now plugging it with $a$ replaced by $t2^j$ to \eqref{Eu:ineq3} together with the fact that $p>1$, we derive the second inequality in \eqref{Eu:ineq1}. Using \eqref{Eu:ineq1}, we have for $u\in L^q(\Omega)$ with $q>1$,
\begin{align*}
    \|\phi Eu\|_{L^q(\bbR^n)}\leq c\|u\|_{L^q(\Omega)}.
\end{align*}
Now we show $W^{1,p}$-estimates of $\phi Eu$ to get the desired estimate by interpolation. To this end, by taking $p=2$ when $s>\frac14$ and $p\in(1,2)$ with $p<\frac{1}{1-2s}$ when $s\leq \frac14$, we get
    \begin{align*}
        \|\phi Eu\|_{W^{1,p}(\bbR^n\setminus \Omega)}\leq \sum_{j}\|T_ju\|_{W^{1,p}(\bbR^n\setminus \Omega)}+\|u\|_{W^{1,p}(\bbR^n\setminus \Omega)}\leq c\|u\|_{W^{1,p}(\bbR^n)}.
    \end{align*}
    Moreover, $\phi Eu=u$ in $\partial\Omega$ if $u$ is continuous up to $\overline{\Omega}$, which means that they share the same trace. Therefore, we have for $u\in W^{1.p}(\bbR^n)$,
    \begin{align*}
        \|\phi Eu\|_{W^{1,p}(\bbR^n)}\leq \|u\|_{W^{1,p}(\bbR^n)}
    \end{align*}
    Now using the extension function $w\in W^{1,p}(\bbR^n)$ of $u$, we have
    \begin{align}
        \|\phi Eu\|_{W^{1,p}(\bbR^n)}=\|\phi Ew\|_{W^{1,p}(\bbR^n)}\leq c\|w\|_{W^{1,p}(\bbR^n)}\leq c\|u\|_{W^{1,p}(\Omega)},
    \end{align}
    where $c=c(n,p,\Omega)$.
    For $\alpha\in[s,\min\{2s,1\}]$, we can always find $(q,p)$ such that $q>1$ and $p\in(1,2]$ with $p<\frac1{1-2s}$ when $s\leq\frac14$ such that 
    \begin{align*}
        \frac{\theta}q+\frac{1-\theta}{p}=\frac12\quad\text{and}\quad 1-\theta=\alpha.
    \end{align*}
    Thus, by interpolation, we have \eqref{Eu:main1}. This completes the proof.
\end{proof}
\begin{lemma}\label{lem.bdry.layer}
   Let $\Omega$ be a Lipschitz domain and $u\in H^\alpha(\bbR^n)$ for some $\alpha\in[s,\min\{2s,1\}]$. Then for $\eps>0$, we have
    \begin{align}\label{lem.bdry.layer:goal}
        \iint_{S_\eps}\frac{|u(x)-u(y)|^{2}}{|x-y|^{n+2s}}\,dx\,dy\leq c\eps^{2\alpha-2s}\|u\|^2_{H^\alpha(\bbR^n)}
    \end{align}
    for some constant $c=c(n,s,\alpha,\Omega)$, where $S_\eps\coloneqq \{(x,y)\in \bbR^n\times \bbR^n\,:\, d_\Omega(x)\leq \eps\text{ or }d_\Omega(y)\leq\eps\}$.
\end{lemma}
\begin{proof}
    By a flattening argument and a covering argument, it suffices to show that for $\rho>0$ and $u\in H^\alpha(\bbR^n)$,
    \begin{align}\label{Eu:main2}
       I\coloneqq \int_{\bbR^{n-1}}\int_{0}^\rho\int_{\bbR^n}\frac{|u(x',x_n)-u(y',y_n)|^2}{|x-y|^{n+2s}}\,dy\,dx_n\,dx'\leq c(n,s,\alpha)\rho^{2\alpha-2s}\|u\|^2_{H^\alpha(\bbR^n)}.
    \end{align}For \eqref{Eu:main2}, we divide the proof into two cases. Let $s\leq\frac12$. We observe
 \begin{align*}
     I&\leq\int_{\bbR^{n-1}}\int_{0}^\rho\int_{\bbR^n}\frac{|u(x',x_n)-u(y',x_n)|^2}{|x-y|^{n+2s}}+\int_{\bbR^{n-1}}\int_{0}^\rho\int_{\bbR^n}\frac{|u(y',x_n)-u(y',y_n)|^2}{|x-y|^{n+2s}}\eqqcolon I_1+I_2.
 \end{align*}
    Then 
    \begin{align*}
        I_1\leq c\int_{0}^\rho\int_{\bbR^{n-1}}\int_{\bbR^{n-1}}\frac{|u(x',x_n)-u(y',x_n)|^2}{|x'-y'|^{n-1+2s}}\,dx'\,dy'\,dx_n&\leq c\int_{0}^\rho [u(\cdot,x_n)]^2_{H^{s}(\bbR^{n-1})}\,dx_n\\
        &\leq c\int_{0}^\rho \|u\|^2_{H^{s+\frac12}(\bbR^{n})}\,dx_n\\
        &\leq c\rho \|u\|^2_{H^{s+\frac12}(\bbR^{n})},
    \end{align*}
    where we have used the trace theorem for $H^{s+\frac12}$. 
    Next, we estimate $I_2$ as
    \begin{align*}
        I_2\leq c\int_{0}^\rho\int_{\bbR}\frac{\|u(\cdot,x_n)-u(\cdot,x_n+t)\|_{L^2(\bbR^{n-1})}^2}{|t|^{1+2s}}\,dt\,dx_n\leq c\int_{0}^\rho \|u\|^2_{H^{s+\frac12}(\bbR^{n})}\,dx_n,
    \end{align*}
    where we have applied a Hardy type inequality to the function $f(t)\coloneqq u(\cdot,x_n)-u(\cdot,x_n+t)$. Thus, using $I_1$, $I_2$ and \eqref{lem.bdry.layer:goal} with $\alpha=s$ together with an interpolation argument, we have the desired estimate when $s\leq\frac12$. 
    Let $s>\frac12$. Then we have 
    \begin{align*}
        I&\leq \int_{\bbR^{n}}\int_{|x-y|<\rho}\frac{|u(x',x_n)-u(y',y_n)|^2}{|x-y|^{n+2s}}\,dy\,dx+\int_{\bbR^{n-1}}\int_{0}^\rho\int_{|x-y|>\rho}\frac{|u(x',x_n)-u(y',y_n)|^2}{|x-y|^{n+2s}}\,dy\,dx_n\,dx'\\
        &\leq c\rho^{2-2s}\left(\|\nabla u\|^2_{L^2}+\rho^{-1}\int_{\bbR^{n-1}}\int_{0}^\rho\int_{|x-y|>\rho}\frac{|u(x',x_n)-u(y',y_n)|^2}{|x-y|^{n+1}}\,dy\,dx_n\,dx'\right)\\
        &\leq c\rho^{2-2s}\|u\|^2_{H^1(\bbR^n)},
    \end{align*}
    where we have used the estimate of $I$ with $s=\frac12$ for the last inequality. Similarly, by interpolation, we get the desired estimate \eqref{Eu:main2}. This completes the proof.
\end{proof}

\subsection{Conclusion of the proof}

Now we are ready to prove the main theorem in this section using \autoref{lem.diff.neu} and \autoref{thm.bilinear.neu}. 
\begin{proof}[Proof of \autoref{thm.neumann}]
The proof proceeds similarly as in the proof of \autoref{thm.conv.opt}. First, note that
\begin{align*}
    a_{\eps,N}(E_\eps u_\eps,E_\eps(u_\eps-\overline u))
    =a_{\eps,N}(u_\eps,E_\eps(u_\eps-\overline u)) &=\langle f,u_\eps-\overline u\rangle\\
    &=\overline a_N(\overline u,E(u_\eps-\overline u)) =\overline a_N(E\overline u,E(u_\eps-\overline u)).
\end{align*}
Here we tested the equations for $u_\eps$ and $\overline u$ with $E_\eps(u_\eps-\overline u)$ and $E(u_\eps-\overline u)$,
respectively, and used that $E_\eps u_\eps=u_\eps$ and $E\overline u=\overline u$ by construction of the extension operators.

Hence, by the Poincar\'e inequality, and \autoref{thm.bilinear.neu}, we get for $\alpha\in[s,\min\{2s,1\}]$,
\begin{equation}\label{thm.neumann:ineq1}
\begin{aligned}
    \|u_\eps-\overline{u}\|^2_{H^s(\Omega)} &\leq c[u_\eps-\overline{u}]^2_{H^s(\Omega)}\\
    &\leq c a_{\eps,N}(E_\eps(u_\eps-\overline u), E_\eps(u_\eps-\overline u))\\
    &=c\overline a_N(E\overline u,E(u_\eps-\overline u))
    -ca_{\eps,N}(E_\eps\overline u,
    E_\eps(u_\eps-\overline u))\\
    &=-cb_{\eps,N}(\overline u,u_\eps-\overline u)\\
    &\le c\eps^{\alpha-s}\|\overline u\|_{H^\alpha(\Omega)}
    \|u_\eps-\overline u\|_{H^s(\Omega)},
\end{aligned}
\end{equation}

where $c=c(n,s,\Lambda,\alpha,\Omega)$. Therefore, by \autoref{lem.diff.neu}, we have 
\begin{align*}
     \|u_\eps-\overline{u}\|_{H^s(\Omega)}\leq c\eps^{\min\{2s,1\}-s}\|f\|_{\mathcal{H}^{\min\{1-2s,0\}}(\Omega)}
\end{align*}
for some constant $c=c(n,s,\Omega)$, which proves \eqref{thm.neumann:mainHs}.

Next,  let $v$ be the weak solution to 
    \begin{equation*}
\left\{
\begin{alignedat}{3}
\overline L v&=u_\eps-\overline{u}&&\quad\text{in }\Omega,\\
\overline{N} v&=0&&\quad\text{in }\bbR^n\setminus\Omega.
\end{alignedat} \right.
\end{equation*}
Note that $u_\eps=E_\eps u_\eps$, $\overline u= E\overline u$, $\overline v= E\overline v$ and
\begin{align*}
    a_{\eps,N}(u_\eps,E_\eps v)=a_{\eps,N}(E_\eps u_\eps,E_\eps v)=\langle f,v\rangle=\overline{a}_{N}(\overline u, {E} v)=\overline a_{N}( E\,\overline u, E v).
\end{align*}
Thus, we observe
\begin{align*}
    \|u_\eps-\overline{u}\|^2_{L^2(\Omega)}&=\overline{a}_{N}( E(u_\eps-\overline{u}), Ev)\\
    &=\overline{a}_{N}( E(u_\eps-\overline{u}), Ev)-{a}_{\eps,N}(E_\eps(u_\eps-\overline{u}),E_\eps v)+{a}_{\eps,N}(E_\eps (u_\eps-\overline{u}),E_\eps v)\\
    &=-b_{\eps,N}(u_\eps-\overline{u},v)-b_{\eps,N}(\overline{u},v),
\end{align*}
where we have used
\begin{align*}
    {a}_{\eps,N}(E_\eps (u_\eps-\overline{u}),E_\eps v)={a}_{\eps,N}(E_\eps (u_\eps-\overline{u}),E_\eps v)-\overline{a}_{N}({E}\,\overline{u}, E v)+\overline{a}_{N}({E}\,\overline{u}, E v)=-b_{\eps,N}(\overline{u},v).
\end{align*}
Therefore, by using \autoref{thm.bilinear.neu}, we have for $\beta=\min\{1,2s\}$,
\begin{align*}
     \|u_\eps-\overline{u}\|^2_{L^2(\Omega)}\leq c\eps^{\beta-s}\|u_\eps-\overline{u}\|_{H^s(\Omega)}\|v\|_{H^\beta(\Omega)}+c\eps^{\alpha+\beta-2s}\|\overline{u}\|_{H^\alpha(\Omega)}\|v\|_{H^\beta(\Omega)},
\end{align*}
where $c=c(n,s,\Lambda,\alpha,\Omega)$.
Combining it with \eqref{thm.neumann:ineq1} and using \autoref{lem.diff.neu}, we have 
\begin{align*}
    \|u_\eps-\overline{u}\|_{L^2(\Omega)}\leq c\eps^{\alpha+\min\{1,2s\}-2s}\|\overline{u}\|_{\mathcal{H}^\alpha(\Omega)}
\end{align*}
for some constant $c=c(n,s,\Lambda,\alpha,\Omega)$. When $f\in \mathcal{H}^{-s}(\Omega)$, then using the standard energy estimate $\|\overline{u}\|_{H^s(\Omega)}\leq c\|f\|_{\mathcal{H}^{-s}(\Omega)}$, we have
\begin{align}\label{thm.neumann:ineq2}
     \|u_\eps-\overline{u}\|_{L^2(\Omega)}\leq c\eps^{\min\{1,2s\}-s}\|f\|_{\mathcal{H}^{-s}(\Omega)}.
\end{align}
On the other hand, when $f\in H^{\min\{1-2s,0\}}$, then by \autoref{lem.diff.neu}, we obtain
\begin{align}\label{thm.neumann:ineq3}
     \|u_\eps-\overline{u}\|_{L^2(\Omega)}\leq c\eps^{\min\{2-2s,2s\}}\|f\|_{\mathcal{H}^{\min\{1-2s,0\}}(\Omega)}.
\end{align}
Therefore, interpolating \eqref{thm.neumann:ineq2} and \eqref{thm.neumann:ineq3}, we derive the desired estimate \eqref{thm.neumann:mainL2}. This completes the proof.
\end{proof}

\section{Sharpness of our main results}
\label{sec:sharpness}

In this section, we construct examples to show that the $L^2$ convergence rates given in \autoref{thm.conv.opt} and \autoref{thm.neumann} are sharp. We present examples for the Dirichlet and Neumann problems in the first and second subsection, respectively.

\subsection{Dirichlet problem}

In this subsection, we find kernels $K=K(x,y)$ such that 
\begin{equation}\label{ex.cond.kernel}
\begin{aligned}
    &K(x,y)=K(y,x),\quad K(x+p,y+q)=K(x,y)\text{ for any }p,q\in \Z^n,\quad \frac12\leq K\leq 2,\\
    &\iint_{\mathbb{T}^n\times \mathbb{T}^n}K(x,y)\,dx\,dy=1
\end{aligned}
\end{equation}
and show that the corresponding weak solutions $u_\eps$ and $\overline{u}$ of
\begin{equation}\label{ex.dir.eq}
\left\{\begin{aligned}
L_\eps u_\eps&=f&&\quad\text{in }B_1,\\
u_\eps&=0&&\quad\text{in }\bbR^n\setminus B_1,
\end{aligned}\right.
\qquad
\left\{\begin{aligned}
\overline L\overline u&=f&&\quad\text{in }B_1,\\
\overline u&=0&&\quad\text{in }\bbR^n\setminus B_1,
\end{aligned}\right.
\end{equation}
where $f\in H^{-s+t}(B_1)$ for $t\in[0,\min\{s,1-s\}]$ with $\|f\|_{H^{-s+t}(B_1)}=1$, satisfy
\begin{align}\label{ex.dir.goal}
    \|u_\eps-\overline{u}\|_{L^2(B_1)}\geq \frac1c(\eps^{s+t}\mbox{\Large$\chi$}_{\{s<1/2\}}+\eps^{1-s+t}\mbox{\Large$\chi$}_{\{s>1/2\}}+\eps^{\frac12+t}(1+|\ln\eps|)^{\theta(t)}\mbox{\Large$\chi$}_{\{s=1/2\}})
\end{align}
for some constant $c=c(n,s,t)$ with $\theta(t)=1$ if $t<\frac12$ and $\theta(\frac12)=2$, whenever $\eps\leq \eps_0$ for some small constant $\eps_0=\eps_0(n,s)$. 

In addition, if $s=\frac12$ and $f\in H^{\alpha}(B_1)$ for some $\alpha>0$ with $\|f\|_{H^{\alpha}(B_1)}=1$, then we have 
\begin{align}\label{ex.dir.goal2}
    \|u_\eps-\overline{u}\|_{L^2(B_1)}\geq \frac1c\eps(1+|\ln\eps|)^{\frac32}.
\end{align}

Note that by the last condition in \eqref{ex.cond.kernel}, the homogenized coefficient satisfies $\overline{K}\equiv1$.

The main idea is that rather than estimating the $L^2$ norm of $u_\eps-\overline{u}$ directly, we derive the lower bound by testing equations with a suitable function. For example, when $s<\frac12$, we consider a test function $v\in H^s(\bbR^n)$ with $v\equiv 0$ in $\bbR^n\setminus B_1$ and $\|L_\eps v\|_{L^2(B_1)}\leq c$. From \eqref{ex.formula}, we observe
\begin{align*}
    \langle u_\eps-\overline{u},L_\eps v\rangle=\langle L_\eps(u_\eps-\overline{u}),v\rangle=\langle(\overline{L}-L_\eps)\overline{u},v\rangle.
\end{align*}
Applying H\"older's inequality, we obtain
\begin{align*}
   \|u_\eps-\overline{u}\|_{L^2(B_1)}\geq \frac{|\langle(\overline{L}-L_\eps)\overline{u},v\rangle|}{\|L_\eps v\|_{L^2(B_1)}}. 
\end{align*}
Thus, we reduce the problem to finding a suitable kernel $K$ and a test function $v$ for which the desired lower bound can be established. 

The same strategy applies when $s\geq\frac12$ with a few modifications. In the critical case $s=\frac12$, to capture the logarithmic factor, we construct $v$ as a perturbation of $\overline{u}$ by subtracting an average of rescaled versions of $\overline{u}$ with respect to the measure $\frac{dh}{h}$ (see \eqref{ex.dir.s=1/2:defn.v} for a precise definition of $v$). 

\begin{example}
\begin{itemize}[leftmargin=*]
\item Let $s<\frac12$ and $t\in[0,s]$. Define $K=K(x,y)$ by 
    \begin{align}\label{defn.K.s<1/2}
        K(x,y)\coloneqq 1+\frac{1}{4}(\cos(2\pi x_1)+\cos(2\pi y_1))
    \end{align}
    to see that $K$ satisfies \eqref{ex.cond.kernel}.  Next, define the functions 
    \begin{equation*}
        v_\eps(x)\coloneqq \eps^{2s}\cos(2\pi x_1/\eps)\phi(x)\quad\text{and}\quad f_{\eps,t}(x)\coloneqq \eps^{t-s}\phi(x)\cos\left(\frac{4\pi x_1}{\eps}\right)
    \end{equation*}for a nonnegative cutoff function $\phi\in C_c^\infty(B_{\frac12})$ with $\phi\equiv 1$ in $B_{\frac14}$. Then using the fact that $s<\frac12$ and $\cos(x)$ and $\phi(x)$ are smooth and bounded, we deduce 
    \begin{align*}
        |L_\eps v_\eps(x)|\leq c\quad\text{and}\quad\|f_{\eps,t}\|_{H^{-s+t}(B_1)}\leq c.
    \end{align*} 
    In addition, for $\psi_\eps(x)\coloneqq \eps^{s-t}\phi(x)\cos\left(\frac{4\pi x_1}{\eps}\right)$, we observe
    \begin{align*}
        \frac{|\langle f_{\eps,t},\psi_\eps\rangle|}{\|\psi_\eps\|_{H^{s-t}(\bbR^n)}}\geq\frac{1}{c}{\left|\int_{B_1}f_{\eps,t}\psi_\eps\right|}\geq\frac1c\int_{B_1}\phi^2(x)\cos^2\left(\frac{4\pi x_1}{\eps}\right)\,dx\geq\frac1c,
    \end{align*}
    where we have used the fact that $\|\psi_\eps\|_{H^{s-t}(\bbR^n)}\leq c$. By duality, we have the lower bound
    \begin{align*}
        \frac1c\leq \|f_{\eps,t}\|_{H^{-s+t}(B_1)}.
    \end{align*}    
    Let $u_\eps$ and $\overline{u}$ be solutions of \eqref{ex.dir.eq} with $f=\frac{f_{\eps,t}}{\|f_{\eps,t}\|_{H^{-s+t}(B_1)}}$. 

    To prove \eqref{ex.dir.goal}, we observe that by symmetry and the equations for $u_\eps$ and $\overline u$, we have
    \begin{align}\label{ex.formula}
    \langle u_\eps-\overline u,L_\eps v_\eps\rangle
    &=\langle L_\eps(u_\eps-\overline u),v_\eps\rangle
    =\langle(\overline L-L_\eps)\overline u,v_\eps\rangle.
    \end{align}
    Thus, by H\"older's inequality and the uniform boundedness of $L_\eps v_\eps$, we obtain
    \begin{align}\label{ex.less:ineq1}
    |u_\eps-\overline u\|_{L^2(B_1)}
    &\geq\frac{|\langle(L_\eps-\overline L)
    \overline u,v_\eps\rangle|}
    {\|L_\eps v_\eps\|_{L^2(B_1)}}
    \geq\frac1c|\langle(L_\eps-\overline L)
    \overline u,v_\eps\rangle|.
    \end{align}

    Thus, it suffices to show $\langle(L_\eps-\overline{L})\overline{u},v\rangle\geq \frac{\eps^{s+t}}c$. First, using the equation $\overline{L}\overline{u}=\frac{f_{\eps,t}}{\|f_{\eps,t}\|_{H^{-s+t}(B_1)}}$, we observe 
    \begin{align*}
        \langle(L_\eps-\overline{L})\overline{u},v_\eps\rangle&=\int_{B_1}\frac{\cos(2\pi x_1)}4v_\eps(x) \overline{L}\overline{u}(x)\,dx+\int_{B_1}v_\eps(x)\int_{\bbR^n}\frac{\overline{u}(x)-\overline{u}(y)}{|x-y|^{n+2s}}\cos(2\pi y_1/\eps)\,dy\,dx\\
        &=\frac{\eps^{2s}}4 \int_{B_1}\cos(2\pi x_1/\eps)^2\phi f_{\eps,t}\,dx+\frac{1}4\int_{B_1}v_\eps(x) \int_{\bbR^n}\frac{\overline{u}(x)-\overline{u}(y)}{|x-y|^{n+2s}}\cos(2\pi y_1/\eps)\eqqcolon J_1+J_2.
    \end{align*}
    First, we estimate $J_1$ as
    \begin{align*}
        J_1&\geq \frac{\eps^{s+t}}{c}\int_{B_1}\cos(2\pi x_1/\eps)^2\cos(4\pi x_1/\eps)\phi^2(x)\,dx\\
        &\geq \frac{\eps^{s+t}}{c}\int_{B_1}\left(\frac14+\frac{\cos(4\pi x_1/\eps)}2+\frac{\cos(8\pi x_1/\eps)}4\right)\phi^2(x)\,dx,
    \end{align*}
    where we have used the fact that $\frac1c\leq \|f_{\eps,t}\|_{H^{-s+t}(B_1)}\leq c$. 
    Thus, by using Riemann--Lebesgue lemma, we have 
    \begin{align*}
        J_1\geq \frac{\eps^{s+t}}{c}
    \end{align*}
    provided that $\eps\leq \eps_1$ for some small constant $\eps_1=\eps_1(n,s)$.
    
    Next, as $\phi=\overline{u}=0$ in $\bbR^n\setminus B_1$, we rewrite $J_2$ as
    \begin{align*}
        J_2=\frac{\eps^{2s}}4\int_{B_1}\int_{\bbR^n}\overline{u}(x)\frac{\phi(x)-\phi(y)}{|x-y|^{n+2s}}\cos(2\pi x_1/\eps)\cos(2\pi y_1/\eps)\,dx\,dy.
    \end{align*}
    Note that as $\phi\in C_c^\infty(B_{\frac12})$, we have 
    \begin{align*}
        \left|\int_{\bbR^n}\frac{\phi(x)-\phi(y)}{|x-y|^{n+2s}}\cos(2\pi y_1/\eps)\,dy\right|&=\left|\int_{|x-y|<\eps}\frac{\phi(x)-\phi(y)}{|x-y|^{n+2s}}\cos(2\pi y_1/\eps)\,dy\right|\\
        &\quad+\left|\int_{|x-y|\geq\eps}\frac{\phi(x)-\phi(y)}{|x-y|^{n+2s}}\cos(2\pi y_1/\eps)\,dy\right|\\
        &\leq c\eps^{1-2s}+c\eps\left|\int_{|x-y|\geq\eps}\frac{\phi(x)-\phi(y)}{|x-y|^{n+2s}}\partial_1(\sin(2\pi y_1/\eps))\,dy\right|.
    \end{align*}
    We further estimate it as 
    \begin{align*}
        \left|\int_{\bbR^n}\frac{\phi(x)-\phi(y)}{|x-y|^{n+2s}}\cos(2\pi y_1/\eps)\,dy\right|&\leq c\eps^{1-2s}+c\eps\int_{|x-y|\geq\eps}\left|\partial_1\left(\frac{\phi(x)-\phi(y)}{|x-y|^{n+2s}}\right)\right|\,dy\\
        &\quad+c\eps\int_{|x-y|=\eps}\frac{|\phi(x)-\phi(y)|}{|x-y|^{n+2s}}\,dy\\
        &\leq c\eps^{1-2s},
    \end{align*}
    which implies $|J_2|\leq c\eps$.
    Thus, for $\eps\leq\eps_2$ we have $ |J_2|\leq \frac{\eps^{2s}}{2c}$ as $s<\frac12$. Combining this with the estimate of $J_1$ yields
    \begin{align*}
       \langle(L_\eps-L)\overline{u},v_\eps\rangle\geq \frac{\eps^{s+t}}{2c},
    \end{align*}
    whenever $\eps\leq \eps_0\coloneqq \min\{\eps_1,\eps_2\}$.
     Combining this with \eqref{ex.less:ineq1}, we get if $\eps\leq \eps_0$,
     \begin{align*}
          \|u_\eps-\overline{u}\|_{L^2(B_1)}\geq \frac{\eps^{s+t}}c,
     \end{align*}
     where $c=c(n,s,t)$ is independent of $\eps$.

\item Let $s=\frac12$ and assume $\eps<\frac14$ to see that $|\ln\eps|\geq 1$. Define the coefficient $K=K(x,y)$ by 
\begin{align*}
    K\coloneqq 1+\frac14\sin(2\pi(x_1+y_1)).
\end{align*}
We observe that $K$ satisfies \eqref{ex.cond.kernel}. 
In addition, as the sine function is odd, we have 
\begin{equation}\label{ex.dir.s=1/2:odd}
    \langle (\overline{L}-L_\eps)u,\phi \rangle=0
\end{equation}
for even functions $u,\phi\in H^s(\bbR^n)$.

To show the lower bound \eqref{ex.dir.goal}, we first construct a suitable test function $v$. Fix a small constant $\gamma$ that will be chosen later (see \eqref{ex.dir.s=1/2:choi.gamma}) and set $\delta\coloneqq \eps^{\gamma}$. Now we define 
\begin{align}\label{ex.dir.s=1/2:defn.v}
    v(x)\coloneqq (1-|x|^2)_+^{\frac12}-\left(\int_{\delta}^{\frac12}((1-h)^2-|x|^2)_+^{\frac12}\frac{\,dh}{h}\right)\left(\int_{\delta}^{\frac12}\frac{\,dh}{h}\right)^{-1}.
\end{align}
Then we see that $v$ is radial and $v\in H^{\frac12}(\bbR^n)$. We will use the following duality identity 
\begin{align*}
    \langle u_\eps-\overline{u},\overline{L}v\rangle=\langle (\overline{L}-L_\eps)u_\eps,v\rangle,
\end{align*}
which hols true since $u_\eps$ and $\overline{u}$ are solutions of \eqref{ex.dir.eq}.

First, from \eqref{ex.aux:ineq2}, we have $\|\overline{L}v\|_{L^2(B_1)}\leq c|\ln\delta|^{-\frac12}$, which implies 
\begin{align}\label{s=12.dual}
    \|u_\eps-\overline{u}\|_{L^2(B_1)}\geq c|\ln\delta|^{\frac12}|\langle (\overline{L}-L_\eps)u_\eps,v\rangle|.
\end{align}
Now we will construct explicit solutions $u_\eps$. To this end, for a function  $\varphi=\varphi(t)$ with $\varphi(t)\equiv0$ in $t\leq 1$ and $\varphi(t)\equiv 1$ in $t\geq2$, we define 
\begin{align*}
    \psi_\eps(x)\coloneqq -\varphi(\eps^{-\frac12}(1-|x|))\cos(4\pi x_1/\eps)\partial_1\overline{w}(x),
\end{align*}
where $w(x)\coloneqq (1-|x|^2)_+^{\frac12}$. Then by the action of the cutoff function $\varphi$, we have $\psi_\eps\in H^s(\bbR^n)$. Next, by simple computations, we obtain
\begin{align}\label{ex.dir.s=1/2:ineq21}
   \|\psi_\eps\|_{L^2(\bbR^n)}\leq c|\ln \eps|^{\frac12},\quad \|\nabla \psi_\eps\|_{L^2(\bbR^n)}\leq c\eps^{-1} |\ln \eps|^{\frac12},\quad \|\nabla^2 \psi_\eps\|_{L^2(\bbR^n)}\leq c\eps^{-2} |\ln \eps|^{\frac12},
\end{align}
and 
\begin{align}\label{ex.dir.s=1/2:ineq2}
    \frac1c\eps^{-\frac12}|\ln\eps|^{\frac12}\leq \|\psi_\eps\|_{H^{\frac12}(\bbR^n)}\leq c\eps^{-\frac12}|\ln\eps|^{\frac12}.
\end{align}
On the other hand, by \eqref{ex.aux:ineq1} with $\delta=\eps$ and using the fact that $\psi_\eps(x)=0$ when $1-\eps^{\frac12}\leq |x|$,
\begin{align*}
   I\coloneqq |\langle (\overline{L}-L_\eps)w,\psi_\eps\rangle|\geq c_0\int_{\bbR^n}\varphi(\eps^{-\frac12}(1-|x|))\cos(4\pi x_1/\eps)^2|\partial_1w|^2\,dx-c\int_{\bbR^n}\psi_\eps
\end{align*}
for some small positive constant $c_0=c_0(n)$.
Using the fact that $\cos(4\pi x_1/\eps)^2=\frac{1+\cos(8\pi x_1/\eps)}{2}$ and integrating by parts together with the fact that $\int_{\bbR^n}|\partial_1(\varphi(\eps^{-\frac12}(1-|x|))|\partial_1 \overline{u}|^2)|\leq c(\eps^{-\frac12}|\ln\eps|+\eps^{-1}) $, we further estimate $I$ as 
\begin{align}\label{ex.dir.s=1/2:ineq3}
    I&\geq \frac{c_0}{2}\int_{\bbR^n}\varphi(\eps^{-\frac12}(1-|x|))|\partial_1\overline{u}|^2-c\eps\int_{\bbR^n}\partial_1(\varphi(\eps^{-\frac12}(1-|x|))|\partial_1\overline{u}|^2) |\sin(8\pi x_1/\eps)|-c\geq \frac{c_0}{4}|\ln\eps|
\end{align}
by taking $\eps\leq \eps_0$ for some small constant $\eps_0=\eps_0(n)$. In addition, using the fact that $|(1-h)^2-|x|^2|=(1-h-|x|)(1-h+|x|)$ for $1-h>|x|$, we have
\begin{align*}
    \|\nabla(v-w)\|^2_{L^2(\bbR^n)}&\leq c|\ln\delta|^{-2}\int_{\bbR^n}\left(\int^{\min\{\frac12,1-|x|\}}_{\delta}\frac{\,dh}{h\sqrt{(1-|x|-h)_+}}\right)^2\,dx\\
    &\leq c\int_{\{\delta<1-|x|\}}\frac{\,dx}{(1-|x|)}\leq c(n)|\ln\delta|
\end{align*}
for $w(x)=(1-|x|^2)_+^{\frac12}$, which shows
\begin{align}\label{s=12.vH1}
\|v-w\|_{H^1(\bbR^n)}\leq c|\ln\delta|^{\frac12}.    
\end{align}
Moreover, using \eqref{ex.dir.s=1/2:ineq3} and \autoref{thm.bilinear} and taking $\gamma$ sufficiently small, we have
\begin{equation}\label{s=1/2:vv}
\begin{aligned}
    |\langle (\overline{L}-L_\eps)v,\psi_\eps\rangle|\geq \frac{c_0|\ln\eps|}{4}-|\langle (\overline{L}-L_\eps)(v-w),\psi_\eps\rangle|&\geq \frac{c_0|\ln\eps|}{4}-c\eps^{\frac12}\|v-w\|_{H^{1}}\|\psi_\eps\|_{H^{\frac12}}\\
    &\geq \frac{c_0|\ln\eps|}{4}-c|\ln\delta|^{\frac12}|\ln\eps|^{\frac12}\\
    &\geq \frac{c_0}{8}|\ln\eps|,
\end{aligned}
\end{equation}where we have also used the fact that 
\begin{align*}
    \int_{B_1}\int_{\bbR^n\setminus B_1}\frac{|\psi_\eps(x)(v-w)(x)|}{|x-y|^{n+1}}\,dy\,dx\leq c\eps^{-\frac12}\|\psi_\eps\|_{L^2(B_1)}\|v-w\|_{L^2(B_1)}.
\end{align*}
Now we divide the proof into three cases depending on the range of $t\geq0$. In addition, we construct different solutions $u_\eps$ and $\overline{u}$, and the corresponding right-hand side $f$. 
\begin{itemize}
    \item Let $t\in [0,\frac12)$. By duality  together with \eqref{ex.dir.s=1/2:ineq2}, we observe 
    \begin{align*}
        \|L_\eps \psi_\eps\|_{H^{-\frac12}(\bbR^n)}\leq [\psi_\eps]_{H^{\frac12}(\bbR^n)}\leq c\eps^{-\frac12}|\ln\eps|^{\frac12}.
    \end{align*}
    Moreover, as in \eqref{ex.s>12.lepsveps}, we have 
    \begin{align*}
        \|L_\eps \psi_\eps\|_{L^2(\bbR^n)}\leq c(\eps\|\nabla^2\psi_\eps\|_{L^2}+\|\nabla\psi_\eps\|_{L^2}+\eps^{-1}\|\psi_\eps\|_{L^2})\leq c\eps^{-1}|\ln\eps|^{\frac12}.
    \end{align*}
    Thus, by interpolation, we have $\|L_\eps \psi_\eps\|_{H^{t-\frac12}(\bbR^n)}\leq c\eps^{-\frac12-t}|\ln\eps|^{\frac12}$. In addition, we obtain 
    \begin{align*}
        \|L_\eps\psi_\eps\|_{H^{t-\frac12}(B_{1})}\geq \frac{\langle L_\eps\psi_\eps,\psi_\eps\rangle }{\|\psi_\eps\|_{H^{\frac12-t}(\bbR^n)}}\geq \frac1c\frac{[\psi_\eps]^2_{H^{\frac12}(\bbR^n)}}{\eps^{-\frac12+t}|\ln\eps|^{\frac12}}\geq \frac1c\eps^{-\frac12-t}|\ln\eps|^{\frac12},
    \end{align*}
    where we have used \eqref{ex.dir.s=1/2:ineq2} and the fact that $\|\psi\|_{H^{\frac12-t}(\bbR^n)}\geq c\eps^{-\frac12+t}|\ln\eps|^{\frac12}$ by interpolating the estimates given in \eqref{ex.dir.s=1/2:ineq21}. 
    Define $f_{\eps,t}\coloneqq \frac{\eps^{\frac12+t}}{|\ln\eps|^{\frac12}}L_\eps\psi_\eps$ to see that $\frac1c\leq\|f_{\eps,t}\|_{H^{t-\frac12}(B_{1})}\leq c$. Now let $u_\eps$ and $\overline{u}$ be weak solutions of \eqref{ex.dir.eq} with $f=\frac{f_{\eps,t}}{\|f_{\eps,t}\|_{H^{t-\frac12}}}$. Then by uniqueness, we have $u_\eps=\frac{\eps^{\frac12+t}\psi_\eps}{|\ln\eps|^{\frac12}\|f_{\eps,t}\|_{H^{t-\frac12}(\bbR^n)}}$.  Now using \eqref{s=12.dual} and \eqref{s=1/2:vv} together with the fact that $\frac1c\leq\|f_{\eps,t}\|_{H^{t-\frac12}(B_{1})}\leq c$, we get
    \begin{align*}
        \|u_\eps-\overline{u}\|_{L^2(B_1)}\geq \frac1c|\ln\delta|^{\frac12}\frac{\eps^{\frac12+t}}{|\ln\eps|^{\frac12}} |\langle (\overline{L}-L_\eps)v,\psi_\eps\rangle|\geq \frac{1}c\eps^{\frac12+t}|\ln\eps|.
    \end{align*}
    This implies the desired lower bound.
    \item Let $t=\frac12$. Here, let $f=\frac{\overline{L}v}{\|\overline{L}v\|_{L^2(B_1)}}$ and let $u_\eps$ and $\overline{u}$ solve \eqref{ex.dir.eq}. By uniqueness, $\overline{u}=\frac{v}{\|\overline{L}v\|_{L^2(B_1)}}$. Then we have 
    \begin{align*}
        |\langle L_\eps(u_\eps-\overline{u}),\psi_\eps\rangle|=|\langle (L_\eps-\overline{L})\overline{u},\psi_\eps\rangle|&=\frac{1}{\|Lv\|_{L^2(B_1)}}|\langle (L_\eps-\overline{L})v,\psi_\eps\rangle|
        \geq \frac1c|\ln\eps|^{\frac32}.
    \end{align*}
    Next, by H\"older's inequality, we get
    \begin{align*}
         |\langle L_\eps(u_\eps-\overline{u}),\psi_\eps\rangle|\leq \|u_\eps-\overline{u}\|_{H^{\frac12}(\bbR^n)}\|\psi_\eps\|_{H^{\frac12}(\bbR^n)}\leq c\eps^{-\frac12}|\ln\eps|^{\frac12}\|u_\eps-\overline{u}\|_{H^{\frac12}(\bbR^n)}.
    \end{align*}
    Combining the above two inequalities yields
    \begin{align}\label{t=12}
        \|u_\eps-\overline{u}\|_{H^{\frac12}(\bbR^n)}\geq \frac1c\eps^{\frac12}|\ln\eps|.
    \end{align}
    On the other hand, using the equation and \eqref{ex.dir.s=1/2:odd} together with the fact that $\overline{u}$ is even, we derive
    \begin{align*}
       \langle f_\eps,u_\eps-\overline{u}\rangle=\langle {L}_\eps u_\eps,u_\eps-\overline{u}\rangle&=\langle {L}_\eps (u_\eps-\overline{u}),u_\eps-\overline{u}\rangle+\langle L_\eps \overline{u},u_\eps-\overline{u}\rangle\\
       &=\langle {L}_\eps (u_\eps-\overline{u}),u_\eps-\overline{u}\rangle+\langle\overline{u},(\overline{L}-L_\eps)\overline{u}\rangle=\langle {L}_\eps (u_\eps-\overline{u}),u_\eps-\overline{u}\rangle.
    \end{align*}
    By H\"older's inequality together with the fact that $\|f_\eps\|_{L^2(B_1)}=1$ and \eqref{t=12}, we deduce
    \begin{align*}
        \|u_\eps-\overline{u}\|_{L^2(B_1)}\geq \frac1c\eps|\ln\eps|^{2}.
    \end{align*}
    \item $t=\frac12+\alpha$ for some 
    $\alpha>0$. Let $\overline{u}$ and $u_\eps$ be solutions of \eqref{ex.dir.eq} with $f=c$ such that $\overline{L}w=f$ in $B_1$, where $w(x)=(1-|x|^2)_+^{\frac12}$. By normalization, we may assume $c=1$. Next, using \eqref{ex.dir.s=1/2:odd} together with the fact that $\overline{u}(=w(x))$ and $v$ are even, and employing the equation, we have 
\begin{equation}\label{ex.dir.s=1/2:ineq-1}
\begin{aligned}
    \langle (\overline{L}-L_\eps)u_\eps,v\rangle&=\langle (\overline{L}-L_\eps)(u_\eps-\overline{u}),\overline{u}\rangle+\langle (\overline{L}-L_\eps)(u_\eps-\overline{u}),v-\overline{u}\rangle\\
    &=\langle (u_\eps-\overline{u},L_\eps(u_\eps-\overline{u})\rangle+\langle \overline{L}(u_\eps-\overline{u}),v-\overline{u}\rangle.
\end{aligned}
\end{equation}
    We are going to prove
     \begin{align}\label{ex.dir.s=1/2:ineq0}
         \|u_\eps-\overline{u}\|_{H^{\frac12}(\bbR^n)}\geq c(\eps|\ln\eps|)^{-\frac12}
     \end{align}
     for some constant $c=c(n)$. 

    For the first inequality, we observe for $\psi\in H^{\frac12}(\bbR^n)$ with $\psi\equiv 0$ in $\bbR^n\setminus B_1$,
    \begin{align*}
        \langle L_\eps (u_\eps-\overline{u}),\psi\rangle=\langle (\overline{L}-L_\eps)\overline{u},\psi\rangle,
    \end{align*}
    which implies
    \begin{align}\label{ex.dir.s=1/2:ineq1}
        \|u_\eps-\overline{u}\|_{H^{\frac12}(\bbR^n)}\geq \frac{|\langle (\overline{L}-L_\eps)\overline{u},\psi\rangle|}{\|\psi\|_{H^{\frac12}(\bbR^n)}},
    \end{align}
    where we have used the fact that 
    \begin{align*}
        \langle L_\eps (u_\eps-\overline{u}),\psi\rangle&=\int_{\bbR^n}\psi(x)L_\eps(u_\eps-\overline{u})(x)\,dx\\
        &=\frac12\iint_{\bbR^n}\frac{((u_\eps-\overline{u})(x)-(u_\eps-\overline{u})(x)(y))(\psi(x)-\psi(y))}{|x-y|^{n+1}}K\left(\frac{x}{\eps},\frac{y}{\eps}\right)\\
        &\leq c\|u_\eps-\overline{u}\|_{H^{\frac12}(\bbR^n)}\|\psi\|_{H^{\frac12}(\bbR^n)}.
    \end{align*}
Now, combining \eqref{ex.dir.s=1/2:ineq1}, \eqref{ex.dir.s=1/2:ineq2} and \eqref{ex.dir.s=1/2:ineq3}, we prove \eqref{ex.dir.s=1/2:ineq0}. Applying \autoref{thm.bilinear} to the last term in the right-hand side of \eqref{ex.dir.s=1/2:ineq-1} and using \eqref{s=12.dual},  we derive 
\begin{align*}
    \|u_\eps-\overline{u}\|_{L^2(B_1)}|\ln\delta|^{-\frac12}\geq \frac1c\|u_\eps-\overline{u}\|^2_{H^{\frac12}(\bbR^n)}-c\eps^{\frac12}\|v-\overline{u}\|_{H^1(\bbR^n)}\|u_\eps-\overline{u}\|_{H^{\frac12}(\bbR^n)}
\end{align*}
for some constant $c=c(n)$. Now taking $\gamma=\gamma(n)$ sufficiently small, we get 
\begin{align}\label{ex.dir.s=1/2:choi.gamma}
    c|\ln\eps|^{-\frac12}\|u_\eps-\overline{u}\|_{L^2(B_1)}\geq \frac1c\|u_\eps-\overline{u}\|_{H^{\frac12}(\bbR^n)}(\eps|\ln\eps|)^{\frac12}(1-c\sqrt{\gamma})\geq \frac{1}{c}\eps|\ln\eps|,
\end{align}
which implies \eqref{ex.dir.goal}.
\end{itemize}

     \item Let $s>\frac12$ and $t\in[0,1-s]$. Define $K=K(x,y)$ by 
     \begin{align*}
         K(x,y)\coloneqq 1+\frac14 \cos(2\pi x_1)+\frac14 \cos(2\pi y_1).
     \end{align*}
     Then the kernel $K$ satisfies \eqref{ex.cond.kernel}. In contrast to the case $s<\frac12$, we will use the following duality argument: 
     \begin{align}\label{ex.s>1/2:dual}
         \langle u_\eps-\overline{u},\overline{L}v\rangle=\langle \overline{L}(u_\eps-\overline{u}),v\rangle=\langle(\overline{L}-L_\eps){u}_\eps,v\rangle=\langle u_\eps,(\overline{L}-L_\eps)v\rangle,
     \end{align}
     which holds for $v\in H^s(\bbR^n)$ with $v\equiv 0$ in $\bbR^n\setminus B_1$, provided that $u_\eps$ and $\overline{u}$ solve \eqref{ex.dir.eq}. To this end, fix a nonnegative cutoff function $\phi\in C_c^\infty(B_{\frac12})$ with $\phi\equiv 1$ in $B_{\frac14}$, define $w_\eps(x)\coloneqq \eps^{2s}\sin(2\pi x_1/\eps)\phi(x)$. Then we observe
     \begin{align*}
         \|L_\eps w_\eps\|_{H^{-s}(B_1)}\leq c\|w_\eps\|_{H^s(\bbR^n)}\leq c\eps^s .
     \end{align*}
     Moreover, by a change of variables, Taylor's formula and the fact that $|\nabla_yK(x,y)|\leq c $, we have
     \begin{equation}\label{ex.s>12.lepsveps}
     \begin{aligned}
         |L_\eps w_\eps(x)|&\leq \left|\int_{|z|<\eps}\frac12\frac{2w_\eps(x)-w_{\eps}(x+z)-w_\eps(x-z)}{|z|^{n+2s}}K\left(\frac{x}\eps,\frac{x+z}{\eps}\right)\,dy\right|\\
         &\quad+\left|\int_{|z|<\eps}\frac12\frac{w_\eps(x)-w_{\eps}(x-z)}{|z|^{n+2s}}\left[K\left(\frac{x}\eps,\frac{x+z}{\eps}\right)-K\left(\frac{x}\eps,\frac{x-z}{\eps}\right)\right]\,dy\right|+\int_{|z|>\eps}\frac{c\eps^{2s}\,dz}{|z|^{n+2s}}\\
         &\leq  c,
     \end{aligned}
     \end{equation}
     which implies $\|L_{\eps}w_\eps\|_{H^{-s+t}(B_1)}\leq c\eps^{s-t}$ by interpolation. In addition, we observe 
     \begin{align}\label{s<1/2:lower}
         \eps^{t-s}\|L_\eps w_\eps\|_{H^{-s+t}(B_1)}\geq \eps^{t-s}\frac{\langle L_\eps w_\eps,w_\eps\rangle}{\|w_\eps\|_{H^{s-t}(B_1)}}\geq \eps^{t-s}\frac{[w_\eps]^2_{H^s(\bbR^n)}}{c\eps^{s+t}}\geq\frac1c,
     \end{align}
     where we have used the fact that $\|w_\eps\|_{H^{s-t}(\bbR^n)}\leq c\eps^{s+t}$ and  $[w_\eps]_{H^s(B_1)}\geq \frac{\eps^s}c$ . Note that the upper bound directly follows from interpolation between $\|w_\eps\|_{H^s}\leq c\eps^s$ and $\|w_\eps\|_{L^2}\leq c\eps^{2s}$. For the lower bound, by using scaling and periodicity, we get
     \begin{align*}
         [v_\eps]^2_{H^s(B_1)}\geq \frac1c\eps^{-n+2s}\iint_{B_{\frac1{4\eps}}\times B_{\frac1{4\eps}}}\frac{|\sin(2\pi x_1)-\sin(2\pi y_1)|^2}{|x-y|^{n+2s}}\,dy\geq \frac{\eps^{2s}}c[\sin(2\pi x_1)]^2_{H^s(B_1)}\geq\frac{\eps^{2s}}c.
     \end{align*}
     Now we define
     \begin{equation}\label{ex.s>1/2:defn.fepst}
         f_{\eps,t}(x)\coloneqq \eps^{t-s}L_\eps w_\eps
     \end{equation}
      to see that $\frac1c\leq \|f_{\eps,t}\|_{H^{-s+t}(B_1)}\leq c$. 
     Next, let $u_\eps$ and $\overline{u}$ be solutions of \eqref{ex.dir.eq} with $f=\frac{f_{\eps,t}}{\|f_{\eps,t}\|_{H^{t-s}(B_1)}}$. By the uniqueness of the solution and the definition of $f_{\eps,t}$ given in \eqref{ex.s>1/2:defn.fepst}, we have \begin{equation}\label{ex.s>1/2:defn.ueps}
         u_\eps(x)=\eps^{t-s}\frac{w_{\eps}(x)}{\|f_{\eps,t}\|_{H^{t-s}(B_1)}}.
     \end{equation}
     Now we choose $v\in C_c^\infty(B_1)$ with $v(x)\equiv x_1$ in $B_{\frac34}$
     to see that 
     \begin{align*}
         |\overline{L}v(x)|\leq c.
     \end{align*}
     By \eqref{ex.s>1/2:dual}, we have
     \begin{align*}
         \|u_\eps-\overline{u}\|_{L^2(B_1)}\geq \frac1c|\langle {u}_\eps,(\overline{L}-L_\eps)v\rangle|.
     \end{align*}
     On the other hand, we observe
     \begin{align*}
         \langle {u}_\eps,(\overline{L}-L_\eps)v\rangle&=\frac14\int_{B_1}\cos(2\pi x_1/\eps)u_\eps(x) \overline{L}v(x)\,dx+\frac14\int_{B_1}\int_{\bbR^n}\cos(2\pi y_1/\eps)u_\eps(x)\frac{v(x)-v(y)}{|x-y|^{n+2s}}\,dy\\
         &\eqqcolon J_1(x)+J_2(x).
     \end{align*}
   First, as $\frac1c\leq\|f_{\eps,t}\|_{H^{-s+t}(B_1)}\leq c$, we estimate $J_1$ as
   \begin{align*}
       J_1\leq c\eps^{t-s}\|w_\eps\|_{L^\infty(B_1)}\leq  c\eps^{t+s}.
   \end{align*}
   Next, for $x\in B_{\frac12}$, we observe from the construction of $v$ that
   \begin{align*}
       \int_{\bbR^n}\frac{v(x)-v(y)}{|x-y|^{n+2s}}\cos\left(2\pi y_1/\eps\right)\,dy&=\int_{\bbR^n}\frac{x_1-y_1}{|x-y|^{n+2s}}\cos\left(2\pi y_1/\eps\right)\,dy\\
       &\quad+\int_{\bbR^n\setminus B_{\frac34}}\frac{v(y)-y_1}{|x-y|^{n+2s}}\cos\left(2\pi y_1/\eps\right)\,dy\eqqcolon J_{2,1}+J_{2,2}.
   \end{align*}
   For $J_{2,1}$, by a change of variables, we have 
   \begin{align*}
       J_{2,1}=\eps^{1-2s}\int_{\bbR^n}\frac{z_1}{|z|^{n+2s}}\cos(2\pi x_1/\eps-2\pi z_1)\,dz=\eps^{1-2s}\sin(2\pi x_1/\eps)\int_{\bbR^n}\frac{z_1}{|z|^{n+2s}}\sin(2\pi z_1)\,dz.
   \end{align*}
   As $y\in \bbR^n\setminus B_{\frac34}$ and $x\in B_{\frac12}$, we obtain $|J_{2,2}|\leq c$. 
   Therefore, we deduce
   \begin{align*}
       J_2\geq \frac{\eps^{1-2s}}c\int_{B_1}\eps^{s+t}\sin(2\pi x_1/\eps)^2\phi(x)\,dx-\eps^{s+t}\int_{B_1}\sin(2\pi x_1/\eps)\phi(x)J_{2,2}(x),
   \end{align*}
   where we have also used the fact that $\int_{\bbR^n}\frac{z_1}{|z|^{n+2s}}\sin(2\pi z_1)\,dz\geq \frac1c$. Now, by the fact that $|J_{2,2}|\leq c$, for sufficiently small $\eps$,
   \begin{align*}
       J_2\geq \frac{\eps^{1-s+t}}{c}-\frac{\eps^{s+t}}{c}\geq \frac{\eps^{1-s+t}}{2c}.
   \end{align*}
   Therefore, combining the estimates $J_1$ and $J_2$ yields
   \begin{align*}
        \|u_\eps-\overline{u}\|_{L^2(B_1)}\geq \frac1c|\langle {u}_\eps,(\overline{L}-L_\eps)v\rangle|\geq J_2-J_1\geq \frac{\eps^{1-s+t}}c
   \end{align*}
   provided that $\eps\leq\eps_0(n,s)$ for some small constant $\eps_0=\eps_0(n,s)$.
\end{itemize}
\end{example}

Therefore, we have constructed the coefficient $K$ that satisfies \eqref{ex.cond.kernel} and have proved the lower bound given in \eqref{ex.dir.goal} for the corresponding solutions $u_\eps$ and $\overline{u}$ of \eqref{ex.dir.eq}.

Note that one can adopt the argument for $s>\frac12$ to obtain the lower bound of order $\eps^{\frac12+t}$ when $s=\frac12$ and $t\in[0,\frac12]$.

Lastly, we give an auxiliary lemma that provides the integral estimate we used to prove the lower bound when $s=\frac12$.

\begin{lemma}
    Let $\delta\in(0,\frac1{16})$ and define $u_h(x)$ by
    \begin{equation*}
        u_h(x)\coloneqq ((1-h)^2-|x|^2)_+^{\frac12}
    \end{equation*}
    for $h\in[0,1)$. Then we have the following: 
    \begin{itemize}
        \item There is a constant $c_0=c_0(n)>0$ such that for $|x|<1-\delta^{\frac12}$,
    \begin{align}\label{ex.aux:ineq1}
        \left|\int_{\bbR^n}\frac{u_0(x)-u_0(y)}{|x-y|^{n+1}}\sin(2\pi(x_1+y_1)/\delta)\,dy+c_0\partial_{1} u_0(x)\cos(4\pi x_1/\delta)\right|\leq c,
    \end{align}
    where $c=c(n)$ and the integral is understood in the principal value sense.
    \item For $w(x)\coloneqq \left(\int^{1/2}_{\delta}\frac{u_h(x)}{h}\,dh\right)\left(\int_{\delta}^{1/2}\frac{\,dh}{h}\right)^{-1}$, we have
    \begin{align}\label{ex.aux:ineq2}
        \left\|(-\Delta)^{\frac12}(u_0-w)\right\|_{L^2(B_1)}\leq c|\ln\delta|^{-\frac12}
    \end{align}
    for some constant $c=c(n)$.
    \end{itemize}
\end{lemma}
\begin{proof}
    To prove \eqref{ex.aux:ineq1}, fix a radial function $\psi\in C_c^\infty(B_2)$ with $\psi\equiv 1$ in $B_1$ and set $\psi_\rho(x)\coloneq \psi(x/\rho)$ for $\rho=\frac12\delta^{\frac34}$. Write $k=\frac{2\pi}{\delta}$. We observe
    \begin{align*}
        \int_{\bbR^n}\frac{u_0(x)-u_0(y)}{|x-y|^{n+1}}\sin(2\pi(x_1+y_1)/\delta)\,dy&=\int_{\bbR^n}\frac{u_0(x)-u_0(x-z)}{|z|^{n+1}}\sin(2\pi(2x_1-z_1)/\delta)\,dz\\
        &=\int_{\bbR^n}\frac{u_0(x)-u_0(x-z)}{|z|^{n+1}}\sin(2kx_1-kz_1)\psi_\rho(z)\,dz\\
        &\quad+\int_{\bbR^n}\frac{u_0(x)-u_0(x-z)}{|z|^{n+1}}\sin(2kx_1-kz_1)(1-\psi_\rho(z))\,dz\\
        &\eqqcolon I_1+I_2.
    \end{align*}
    By the formula $\sin(x-y)=\sin x\cos y-\cos x\sin y$, we write $I_1$ as 
    \begin{align*}
        I_1=\int_{\bbR^n}\frac{u_0(x)-u_0(x-z)}{|z|^{n+2s}}\left[\sin(2kx_1)\cos(kz_1)-\cos(2kx_1)\sin(kz_1)\right]\psi_\rho(z)\,dz.
    \end{align*}
    By the oddness of the functions $z_i \cos(kz_1)$ and $z_j\sin(kz_1)$ for $i\in\{1,\ldots,n\}$ and $j\in\{2,\ldots,n\}$, we derive
    \begin{equation}\label{ex.aux:ineq3}
    \begin{aligned}
       &\int_{\bbR^n}\frac{z\cdot\nabla u_0(x)}{|z|^{n+2s}}\left[\sin(2kx_1)\cos(kz_1)-\cos(2kx_1)\sin(kz_1)\right]\psi_\rho(z)\,dz\\
       &=-\int_{\bbR^n}\frac{z_1\partial_1 u_0(x)}{|z|^{n+2s}}\cos(2kx_1)\sin(kz_1)\psi_\rho(z)\,dz.
    \end{aligned}
    \end{equation}
   Thus, using symmetry and Taylor's formula, we obtain
   \begin{align}\label{ex.aux:ineq31}
       |I_1+A_\rho \partial_1u_0(x)\cos(4\pi x_1/\delta)|\leq c(1-|x|)^{-\frac32}\int_{B_{2\rho}}|z|^{-n+1}\,dz\leq c\rho(1-|x|)^{-\frac32}
   \end{align}
    where we have used the fact that $\|D^2u_0\|_{L^\infty(B_{2\rho})}\leq c(1-|x|)^{-\frac32}$ and we set
    \begin{align*}
        A_\rho\coloneqq \int_{\bbR^n}\frac{z_1\sin(kz_1)}{|z|^{n+1}}\psi_\rho(z)\,dz.
    \end{align*}
    On the other hand, using the change of variables and integration by parts, we get
    \begin{align*}
        A_\rho&=\int_{\bbR^n}\frac{1-\cos z_1}{|z|^{n+1}}\psi_\rho(z/k)\,dz-\int_{\bbR^n}\frac{1-\cos z_1}{|z|^{n+1}}z\cdot\nabla \psi_\rho(z/k)\,dz.
    \end{align*}
   As $|1-\cos z_1|\leq c|z|^2$, we have 
   \begin{align*}
   \left|    A_\rho-\int_{\bbR^n}\frac{1-\cos z_1}{|z|^{n+1}}\right|\leq c\int_{|z|>k\rho}\frac{\,dz}{|z|^{n+1}}\leq \frac{c}{k\rho}.
   \end{align*}
Combining it, \eqref{ex.aux:ineq31}, $|\nabla u_0(x)|\leq c(1-|x|)^{-\frac12}$ and the assumption that $(1-|x|)>\delta^{\frac12}$, we have
    \begin{align}\label{ex.a}
        |I_1+c_0\partial_1u_0(x)\cos(4\pi x_1/\delta)|\leq c\rho(1-|x|)^{-\frac34}+c(1-|x|)^{-\frac12}\delta^{-\frac34}\delta\leq c.
    \end{align}
    For the estimate $I_2$, we observe for $y\in \bbR^n$,
    \begin{align}\label{osc...}
        |u_0(x)-u_0(y)|\leq 2|1-|x||^{-\frac12}|x-y|,
    \end{align}
    which implies for $r>0$,
    \begin{align*}
        \int_{B_r(x)}|\partial_1 u_0(y)|\,dy=\int_{B^{n-1}_r(x')}\int_{I_{y'}}|\partial_1 u_0(y)|\,dy&=\int_{B^{n-1}_r(x')}\int_{I_{y'}\cap (-\infty,)}\partial_1 u_0(y)\,dy\\
        &-\int_{B^{n-1}_r(x')}\int_{I_{y'}\cap (0,\infty,)}\partial_1 u_0(y)\,dy
    \end{align*}
    where we write $I_{y'}\coloneqq \{y_n\in\bbR\,:\,(y',y_n)\in B_r(x)\}$ and we have used the fact that $\partial_1 u(y)\geq 0$ if $y_n<0$ and $\partial_1 u(y)\leq 0$ if $y_n\geq0$. Then, now using \eqref{osc...} and integrating integrals in the $y_n$-direction, we have 
    \begin{align*}
        \int_{B_r(x)}|\partial_1 u_0(y)|\,dy\leq 2cr^{n-1}\osc_{B_r(x)}u\leq cr^n (1-|x|)^{-\frac12}.
    \end{align*}
    Thus, we have 
    \begin{align*}
        \int_{|z|>\rho}\frac{|\partial_1 u_0(x-z)|}{|z|^{n+1}}\leq c(1-|x|)^{-\frac12}\sum_{j=0}^\infty\int_{B_{2^j\rho}}(2^j\rho)^{-n}|\partial_1u_0(x-z)|\,dz&\leq c(1-|x|)^{-\frac12}\sum_{j=0}^\infty(2^j\rho)^{-1}\\
        &\leq c(1-|x|)^{-\frac12}\rho^{-1}.
    \end{align*}
    Now applying integration by parts to the term $I_2$ and using the above inequality, we derive
    \begin{align*}
        |I_2|\leq \frac1k\int_{\bbR^n}\left|\partial_1\left(\frac{u_0(x)-u_0(x-z)}{|z|^{n+1}}(1-\psi_\rho(z))\right)\right|&\leq \frac{c}{k}\int_{|z|>\rho}\left[\frac{|\partial_1 u_0(x-z)|}{|z|^{n+1}}+\frac{|u_0(x)-u_0(x-z)|}{|z|^{n+2}}\right]\\
        &\leq \frac{c}{k\rho}(1-|x|)^{-\frac12}\leq c,
    \end{align*}
    where we have used the fact that $|\nabla\psi_\rho(z)|\leq c/|z|$ on $B_{2\rho}\setminus B_\rho$. Combining it and \eqref{ex.a} proves \eqref{ex.aux:ineq1}. 

For \eqref{ex.aux:ineq2}, first we observe
\begin{align}\label{ex.aux:eq1}
    (-\Delta)^{\frac12}w(x)=\left(\int_{\delta}^{\frac12}\frac{\,dh}{h}\right)^{-1}\left(\int_{\delta}^{\frac12}\frac{(-\Delta)^{\frac12}u_h(x)}{h}\,dh\right).
\end{align}
To justify this identity, we show that a.e. $x\in B_1$, the truncated integral
\begin{equation*}
    J\coloneqq\left|\int_{|z|>\rho}\frac{u_h(x)-u_h(x-z)}{|z|^{n+1}}\,dz\right|
\end{equation*}
is bounded by a function that is integrable with respect to the $h$ variable and independent of $\rho$. To this end, for $x\in B_1$ with $R\coloneqq ||x|-(1-h)|\neq 0$,
\begin{align*}
    \int_{|z|>\rho}\frac{u_h(x)-u_h(x-z)}{|z|^{n+1}}\,dz&=\int_{\rho<|z|<\frac{R}2}\frac{u_h(x)-u_h(x-z)}{|z|^{n+1}}\,dy+\int_{|z|>\frac{R}2}\frac{u_h(x)-u_h(x-z)}{|z|^{n+1}}\,dz\\
    &\eqqcolon J_1+J_2.
\end{align*}
By the fact that $x\in B_{1-h}$, then $x-z\in B_{1-h}$ with $|1-h-|x-tz||>\frac{R}2$ for any $t\in[0,1]$, we have 
\begin{align*}
    |J_1|=\left|\int_{\rho<|z|<\frac{R}2}\frac{u_h(x)-u_h(x-z)+z\cdot\nabla u_h(x)}{|z|^{n+1}}\,dy\right|\leq c\int_{|z|<\frac{R}2}\frac{R^{-\frac32}}{|z|^{n-1}}\leq \frac{c}{(1-h-|x|)^{\frac12}}\mbox{\Large$\chi$}_{\{|x|<1-h\}},
\end{align*}
where we have also used the fact that when $x\in \bbR^n\setminus B_{1-h}$ then $x-z\in \bbR^n\setminus B_{1-h}$, which implies $J_1=0$ when $|x|\geq(1-h)$. Next, using the $C^{\frac12}$-regularity of the function $u_h$,  we estimate $J_2$ as 
\begin{align*}
    J_2\leq \int_{|z|>\frac{R}2}\frac{c\,dz}{|z|^{n+\frac12}}\leq \frac{c}{|1-h-|x||^{\frac12}}.
\end{align*}
Combining the estimates $J_1$ and $J_2$, we prove that for a.e. $x\in B_1$, the term $J$ is integrable with respect to the $h$ variable  and independent of $\rho$. Now using \eqref{ex.aux:eq1} together with the fact that $(-\Delta)^{\frac12}u_h(x)=c_n$, we get for $h<1-|x|$,
\begin{align*}
    (-\Delta)^{\frac12}(u_0-u_h)(x)=0.
\end{align*}
In addition, by \eqref{ex.aux:eq1}, we have $(-\Delta)^{\frac12}(u_0-w)=0$ in $B_{\frac12}$. For $x\in B_1\setminus B_{\frac12}$, using \eqref{ex.aux:eq1} and the estimates of $J_1$ and $J_2$, we derive
\begin{align*}
   |(-\Delta)^{\frac12}(u_0-u_h)(x)|&=\left|\left(\int_{\delta}^{\frac12}\frac{\,dh}{h}\right)^{-1}\left(\int^{\frac12}_{\delta}\frac{c_0-(-\Delta)^{\frac12}u_h}{h}\,dh\right)\right|\\
   &\leq  c|\ln \delta|^{-1}\left|\left(\int_{\max\{1-|x|,\delta\}}^{\frac12}\left(1+\frac{1}{|1-h-|x||^{\frac12}}\right)\frac{\,dh}{h}\right)\right|\\
    &\leq \frac{c|\ln\eps|^{-1}}{\max\{1-|x|,\delta\}^{\frac12}}.
\end{align*}
Therefore, combining the above two inequalities together with \eqref{ex.aux:eq1}, we derive \eqref{ex.aux:ineq1}. This completes the proof.
\end{proof}

\subsection{Neumann problem}

In this subsection, we construct a kernel $K$ satisfying \eqref{ex.cond.kernel} and solutions $u_\eps$ and $\overline{u}$ of 
 \begin{equation}\label{ex.neu:eq}
\left\{\begin{aligned}
L_\eps u_\eps&=f&&\quad\text{in }B_1,\\
N_\eps u_\eps&=0&&\quad\text{in }\bbR^n\setminus B_1,
\end{aligned}\right.
\qquad
\left\{\begin{aligned}
\overline L\overline u&=f&&\quad\text{in }B_1,\\
\overline{N} u&=0&&\quad\text{in }\bbR^n\setminus B_1
\end{aligned}\right.
\end{equation}
for $f\in \mathcal{H}^{t-s}(B_1)$ with $t\in [0,\min\{1-s,s\}]$,
$\langle f,1\rangle =\int_{B_1}u_\eps=\int_{B_1}\overline{u}=0$ such that if  $\|f\|_{\mathcal{H}^{t-s}(B_1)}=1$ and
$\eps\leq \eps_0$ for some small constant $\eps_0=\eps_0(n,s)$, then
\begin{align*}
    \|u_\eps-\overline{u}\|_{L^2(B_1)}\geq c{\eps^{\min\{s,1-s\} + t}},
\end{align*}
where  $c=c(n,s,t)$. 

The construction follows the same strategy as in the Dirichlet case. Some additional arguments are needed because the Neumann energy is integrated over $\mathcal{C}B_1$ rather than the whole space $\bbR^{2n}$, and the solution $\overline{u}$ belongs to $\mathcal{H}^s(B_1)$, but does not necessarily belong to $H^s(\bbR^n)$.

\begin{example}
\begin{itemize}[leftmargin=*]
    \item $s\leq\frac12$ and $t\in[0,s]$. Let $K=K(x,y)$ be given by 
    \begin{equation*}
        K(x,y)\coloneqq 1-\frac14(\cos(2\pi x_1)+\cos(2\pi y_1)).
    \end{equation*}
    Then $K$ satisfies \eqref{ex.cond.kernel}. To get the desired lower bound, we employ the following duality identity. For $v\in C^\infty_c(B_{\frac12})$, we consider its extension $V$ given by 
    \begin{align}\label{s<12:neu.ex.V}
        V(y)=  \int_{\Omega}\frac{v(x)}{|x-y|^{n+2s}}\overline{K}\,dx\left(\int_\Omega\frac{\overline{K}\,dx}{|x-y|^{n+2s}}\right)^{-1},
    \end{align} 
    which implies $\overline{N}V=0$ in $\bbR^n\setminus \Omega$.
    Then it holds 
    \begin{align}\label{s<12:neu.ex}
        \langle u_\eps-\overline{u},\overline{L}V\rangle=\overline{a}_N(u_\eps,V)-\overline{a}_N(\overline{u},V)=\overline{a}_N(u_\eps,V)-a_{\eps,N}(u_\eps,V),
    \end{align}
    provided that $u_\eps$ and $\overline{u}$ solve \eqref{ex.neu:eq}, where the bilinear forms $a_{\eps,N}$ and $\overline{a}$ are determined in \eqref{defn.bilinear.neu}.  Note that as $v\in C^\infty_c(B_{\frac12})$, we have for $x\in B_1$ 
    \begin{align*}
        |\overline{L}V(x)|\leq|Lv(x)|+c\int_{\bbR^n\setminus B_1}\frac{V(y)}{|x-y|^{n+2s}}\leq |Lv(x)|+c\|v\|_{L^\infty(B_1)}(1+|\ln d_{B_1}(x)|),
    \end{align*}
where we have used the fact that $v \in C_c^\infty(B_{\frac12})$ and $|V(y)|\leq c\|v\|_{L^\infty(B_1)}\min\{1,d_{B_1}(y)^{2s}\}$ for $y\in\bbR^n\setminus B_1$ by \eqref{lem.diff.neu:s=1/2.dist}. In addition, as $v$ is smooth, we get $|\overline{L}v(x)|\leq c\|v\|_{C^2(B_1)}$. Thus, we have for $x\in B_1$,
\begin{equation}\label{s<12:neu.ex2}
    |\overline{L}V(x)|\leq c\left(\|v\|_{C^2(B_1)}+\|v\|_{L^\infty(B_1)}(1+|\ln d_{B_1}(x)|)\right),
\end{equation}
which ensures that the first term in \eqref{s<12:neu.ex} is well defined. Now we find explicit functions $u_\eps$ and $V$.

To this end, fix a nonnegative radial function $\phi\in C_c^\infty(B_{\frac12})$ with $\phi\equiv 1$ in $B_{\frac14}$. Let $w_\eps(x)\coloneqq \eps^{2s}x_1\phi(x)\cos(2\pi x_1/\eps)$. Now we define its extension $W_\eps$ by for $y\in \bbR^n\setminus B_1$,
    \begin{align}\label{s12.neu.defn.Weps}
        W_\eps(y)\coloneqq \int_{B_1}\frac{w_\eps(x)}{|x-y|^{n+2s}}K\left(\frac{x}{\eps},\frac{y}{\eps}\right)\,dx\left(\int_{B_1}\frac{K\left(\frac{x}{\eps},\frac{y}{\eps}\right)\,dx}{|x-y|^{n+2s}}\right)^{-1}
    \end{align}
    and $W_\eps(x)=w_\eps(x)$ when $x\in B_1$.  By the fact that $w_\eps$ is odd in $x_1$ and $K(x,y)=K(-x,-y)=K(-x,y)=K(x,-y)$, we observe that $W_\eps$ is also odd in $x_1$. Moreover, as in \eqref{s<12:neu.ex2}, we get
    \begin{align*}
       |L_\eps W_\eps(x)|\leq |L_\eps w_\eps(x)|+c\int_{\bbR^n\setminus B_1}\frac{|W_\eps(y)|}{|x-y|^{n+2s}}\,dy\leq |L_\eps w_\eps(x)|+c\eps^{2s}(1+|d_{B_1}(x)|).
    \end{align*} 
    Since $w(x)\in C_c^\infty(B_{\frac12})$, we have 
    \begin{align*}
        |L_\eps w_\eps(x)|\leq c.
    \end{align*}
    Note that when $s=\frac12$, we have used the same argument as in \eqref{ex.s>12.lepsveps} to remove the singularity. Therefore, we have $\|L_\eps W_\eps\|_{L^2(B_1)}\leq c$. Moreover, by the duality argument  and \eqref{neu:ext1}, we get
    \begin{align*}
        \|L_\eps W_\eps\|_{\mathcal{H}^{-s}(B_1)}\leq c[W_\eps]_{H^s(B_1)}\leq ca_{\eps,N}(W_\eps,W_\eps)^{\frac12}\leq ca_{\eps,N}(w_\eps,w_\eps)^{\frac12}\leq c\eps^{s}.
    \end{align*}
    By interpolation, we have $\|L_\eps W_\eps\|_{H^{t-s}(B_1)}\leq c\eps^{s-t}$. In addition, as in \eqref{s<1/2:lower}, we have 
    \begin{equation*}
        \|L_\eps W_\eps\|_{\mathcal{H}^{t-s}(B_1)}\geq\frac{\langle L_\eps W_\eps,w_\eps\rangle}{\|w_\eps\|_{H^{s-t}(\bbR^n)}}\geq\frac1c\frac{a_{\eps,N}(W_\eps,W_\eps)}{\eps^{s+t}}\geq \frac{1}c\eps^{s-t},
    \end{equation*}
    where we have used the fact that $\|w_\eps\|_{H^{s-t}(\bbR^n)}\leq c\eps^{s+t}$ by interpolation and $a_{\eps,N}(W_\eps,W_\eps)\geq [w_\eps]_{H^s(B_1)}\geq \frac1c\eps^{s}$. By taking $f_{\eps,t}(x)\coloneqq \eps^{t-s}{L_\eps W_\eps}(x)$, we get $\frac{1}c\leq\|f_{\eps,t}\|_{\mathcal{H}^{t-s}(B_1)}\leq c$ and $\langle f_{\eps,t},1\rangle=0$ by the fact that $L_\eps W_\eps$ is odd in $x_1$. 
    
    Let $u_\eps$ and $\overline{u}$ be the solutions of \eqref{ex.neu:eq} with $f=\frac{f_{\eps,t}}{\|f_{\eps,t}\|_{\mathcal{H}^{t-s}(B_1)}}$. First, by uniqueness of solutions, we have $u_\eps=\eps^{t-s}\frac{W_\eps}{\|f_{\eps,t}\|_{\mathcal{H}^{t-s}(B_1)}}$. Next, for $v(x)\coloneqq x_1\phi(x)$, we define its extension $V$ as in \eqref{s<12:neu.ex.V}. Then by \eqref{s<12:neu.ex}, \eqref{s<12:neu.ex2} and H\"older's inequality, we have 
    \begin{align*}
        \|u_\eps-\overline{u}\|_{L^2(B_1)}\geq \frac1c|\underbrace{\overline{a}_{N}(u_\eps,V)-a_{\eps,N}(u_\eps,V)}_{\eqqcolon \frac{\eps^{t-s}}{\|f_{\eps,t}\|_{\mathcal{H}^{t-s}(B_1)}}J}|.
    \end{align*}
    For the term $J$, we observe
    \begin{align}\label{s12:neu.2}
        J=\int_{B_1}W_\eps \overline{L}V\,dx-\int_{B_1}{L}_\eps W_\eps V\,dx=\int_{B_1}w_\eps (\overline{L}-L_\eps)V\,dx-\int_{\bbR^n\setminus B_1} W_\eps N_\eps V\,dx\eqqcolon J_1+J_2.
    \end{align}
    Note that $\overline{L}v,L_\eps W_\eps, L_\eps v\in L^2(B_1)$. Moreover, we get for $x\in \bbR^n\setminus B_1$
     \begin{align}\label{s>12.neu.1}
        \left|W_\eps(x)N_\eps V(x)\right|\leq c\eps^{2s}\int_{B_1}\frac{|V(x)-v(y)|}{|x-y|^{n+2s}}\,dy\leq c\eps^{2s}\int_{B_1}\frac{|v(y)|}{|x-y|^{n+2s}}\,dy\leq \frac{c\eps^{2s}}{(1+|x|)^{n+2s}},
    \end{align}
    where we have also used the fact that $\|W_\eps\|_{L^\infty}\leq c\eps^{2s}\|w_\eps\|_{L^\infty}\leq c\eps^{2s}$, the definition of $V$ and $v\equiv 0$ in $\bbR^n\setminus B_{\frac12}$. Thus, the terms $J_1$ and $J_2$ are well defined.
    For $J_1$, we observe from the definition of $w_\eps$ and $v$ that
    \begin{align*}
         J_1&=\frac{\eps^{2s}}4\int_{B_1}\cos^2 (2\pi x_1/\eps)v(x) \overline{L}V(x)\,dx\\
         &\quad+\frac{\eps^{2s}}8\iint_{\mathcal{C}B_1}\frac{(V(x)-V(y))(v(x)-v(y))}{|x-y|^{n+2s}}\cos (2\pi x_1/\eps)\cos (2\pi y_1/\eps)\,dx\,dy\eqqcolon J_{1,1}+J_{1,2},
    \end{align*}
    where we have used the the fact that $v(y)=0$ in $\bbR^n\setminus B_1$. We estimate $J_{1,1}$ as
    \begin{align*}
        J_{1,1}=\frac{\eps^{2s}}8\int_{B_1}v(x)\overline{L}V(x)\,dx+\frac{\eps^{2s}}8\int_{B_1}\cos(4\pi x_1/\eps)v(x)\overline{L}V(x)\,dx.
    \end{align*}
     Note that as $v=NV= 0$ in $\bbR^n\setminus B_{\frac12}$, we have $\int_{B_1}v(x)\overline{L}V(x)\,dx=\overline{a}_N(V,V)\geq \frac1c[v]^2_{H^{s}(B_1)}\geq \frac1c$. Thus, using it and Riemann--Lebesgue lemma together with the fact that $\|v\|_{L^2} ,\|\overline{L}V\|_{L^2}\leq c$, for sufficiently small $\eps$, we have 
     \begin{align*}
         J_{1,1}\geq \frac{\eps^{2s}}c.
     \end{align*}
    On the other hand, from \eqref{neu:ext1} we deduce $\overline{a}_{N}(V,V)\leq \overline{a}_N(v,v)\leq [v]_{H^s(\bbR^n)}\leq c$. Thus, again by Riemann--Lebesgue lemma, for sufficiently small $\eps$, we have $|J_{1,2}|\leq \frac{\eps^{2s}}{2c}$.
    Using this and the estimate of $J_{1,1}$, we get $J_1\geq \frac{\eps^{2s}}{2c}$. 
    
    Next, for $J_2$, we observe
    \begin{align*}
        |J_2|\leq\frac14\left| \int_{\bbR^n\setminus B_1}W_\eps(x)\int_{B_1} \frac{V(x)-v(y)}{|x-y|^{n+2s}}\cos(2\pi y_1/\eps)\,dy\,dx\right|.
    \end{align*}
    Note that by Riemann--Lebesgue lemma, we get
    \begin{align*}
        \left|\int_{B_1} \frac{V(x)-v(y)}{|x-y|^{n+2s}}\cos(2\pi y_1/\eps)\,dy\right|\to 0,
    \end{align*}
    as $\eps\to0$. Thus, using it and the fact that $\left|\int_{B_1} \frac{V(x)-v(y)}{|x-y|^{n+2s}}\cos(2\pi y_1/\eps)\,dy\right|\leq \frac{c}{(1+|x|)^{n+2s}}$ by \eqref{s>12.neu.1}, the dominated convergence theorem implies 
    for small $\eps$, we have 
    \begin{align}\label{s12.neu.3}
        |J_2|\leq \frac{\eps^{2s}}{4c}. 
    \end{align}
    Combining it and the estimate of $J_1$ yields $J\geq \frac{\eps^{2s}}{4c}$. Thus there is a small constant $\eps_0=\eps_0(n,s)$ such that if $\eps\leq \eps_0$, then 
    \begin{align*}
        \|u_\eps-\overline{u}\|_{L^2(B_1)}\geq \frac1c\eps^{t-s}J\geq \frac{\eps^{s+t}}c.
    \end{align*}

    \item Let $s>\frac12$ and $t\in[0,1-s]$. We define the kernel $K=K(x,y)$ by 
    \begin{align*}
       K(x,y)\coloneqq 1-\frac14 (\cos(2\pi x_1)+\cos(2\pi y_1))
    \end{align*}
    to see that $K$ satisfies \eqref{ex.cond.kernel}.

    The construction is similar to the case $s\leq\frac12$ except the choice of $w_\eps(x)$. In this case, we choose $w_\eps(x)\coloneqq \eps^{2s}\phi(x)\sin(2\pi x_1/\eps)$, where $\phi\in C_c^\infty(B_{\frac12})$ is a nonnegative radial function with $\phi\equiv 1$ in $B_{\frac14}$. Define its extension $W_\eps$ as in \eqref{s12.neu.defn.Weps}. Define $f_{\eps,t}\coloneqq \eps^{t-s}L_\eps W_\eps(x)$. By following the previous argument given in the case $s\leq\frac12$, we have 
    \begin{align*}
       \frac1c\leq\|f_{\eps,t}\|_{\mathcal{H}^{t-s}(B_1)}\leq c
    \end{align*}
    and $\langle f_{\eps,t},1\rangle=0$. Note that the mean zero property follows from the fact that $w_\eps$ is odd in $x_1$. Let $u_\eps$ and $\overline{u}$ be solutions of \eqref{ex.neu:eq} with $f=\frac{f_{\eps,t}}{\|f_{\eps,t}\|_{\mathcal{H}^{t-s}(B_1)}}$. Then by uniqueness, we have $u_\eps=\eps^{t-s}\frac{W_\eps}{\|f_{\eps,t}\|_{\mathcal{H}^{t-s}(B_1)}}$. We choose $v(x)=x_1\eta(x)$, where $\eta\in C_c^\infty(B_{\frac78})$ is a nonnegative radial function with $\eta\equiv 1 $ in $B_{\frac34}$. Next, we denote by $V$ as the extension of $v$ as in \eqref{s<12:neu.ex.V} to derive
    \begin{align}\label{s>12.neu.a}
        \|u_\eps-\overline{u}\|_{L^2(B_1)}\geq \frac1c|\underbrace{\overline{a}_{N}(u_\eps,V)-a_{\eps,N}(u_\eps,V)}_{\eqqcolon \frac{\eps^{t-s}}{\|f_{\eps,t}\|_{\mathcal{H}^{t-s}(B_1)}}J}|.
    \end{align}
    In light of \eqref{s12:neu.2}, we write $J$ as 
    \begin{align*}
        J=\int_{B_1}w_\eps (\overline{L}-L_\eps)V\,dx-\int_{\bbR^n\setminus B_1} W_\eps N_\eps V\,dx\eqqcolon J_1+J_2.
    \end{align*}
    By the definition of $w_\eps$ and $v$, we observe 
    \begin{align*}
        J_1&=\frac{\eps^{2s}}4\int_{B_1}\phi(x)\sin(2\pi x_1/\eps)\cos(2\pi x_1/\eps)\overline{L}V(x)\,dx\\
        &\quad+\frac{\eps^{2s}}4\int_{B_1}\phi(x)\sin(2\pi x_1/\eps)\int_{\bbR^n}\frac{V(x)-V(y)}{|x-y|^{n+2s}}\cos(2\pi y_1/\eps)\,dy\,dx\eqqcolon J_{1,1}+J_{1,2}.
    \end{align*}
    Applying H\"older's inequality together with \eqref{s<12:neu.ex2}, we derive $J_{1,1}\leq c\eps^{2s}$. Next, we estimate $J_{1,2 }$ as 
    \begin{align*}
        J_{1,2}&=\frac{\eps^{2s}}4\int_{B_1}\phi(x)\sin(2\pi x_1/\eps)\left[\int_{\bbR^n}\frac{x_1-y_1}{|x-y|^{n+2s}}\cos(2\pi y_1/\eps)\,dy+\int_{\bbR^n\setminus B_{\frac34}}\frac{y_1-V(y)}{|x-y|^{n+2s}}\cos(2\pi y_1/\eps)\,dy\right]\\
        &\eqqcolon \frac{\eps^{2s}}4\int_{B_1}\phi(x)\sin(2\pi x_1/\eps) (J_{1,2,1}(x)+J_{1,2,2}(x)).
    \end{align*}
    For $J_{1,2,1}(x)$, by the change of variables, we get 
    \begin{align*}
        J_{1,2,1}(x)=\int_{\bbR^n}\frac{z_1}{|z|^{n+2s}}\cos(2\pi (x_1-z_1)/\eps)\,dz&=\sin(2\pi x_1/\eps)\int_{\bbR^n}\frac{z_1}{|z|^{n+2s}}\sin(2\pi z_1/\eps)\,dz\\
        &\geq \frac{\eps^{1-2s}\sin(2\pi x_1/\eps)}{c},
    \end{align*}
    where we have used the fact that $\frac{\cos(z_1)z_1}{|z|^{n+2s}}$ is odd and $\int_{\bbR^n}\frac{z_1\sin(2\pi z_1/\eps)}{|z|^{n+2s}}\,dz\geq \frac{\eps^{1-2s}}{c}$. This shows
    \begin{align}\label{s>12.neu.ineq5}
        \eps^{2s}\int_{B_1}\phi(x)\sin(2\pi x_1/\eps)J_{1,2,1}(x)=\frac{\eps}c\int_{B_1}\phi(x)(1-\cos(4\pi x_1/\eps))\,dx\geq \frac{\eps}{2c}
    \end{align}
    by taking $\eps$ sufficiently small. Indeed, we have applied Riemann--Lebesgue lemma to the term $\int_{B_1}\phi(x)\cos(4\pi x_1/\eps)\,dx$.
    
    On the other hand, for $x\in B_{\frac12}$, we estimate $J_{1,2,2}(x)$ as
    \begin{align*}
        |J_{1,2,2}(x)| \leq c\int_{\bbR^n\setminus B_{\frac34}}\frac{1}{|y|^{n+2s-1}}\,dy.
    \end{align*}
    Thus, combining \eqref{s>12.neu.ineq5} and the estimate of $J_{1,2,2}$ yields
    \begin{align*}
        J_{1,2}\geq \frac{\eps}{c}-c\eps^{2s}.
    \end{align*}
   This together with the estimate of $J_{1,1}$ and the fact that $s>\frac12$  yields
    \begin{align*}
        J_{1}\geq \frac{\eps}{2c},
    \end{align*}
    provided that $\eps$ is sufficiently small. As in \eqref{s12.neu.3}, we have $|J_2|\leq \frac{\eps}{4c}$. We then derive $J\geq\frac{\eps}{4c}$. Plugging this into \eqref{s>12.neu.a} together with the fact that $\frac1c\leq\|f_{\eps,t}\|_{\mathcal{H}^{t-s}(B_1)}\leq c$ leads to the desired estimate.
\end{itemize}

\end{example}

\subsection{The role of the exterior data}
\label{sec:sharpness-exterior}

We finally show that some regularity of the exterior data
away from the boundary is necessary to obtain quantitative homogenization rates in \autoref{thm:Dirichlet} (see \autoref{remark:HsVs}).

Let $\Omega\subset\bbR^n$ be a bounded Lipschitz domain and
$B\Subset\bbR^n\setminus\overline\Omega$ be a ball. Given
$g\in\mathcal H^s(\Omega)$, we denote by $u_\eps(g)$ and
$\overline u(g)$ the weak solutions to
\begin{align*}
\left\{
\begin{aligned}
    L_\eps u_\eps&=0&&\quad\text{in }\Omega,\\
    u_\eps&=g&&\quad\text{in }\bbR^n\setminus\Omega,
\end{aligned}
\right.
\qquad
\left\{
\begin{aligned}
    \overline L\overline u&=0&&\quad\text{in }\Omega,\\
    \overline u&=g&&\quad\text{in }\bbR^n\setminus\Omega,
\end{aligned}
\right.
\end{align*}
respectively. Note that for any fixed $g\in\mathcal H^s(\Omega)$, we have
\begin{align*}
    \|u_\eps(g)-\overline u(g)\|_{L^2(\Omega)}
    \to 0
    \qquad\text{as }\eps\to0.
\end{align*}
Indeed, this follows immediately from \autoref{thm:Dirichlet},
the standard energy estimate and the density of
$C_c^\infty(\bbR^n)$ in $\mathcal H^s(\Omega)$
(see \cite[Theorem~1.1]{FKV20}).

However, as the following example shows, the convergence can be arbitrarily slow, i.e., we can in general not expect any quantitative homogenization result.

\begin{example}
    Let $s\in(0,1)$ and define
    \begin{align*}
        K(x,y):=1+\frac14\big(\cos(2\pi x_1)
        +\cos(2\pi y_1)\big).
    \end{align*}
    Then, for any function $\rho:(0,1]\to(0,\infty)$
    with $\rho(\eps)\to0$ as $\eps\to0$, there exists
    $g\in C_c(\bbR^n)$ with $g \in \mathcal H^r(\Omega)$ for any $r \in(0,1)$ and $\supp g\subset\overline B$
    such that
    \begin{align}
    \label{eq:arbitrarily-slow}
        \limsup_{\eps\to0}
        \frac{\|u_\eps(g)-\overline u(g)\|_{L^2(\Omega)}}
        {\rho(\eps)}=\infty.
    \end{align}

    To see it, let us fix a nonnegative function $\eta\in C_c^\infty(B)$
    with $\|\eta\|_{L^\infty}=1$ and set
    \begin{align*}
        g_\eps(x):=\eta(x)\cos(2\pi x_1/\eps).
    \end{align*}
    Since $g_\eps\equiv0$ in $\Omega$, the functions
    $w_\eps:=u_\eps(g_\eps)-g_\eps$ and
    $\overline w_\eps:=\overline u(g_\eps)-g_\eps$
    solve
    \begin{align*}
    \left\{
    \begin{aligned}
        L_\eps w_\eps&=f_\eps&&\quad\text{in }\Omega,\\
        w_\eps&=0&&\quad\text{in }\bbR^n\setminus\Omega,
    \end{aligned}
    \right.
    \qquad
    \left\{
    \begin{aligned}
        \overline L\overline w_\eps&=\overline f_\eps
        &&\quad\text{in }\Omega,\\
        \overline w_\eps&=0&&\quad\text{in }\bbR^n\setminus\Omega,
    \end{aligned}
    \right.
    \end{align*}
    where, recalling that $\overline K=1$, we have
    \begin{align*}
        f_\eps(x) :=\int_B
        \frac{g_\eps(y)}{|x-y|^{n+2s}}
        K\left(\frac{x}{\eps},\frac{y}{\eps}\right)\,dy,
        \qquad
        \overline f_\eps(x) :=\int_B
        \frac{g_\eps(y)}{|x-y|^{n+2s}}\,dy.
    \end{align*}

    Clearly, by the Riemann--Lebesgue lemma and dominated convergence, we have $\overline f_\eps\to0$ in $L^2(\Omega)$.
    On the other hand, by the choice of $K$ and $g_\eps$,
    we have
    \begin{align*}
        f_\eps(x)
        &=\left(1+\frac14\cos(2\pi x_1/\eps)\right)
        \overline f_\eps(x)
        +\frac14\int_B
        \frac{\eta(y)\cos^2(2\pi y_1/\eps)}
        {|x-y|^{n+2s}}\,dy.
    \end{align*}
    Thus, again by the Riemann--Lebesgue lemma and dominated convergence,
    \begin{align*}
        f_\eps\longrightarrow
        f:=\frac18\int_B\frac{\eta(y)}
        {|\cdot-y|^{n+2s}}\,dy
        \qquad\text{in }L^2(\Omega).
    \end{align*}
    In particular, $f>0$ in $\Omega$.

    Consequently, by \autoref{thm:Dirichlet} and the standard
    energy estimate, we obtain
    \begin{align*}
        w_\eps\to w
        \qquad\text{and}\qquad
        \overline w_\eps\to0
        \qquad\text{in }L^2(\Omega),
    \end{align*}
    where $w$ is the weak solution to
    \begin{align*}
        \overline Lw=f\quad\text{in }\Omega,
        \qquad w=0\quad\text{in }\bbR^n\setminus\Omega.
    \end{align*}
    Hence,
    \begin{align}
    \label{eq:failure-uniform}
        \lim_{\eps\to0}
        \|u_\eps(g_\eps)-\overline u(g_\eps)\|_{L^2(\Omega)}
        =\|w\|_{L^2(\Omega)}>0.
    \end{align}

    To conclude, consider the Banach space $X:=\{g\in C_c(\bbR^n):\supp g\subset\overline B\}$ with the supremum norm. Since
    $\dist(B,\Omega)>0$, we have
    \begin{align*}
        \|g\|_{\mathcal H^r(\Omega)}
        \leq c\|g\|_{L^\infty(\bbR^n)}
        \qquad\forall r\in(0,1).
    \end{align*}
    In particular, by the energy estimate, all of the operators
    \begin{align*}
        T_\eps:X\to L^2(\Omega),
        \qquad
        T_\eps g:=
        \frac{u_\eps(g)-\overline u(g)}{\rho(\eps)}
    \end{align*}
    are bounded and linear. However, by
    \eqref{eq:failure-uniform} and the fact that
    $\|g_\eps\|_{L^\infty}\leq1$, we have
    \begin{align*}
        \lim_{\eps\to0}\|T_\eps\|_{\mathcal L(X,L^2(\Omega))}
        =\infty, \qquad \text{where} \qquad
        \|T\|_{\mathcal{L}(X,L^2(\Omega))}\coloneqq
        \sup\limits_{\|f\|_X\leq 1}\|Tf\|_{L^2(\Omega)}.
    \end{align*}
    Consequently, by the uniform boundedness principle, there
    exists $g\in X$ such that
    \begin{align*}
        \sup_{k\in\mathbb N}\|T_{1/k}g\|_{L^2(\Omega)}=\infty,
    \end{align*}
    which immediately implies \eqref{eq:arbitrarily-slow}.
\end{example}

\bibliographystyle{alpha}
\bibliography{literature}

\end{document}